\pdfoutput=1
\documentclass[twoside,11pt]{article}
\usepackage[preprint]{jmlr2e}
\makeatletter
\let\proof\relax 
\@for\@tempa:=theorem,lemma,proposition,remark,corollary,definition,conjecture,axiom,example\do{%
  \expandafter\let\csname\@tempa\endcsname\relax
  \expandafter\let\csname end\@tempa\endcsname\relax}
\let\c@theorem\relax  \let\c@example\relax 
\def\ps@firstpage{\let\@mkboth\@gobbletwo\def\@oddhead{}\def\@evenhead{}%
  \def\@oddfoot{\parbox[t]{\textwidth}{\raggedright\scriptsize\@date}}\def\@evenfoot{}}
\makeatother

\usepackage[utf8]{inputenc}
\usepackage[T1]{fontenc}
\usepackage{lmodern}
\usepackage{amsmath,amssymb,amsthm,mathtools,mathrsfs}
\usepackage{microtype}
\usepackage{enumitem}
\usepackage{booktabs}
\usepackage{array}
\usepackage{longtable}
\usepackage{xcolor}
\usepackage{etoolbox}
\usepackage{aliascnt}
\usepackage{url}
\usepackage[capitalize,nameinlink,noabbrev]{cleveref}

\definecolor{draft}{HTML}{8A5A00}
\setlist{nosep,leftmargin=*}

\newcommand{\sharedtheorem}[2]{\newaliascnt{#1}{theorem}\newtheorem{#1}[#1]{#2}\aliascntresetthe{#1}%
  \crefname{#1}{#2}{#2s}\Crefname{#1}{#2}{#2s}\AtEndEnvironment{#1}{\flushlean}}
\newtheoremstyle{jmlrplain}{\topsep}{\topsep}{\itshape}{0pt}{\bfseries}{}{0.5em}%
  {\thmname{#1}\thmnumber{ #2}\thmnote{ (#3)}}
\newtheoremstyle{jmlrdefinition}{\topsep}{\topsep}{\normalfont}{0pt}{\bfseries}{}{0.5em}%
  {\thmname{#1}\thmnumber{ #2}\thmnote{ (#3)}}
\newtheoremstyle{jmlrremark}{\topsep}{\topsep}{\normalfont}{0pt}{\bfseries}{}{0.5em}%
  {\thmname{#1}\thmnumber{ #2}\thmnote{ (#3)}}
\makeatletter
\renewenvironment{proof}[1][\proofname]{\par\pushQED{\qed}\normalfont\topsep6\p@\@plus6\p@\relax
  \trivlist\item[\hskip\labelsep\bfseries #1]\ignorespaces}{\popQED\endtrivlist\@endpefalse}
\makeatother
\theoremstyle{jmlrplain}
\newtheorem{theorem}{Theorem}[section]
\AtEndEnvironment{theorem}{\flushlean}
\sharedtheorem{proposition}{Proposition}
\sharedtheorem{lemma}{Lemma}
\sharedtheorem{corollary}{Corollary}
\sharedtheorem{conjecture}{Conjecture}
\theoremstyle{jmlrdefinition}
\sharedtheorem{definition}{Definition}
\sharedtheorem{example}{Example}
\sharedtheorem{counterexample}{Counterexample}
\sharedtheorem{question}{Open question}
\theoremstyle{jmlrremark}
\sharedtheorem{remark}{Remark}
\crefname{question}{Open question}{Open questions}\Crefname{question}{Open question}{Open questions}
\crefname{corollary}{Corollary}{Corollaries}\Crefname{corollary}{Corollary}{Corollaries}

\expandafter\def\expandafter\UrlBreaks\expandafter{\UrlBreaks\do\_\do\.\do\-}
\DeclareUrlCommand\leanname{\urlstyle{tt}\Urlmuskip=0mu plus 1mu}
\newcommand{\leanlibdecl}[1]{\expandafter\def\csname leanlib@\detokenize{#1}\endcsname{}}
\newcommand{\leanrepodecl}[3]{\expandafter\def\csname leanrepo@\detokenize{#1}\endcsname{#2\#L#3}}
\newcommand{\leanrepocommit}{main}
\newcommand{\leanrepocommitshort}{main}
\leanlibdecl{Bandits.ArrayModel.IsStoppedVar}
\leanlibdecl{Bandits.ArrayModel.arrayMeasure}
\leanlibdecl{Bandits.ArrayModel.eintegral_log_le_designGrowth}
\leanlibdecl{Bandits.ArrayModel.eintegral_log_le_designRate_mul_lintegral}
\leanlibdecl{Bandits.ArrayModel.eintegral_log_le_iInf_sum_mul_klDiv}
\leanlibdecl{LMLExplore.Identification.IdentTask.IsDeltaCorrectOnStop}
\leanlibdecl{LMLExplore.Identification.IdentTask.IsDeltaCorrectOnStop.klBer_div_designRate_le_expectedStoppingTime}
\leanlibdecl{LMLExplore.Identification.IdentTask.IsDeltaCorrectOnStop.klBer_le_designGrowth}
\leanlibdecl{LMLExplore.Identification.IdentTask.ae_eventually_stoppingTime_designLearning_le}
\leanlibdecl{LMLExplore.Identification.IdentTask.alt}
\leanlibdecl{LMLExplore.Identification.IdentTask.answerValue}
\leanlibdecl{LMLExplore.Identification.IdentTask.charTime}
\leanlibdecl{LMLExplore.Identification.IdentTask.charTime_eq_zero_of_cond_dirac_mixtures}
\leanlibdecl{LMLExplore.Identification.IdentTask.designRate_eq_inv_charTime_of_finite}
\leanlibdecl{LMLExplore.Identification.IdentTask.designRate_eq_inv_charTime_of_isCompact}
\leanlibdecl{LMLExplore.Identification.IdentTask.designRate_eq_inv_charTime_of_testEnvelope_eq}
\leanlibdecl{LMLExplore.Identification.IdentTask.designRate_le_inv_charTime}
\leanlibdecl{LMLExplore.Identification.IdentTask.exists_isExpert_determinesDesignRate_iff_exists_identAlg}
\leanlibdecl{LMLExplore.Identification.IdentTask.exists_isExpert_determinesDesignRate_of_absolutelyContinuous}
\leanlibdecl{LMLExplore.Identification.IdentTask.exists_isExpert_determinesDesignRate_of_forall_exists_etvDist_lt}
\leanlibdecl{LMLExplore.Identification.IdentTask.exists_isExpert_determinesDesignRate_of_isCompact}
\leanlibdecl{LMLExplore.Identification.IdentTask.exists_isExpert_determinesDesignRate_of_isDeltaCorrectOnStop}
\leanlibdecl{LMLExplore.Identification.IdentTask.exists_isExpert_determinesDesignRate_of_testEnvelope_eq}
\leanlibdecl{LMLExplore.Identification.IdentTask.isDeltaCorrectOnStop_designLearning}
\leanlibdecl{LMLExplore.Identification.IdentTask.stopsAS_designLearning}
\leanlibdecl{LMLExplore.Identification.IdentTask.tendsto_expectedStoppingTime_designLearning_div_log}
\leanlibdecl{LMLExplore.Identification.baiTask}
\leanlibdecl{LMLExplore.Identification.designGrowth_baiTask_restrict_eq_iInf_sum_mul_expFamilyDiv}
\leanlibdecl{LMLExplore.Identification.designLearning}
\leanlibdecl{LMLExplore.Identification.designRate_baiTask_restrict_eq_inv_charTime}
\leanlibdecl{LMLExplore.Identification.designRate_baiTask_unitIntervalLaws_eq_inv_charTime}
\leanlibdecl{LMLExplore.Identification.designRate_baiTask_unitIntervalLaws_le_log_two}
\leanlibdecl{LMLExplore.Identification.designRate_baiTask_unitIntervalLaws_pos}
\leanlibdecl{LMLExplore.Identification.exists_identAlg_isDeltaPAC_attainsCharTime_baiTask_unitIntervalLaws}
\leanlibdecl{LMLExplore.Identification.exists_isExpert_determinesDesignRate_baiTask_restrict}
\leanlibdecl{LMLExplore.Identification.exists_isExpert_determinesDesignRate_baiTask_unitIntervalLaws}
\leanlibdecl{LMLExplore.Identification.klBer_measureReal_histOutputMeasure_le}
\leanlibdecl{LMLExplore.klDiv_bernoulliMeasure}
\leanlibdecl{Learning.IdentAlg.IsLevelTest.toENNReal_log_inv_div_designRate_le_expectedStoppingTime}
\leanlibdecl{Learning.IsAlgEnvSeq.eintegral_log_le_designGrowth}
\leanlibdecl{Learning.IsAlgEnvSeq.eintegral_log_le_designRate_mul_lintegral}
\leanlibdecl{Learning.IsAlgEnvSeq.eintegral_log_le_iInf_sum_mul_klDiv}
\leanlibdecl{MeasureTheory.IsTVSeparable.exists_isProbabilityMeasure_absolutelyContinuous}
\leanlibdecl{MeasureTheory.countablyAdditivePart}
\leanlibdecl{MeasureTheory.isTVSeparable_setOf_absolutelyContinuous}
\leanlibdecl{MeasureTheory.seqTauEnvelope}
\leanlibdecl{MeasureTheory.seqTauEnvelope_le}
\leanlibdecl{MeasureTheory.seqTauEnvelope_le_liminf}
\leanlibdecl{MeasureTheory.tauEnvelope}
\leanlibdecl{MeasureTheory.tauNbhdInf}
\leanlibdecl{ProbabilityTheory.AttainsBipolarRate}
\leanlibdecl{ProbabilityTheory.IsEProcess}
\leanlibdecl{ProbabilityTheory.IsEProcess.ae_limsup_log_div_le_bipolarRate}
\leanlibdecl{ProbabilityTheory.IsEProcess.eintegral_log_stoppedValue_le_mul_bipolarRate}
\leanlibdecl{ProbabilityTheory.IsEProcess.isEVar_stoppedValue}
\leanlibdecl{ProbabilityTheory.IsEProcess.isLevelStoppingTime_hittingAfter}
\leanlibdecl{ProbabilityTheory.IsEVar}
\leanlibdecl{ProbabilityTheory.IsLevelStoppingTime}
\leanlibdecl{ProbabilityTheory.IsNumeraire}
\leanlibdecl{ProbabilityTheory.IsPVar}
\leanlibdecl{ProbabilityTheory.IsTestSupermartingale}
\leanlibdecl{ProbabilityTheory.NoArbitrageOn}
\leanlibdecl{ProbabilityTheory.absolutelyContinuousSet_of_klInf_ne_top}
\leanlibdecl{ProbabilityTheory.ae_eventually_log_le_log_numeraire_bind_add}
\leanlibdecl{ProbabilityTheory.ae_limsup_log_div_le_bipolarRate}
\leanlibdecl{ProbabilityTheory.ae_limsup_log_inv_div_le_bipolarRate}
\leanlibdecl{ProbabilityTheory.ae_tendsto_log_numeraire_bind_div_bipolarRate}
\leanlibdecl{ProbabilityTheory.ae_tendsto_log_numeraire_div_bipolarRate}
\leanlibdecl{ProbabilityTheory.arrayLaw}
\leanlibdecl{ProbabilityTheory.betPayoff}
\leanlibdecl{ProbabilityTheory.bipolarRate}
\leanlibdecl{ProbabilityTheory.bipolarRate_anti}
\leanlibdecl{ProbabilityTheory.bipolarRate_cond_dirac_mixtures}
\leanlibdecl{ProbabilityTheory.bipolarRate_cond_dirac_mixtures_eq_klIntegral}
\leanlibdecl{ProbabilityTheory.bipolarRate_coset_mixtures}
\leanlibdecl{ProbabilityTheory.bipolarRate_eq_iInf_generalizedNullLaws}
\leanlibdecl{ProbabilityTheory.bipolarRate_eq_iSup_iInf_klDiv_map}
\leanlibdecl{ProbabilityTheory.bipolarRate_eq_iSup_tauEnvelope_div}
\leanlibdecl{ProbabilityTheory.bipolarRate_eq_klInf_iidSaturation}
\leanlibdecl{ProbabilityTheory.bipolarRate_eq_klInf_of_finite}
\leanlibdecl{ProbabilityTheory.bipolarRate_eq_klInf_of_finite_measurableSet}
\leanlibdecl{ProbabilityTheory.bipolarRate_eq_klInf_of_forall_exists_forall_le}
\leanlibdecl{ProbabilityTheory.bipolarRate_eq_klInf_of_klInf_le_maxLogGrowth_one}
\leanlibdecl{ProbabilityTheory.bipolarRate_eq_klInf_pointwiseClosure}
\leanlibdecl{ProbabilityTheory.bipolarRate_finitelySupported_mixtures_eq_zero}
\leanlibdecl{ProbabilityTheory.bipolarRate_le_klInf}
\leanlibdecl{ProbabilityTheory.bipolarRate_le_seqTauEnvelope}
\leanlibdecl{ProbabilityTheory.bipolarRate_singleton}
\leanlibdecl{ProbabilityTheory.blockLaws}
\leanlibdecl{ProbabilityTheory.closedNullTwoSources}
\leanlibdecl{ProbabilityTheory.constraintBets}
\leanlibdecl{ProbabilityTheory.constraintNull}
\leanlibdecl{ProbabilityTheory.convexHull_subset_effectiveSet}
\leanlibdecl{ProbabilityTheory.designGrowth}
\leanlibdecl{ProbabilityTheory.designGrowth_eq_weightedKLInf_of_finite}
\leanlibdecl{ProbabilityTheory.designGrowth_eq_weightedKLInf_of_isCompact}
\leanlibdecl{ProbabilityTheory.designGrowth_eq_weightedKLInf_of_testEnvelope_eq}
\leanlibdecl{ProbabilityTheory.designGrowth_le_designRate_mul}
\leanlibdecl{ProbabilityTheory.designGrowth_le_weightedKLInf}
\leanlibdecl{ProbabilityTheory.designRate}
\leanlibdecl{ProbabilityTheory.designRate_closedNullTwoSources_bernoulli}
\leanlibdecl{ProbabilityTheory.designRate_cond_dirac_mixtures}
\leanlibdecl{ProbabilityTheory.designRate_eq_iSup_bipolarRate}
\leanlibdecl{ProbabilityTheory.designRate_eq_iSup_iInf_sum_mul_klIntegral_of_countable}
\leanlibdecl{ProbabilityTheory.designRate_eq_iSup_weightedKLInf_of_finite}
\leanlibdecl{ProbabilityTheory.designRate_eq_iSup_weightedKLInf_of_testEnvelope_eq}
\leanlibdecl{ProbabilityTheory.designRate_le_iSup_weightedKLInf}
\leanlibdecl{ProbabilityTheory.designRate_unique}
\leanlibdecl{ProbabilityTheory.designValue}
\leanlibdecl{ProbabilityTheory.designValue_anti}
\leanlibdecl{ProbabilityTheory.designValue_le_mul_bipolarRate_of_forall_ne}
\leanlibdecl{ProbabilityTheory.designValue_le_sum_mul_klDiv}
\leanlibdecl{ProbabilityTheory.designValue_mono}
\leanlibdecl{ProbabilityTheory.designValue_zero}
\leanlibdecl{ProbabilityTheory.effectiveSet}
\leanlibdecl{ProbabilityTheory.eintegral_log_ofReal_one_add_lt_iSup_of_not_absolutelyContinuousSet}
\leanlibdecl{ProbabilityTheory.exists_attainsBipolarRate_tfae}
\leanlibdecl{ProbabilityTheory.exists_coset_mixture_forall_abs_integral_sub_le}
\leanlibdecl{ProbabilityTheory.exists_iSup_integral_div_eq_bipolarRate}
\leanlibdecl{ProbabilityTheory.exists_isEProcess_ae_tendsto_log_div_bipolarRate}
\leanlibdecl{ProbabilityTheory.exists_isEProcess_attainsBipolarRate_of_le_iSup}
\leanlibdecl{ProbabilityTheory.exists_isEProcess_tendsto_hittingAfter_div_log}
\leanlibdecl{ProbabilityTheory.exists_isEProcess_tendsto_hittingAfter_div_log_of_le_iSup}
\leanlibdecl{ProbabilityTheory.exists_isLevelStoppingTime_limsup_lintegral_div_log_le}
\leanlibdecl{ProbabilityTheory.exists_mem_constraintBets_eintegral_log_eq_klInf}
\leanlibdecl{ProbabilityTheory.exists_mem_generalizedNullLaws_bipolarRate_eq}
\leanlibdecl{ProbabilityTheory.exists_mem_pointwiseClosure_bipolarRate_eq_klIntegral}
\leanlibdecl{ProbabilityTheory.generalizedNullLaws}
\leanlibdecl{ProbabilityTheory.iInf_iSup_betPayoff_sampleNull_eq_mul_klInf}
\leanlibdecl{ProbabilityTheory.iSup_eintegral_log_ofReal_one_add_eq_top}
\leanlibdecl{ProbabilityTheory.iSup_iInf_betPayoff_sampleNull_eq_maxLogGrowth}
\leanlibdecl{ProbabilityTheory.iSup_testEnvelope_le_designRate}
\leanlibdecl{ProbabilityTheory.iSup_weightedKLInf_closedNullTwoSources_bernoulli}
\leanlibdecl{ProbabilityTheory.iidNull}
\leanlibdecl{ProbabilityTheory.iidSaturation}
\leanlibdecl{ProbabilityTheory.instancePointwiseClosure_closedNullTwoSources}
\leanlibdecl{ProbabilityTheory.integrable_posLog_of_klInf_constraintNull_ne_top}
\leanlibdecl{ProbabilityTheory.isClosed_cond_dirac_mixtures}
\leanlibdecl{ProbabilityTheory.isEVar_meanZeroPosVarNull_iff}
\leanlibdecl{ProbabilityTheory.isEVar_ofReal_one_add_of_mem_constraintBets}
\leanlibdecl{ProbabilityTheory.isPVar_inv_numeraire}
\leanlibdecl{ProbabilityTheory.klInf}
\leanlibdecl{ProbabilityTheory.klInf_cond_dirac_mixtures}
\leanlibdecl{ProbabilityTheory.klInf_constraintNull_eq_iSup_eintegral_log}
\leanlibdecl{ProbabilityTheory.klInf_constraintNull_eq_maxEPower}
\leanlibdecl{ProbabilityTheory.klInf_constraintNull_eq_maxEPower_of_klInf_ne_top}
\leanlibdecl{ProbabilityTheory.klInf_constraintNull_le_maxEPower_of_noArbitrageOn}
\leanlibdecl{ProbabilityTheory.klInf_constraintNull_lt_top_iff}
\leanlibdecl{ProbabilityTheory.klInf_coset_mixtures}
\leanlibdecl{ProbabilityTheory.klInf_finitelySupported_mixtures}
\leanlibdecl{ProbabilityTheory.klIntegral}
\leanlibdecl{ProbabilityTheory.maxEPower_constraintNull_eq_iSup_eintegral_log}
\leanlibdecl{ProbabilityTheory.maxEPower_constraintNull_le_iSup_eintegral_log_of_noArbitrageOn}
\leanlibdecl{ProbabilityTheory.maxEPower_eq_zero_of_mem_effectiveSet}
\leanlibdecl{ProbabilityTheory.maxEPower_le_tauEnvelope_klInf}
\leanlibdecl{ProbabilityTheory.maxLogGrowth}
\leanlibdecl{ProbabilityTheory.maxLogGrowth_add_le}
\leanlibdecl{ProbabilityTheory.maxLogGrowth_designLaw}
\leanlibdecl{ProbabilityTheory.maxLogGrowth_eq_mul_of_klInf_le_maxLogGrowth_one}
\leanlibdecl{ProbabilityTheory.maxLogGrowth_finitelySupported_mixtures_eq_zero}
\leanlibdecl{ProbabilityTheory.maxLogGrowth_le_eintegral_log_numeraire_bind_add}
\leanlibdecl{ProbabilityTheory.maxLogGrowth_le_tauEnvelope}
\leanlibdecl{ProbabilityTheory.maxLogGrowth_meanZeroPosVarNull}
\leanlibdecl{ProbabilityTheory.maxLogGrowth_one}
\leanlibdecl{ProbabilityTheory.maxLogGrowth_one_coset_mixtures_eq_zero}
\leanlibdecl{ProbabilityTheory.maxLogGrowth_one_le_bipolarRate}
\leanlibdecl{ProbabilityTheory.mem_constraintBets_iff}
\leanlibdecl{ProbabilityTheory.mem_constraintNull_iff}
\leanlibdecl{ProbabilityTheory.mem_effectiveSet_sampleNull_iff_exists_le_lintegral_pi}
\leanlibdecl{ProbabilityTheory.noArbitrageOn_iff}
\leanlibdecl{ProbabilityTheory.not_absolutelyContinuous_cond_dirac_mixture}
\leanlibdecl{ProbabilityTheory.not_exists_forall_bipolarRate_eq_envelopes}
\leanlibdecl{ProbabilityTheory.numeraire}
\leanlibdecl{ProbabilityTheory.numeraire_sampleNull_constraintNull_ae_eq_prod}
\leanlibdecl{ProbabilityTheory.partitionDivergence}
\leanlibdecl{ProbabilityTheory.partitionDivergence_add_le_of_mem_generalizedNullLaws}
\leanlibdecl{ProbabilityTheory.pointwiseClosure}
\leanlibdecl{ProbabilityTheory.ripr}
\leanlibdecl{ProbabilityTheory.sampleNull}
\leanlibdecl{ProbabilityTheory.seqTauEnvelope_klInf_coset_mixtures}
\leanlibdecl{ProbabilityTheory.seqTauEnvelope_klInf_finitelySupported_mixtures}
\leanlibdecl{ProbabilityTheory.tauEnvelope_klInf_coset_mixtures_eq_zero}
\leanlibdecl{ProbabilityTheory.tauEnvelope_klInf_finitelySupported_mixtures_eq_zero}
\leanlibdecl{ProbabilityTheory.tauEnvelope_klInf_le_bipolarRate}
\leanlibdecl{ProbabilityTheory.tauEnvelope_le_mul_bipolarRate}
\leanlibdecl{ProbabilityTheory.tendsto_eintegral_log_numeraire_bind_div_bipolarRate}
\leanlibdecl{ProbabilityTheory.tendsto_iInf_expectedStoppingTime_div_log}
\leanlibdecl{ProbabilityTheory.tendsto_iSup_iInf_betPayoff_sampleNull_div_bipolarRate}
\leanlibdecl{ProbabilityTheory.tendsto_maxLogGrowth_div_bipolarRate}
\leanlibdecl{ProbabilityTheory.tendsto_neg_log_minTestSize_div_bipolarRate}
\leanlibdecl{ProbabilityTheory.tendsto_partitionDivergence_div_of_mem_generalizedNullLaws}
\leanlibdecl{ProbabilityTheory.tendsto_tauEnvelope_div_bipolarRate}
\leanlibdecl{ProbabilityTheory.testEnvelope_le_designGrowth}
\leanlibdecl{ProbabilityTheory.toENNReal_log_inv_div_bipolarRate_le_lintegral}
\renewcommand{\leanrepocommit}{1fc34899ff0dab7d4f2a8400f634bd525a67a9a1}
\renewcommand{\leanrepocommitshort}{1fc34899ff0d}
\leanrepodecl{BanditRate.bitLaw_eq_withDensity}{BanditRate/DominatedSeparable.lean}{163}
\leanrepodecl{BanditRate.designRate_mul_lt_eintegral_log_of_stopSet_empty}{BanditRate/DesignTesting.lean}{43}
\leanrepodecl{BanditRate.exists_isMinOn_sum_mul_klIntegral_instancePointwiseClosure}{BanditRate/DesignComplements.lean}{214}
\leanrepodecl{BanditRate.klDiv_fairCoins_digitLaw}{BanditRate/UniversalExamples.lean}{283}
\leanrepodecl{BanditRate.klInf_constraintNull_halfMeanConstraint}{BanditRate/ConstraintSlack.lean}{269}
\leanrepodecl{BanditRate.limsup_eintegral_log_numeraire_digitPrior_div_le}{BanditRate/UniversalExamples.lean}{571}
\leanrepodecl{BanditRate.log_two_lt_klDiv_of_mem_constraintNull_halfMeanConstraint}{BanditRate/ConstraintSlack.lean}{181}
\leanrepodecl{BanditRate.maxEPower_expDyadicLaw_eq_zero_and_klInf_eq_top}{BanditRate/ConstraintUnbounded.lean}{196}
\leanrepodecl{BanditRate.maxLogGrowth_two_cosetNull_zero}{BanditRate/Envelopes.lean}{63}
\leanrepodecl{BanditRate.not_exists_isEProcess_attainsBipolarRate_bitLaw}{BanditRate/DominatedSeparable.lean}{357}
\leanrepodecl{BanditRate.not_exists_isLevelStoppingTime_forall_bitLaw}{BanditRate/DominatedSeparable.lean}{395}
\leanrepodecl{BanditRate.not_forall_absolutelyContinuous_halfDiracNull}{BanditRate/ConvexUndominatedGap.lean}{73}
\leanrepodecl{BanditRate.not_integrable_id_cauchyMeasure_and_klInf_eq_zero}{BanditRate/ConstraintUnbounded.lean}{160}
\leanrepodecl{BanditRate.not_isTVSeparable_range_bitLaw}{BanditRate/DominatedSeparable.lean}{306}
\leanrepodecl{BanditRate.tendsto_digitLaw_fairCoins}{BanditRate/UniversalExamples.lean}{240}
\leanrepodecl{BanditRate.tvDist_bitLaw}{BanditRate/DominatedSeparable.lean}{266}

\newcommand{\leanlibraryurl}{https://leanmachinelearning.org/library/\#/d/}
\newcommand{\leanrepo}{https://github.com/RemyDegenne/bandit-rate}
\newcommand{\leanrepourl}{\leanrepo/blob/\leanrepocommit/}
\newcommand{\leanitem}[1]{%
  \ifcsname leanlib@\detokenize{#1}\endcsname
    \href{\leanlibraryurl\detokenize{#1}}{\expandafter\leanname\expandafter{\detokenize{#1}}}%
  \else\ifcsname leanrepo@\detokenize{#1}\endcsname
    \href{\leanrepourl\csname leanrepo@\detokenize{#1}\endcsname}%
      {\expandafter\leanname\expandafter{\detokenize{#1}}}%
  \else
    \expandafter\leanname\expandafter{\detokenize{#1}}%
  \fi\fi}
\newcommand{\leansep}{}
\newcommand{\leanlist}[1]{\renewcommand{\leansep}{}%
  \forcsvlist{\leanlistitem}{#1}}
\newcommand{\leanlistitem}[1]{\leansep\leanitem{#1}\renewcommand{\leansep}{,\ }}

\makeatletter
\newcommand{\leanlastlabel}{}
\def\lean@labelplain#1{\lean@origlabel{#1}\gdef\leanlastlabel{#1}}
\def\lean@labelopt[#1]#2{\lean@origlabel[#1]{#2}\gdef\leanlastlabel{#2}}
\AtBeginDocument{\let\lean@origlabel\label
  \renewcommand{\label}{\@ifnextchar[\lean@labelopt\lean@labelplain}}
\makeatother
\newcommand{\leanmark}[2]{\ifvmode\noindent\fi\unskip\nobreak\hfill\mbox{\normalfont\upshape\footnotesize
  \textsf{\hyperlink{leanrow.#1}{#2}}}}
\newcommand{\leanpayload}{}
\newcommand{\leandiffpayload}{}
\newcommand{\lean}[1]{\xdef\leantarget{\leanlastlabel}\gdef\leanpayload{\leanmark{\leantarget}{Lean}}\ignorespaces}
\newcommand{\leanplanned}[1]{\xdef\leantarget{\leanlastlabel}\gdef\leanpayload{\leanmark{\leantarget}{\textcolor{draft}{Lean (in progress)}}}\ignorespaces}

\newif\ifdraft \draftfalse

\newcommand{\flushlean}{\leanpayload\leandiffpayload\gdef\leanpayload{}\gdef\leandiffpayload{}}

\newcommand{\E}{\mathbb{E}}
\newcommand{\Prob}{\mathbb{P}}
\newcommand{\R}{\mathbb{R}}
\newcommand{\N}{\mathbb{N}}
\newcommand{\ind}{\mathbf{1}}
\newcommand{\dd}{\mathrm{d}}
\newcommand{\cP}{\mathcal{P}}
\newcommand{\cQ}{\mathcal{Q}}
\newcommand{\cE}{\mathcal{E}}
\newcommand{\cF}{\mathcal{F}}
\newcommand{\cG}{\mathcal{G}}
\newcommand{\cX}{\mathcal{X}}
\newcommand{\cA}{\mathcal{A}}
\newcommand{\cS}{\mathcal{S}}
\newcommand{\cM}{\mathcal{M}}

\newcommand{\cT}{\mathcal{T}}
\newcommand{\cH}{\mathcal{H}}
\newcommand{\cC}{\mathcal{C}}
\newcommand{\cI}{\mathcal{I}}

\newcommand{\cY}{\mathcal{Y}}
\newcommand{\cU}{\mathcal{U}}

\newcommand{\cB}{\mathcal{B}}
\DeclareMathOperator{\KL}{KL}
\DeclareMathOperator{\KLinf}{KL_{\inf}}
\DeclareMathOperator{\kl}{kl}
\DeclareMathOperator{\eff}{eff}

\DeclareMathOperator{\supp}{supp}

\DeclareMathOperator{\Var}{Var}
\DeclareMathOperator{\Ber}{Ber}
\DeclareMathOperator{\Alt}{Alt}

\newcommand{\ba}{\mathrm{ba}}

\ShortHeadings{The optimal rates of sequential testing and bandit identification}{Degenne and Serr\'e}

\begin{document}

\title{The optimal rates of sequential testing and bandit identification}
\author{\name R\'emy Degenne \email remy.degenne@inria.fr \\
       \name Ga\"etan Serr\'e \email gaetan.serre@inria.fr \\
       \addr Univ. Lille, Inria, CNRS, Centrale Lille, UMR 9189-CRIStAL \\
       Lille, France}
\date{December 2026}
\maketitle
\thispagestyle{firstpage}

\begin{abstract}%
In sequential testing with independent observations from an alternative $Q$ and a composite null $\mathcal{P}$, the classical constant is the smallest relative entropy $\mathrm{KL}_{\inf}(Q, \mathcal{P})$.
The constants of best-arm identification are also built from it.
That constant is the min-max value of a game between e-variables and null laws.
Ram and Ramdas (2026) showed that the best growth rate of e-processes is instead the bipolar rate $d_\star(Q, \mathcal{P})$, which is the limit of the normalized max-min values of the same game.
We show that beyond that growth rate, the max-min constants govern sequential statistics in two settings.
For one stream of observations, the expected logarithm of any e-process at a stopping time $\tau$ with finite mean is at most $d_\star\,\mathbb{E}_Q[\tau]$, and $d_\star$ is the exponent of Stein's lemma for a composite null.
When the statistician chooses which of $K$ sources to observe (bandit identification), the constant is the best rate $D^\star$ over designs that sample in fixed blocks.
No adaptive sampling rule can beat that rate, which can be smaller than the constant $1/T^\star$ of bandit theory.
A single algorithm attains it at all the instances of any dominated model on a countably generated space.
In each setting, we give conditions under which the two constants are equal, and explicit models in which they differ.
All the results of the main text are proved in Lean.

\end{abstract}


\tableofcontents

\section{Introduction}\label{sec:intro}

Sequential tests let the statistician choose the number of observations from the data, while keeping the probability of a false rejection below a prescribed level.
Their theory goes back to the sequential probability ratio test of \citet{wald1945sequential} for simple hypotheses, and to the tests of power one and the confidence sequences of Robbins, Darling, Siegmund and Lai \citep{darling1967confidence,darling1968some,robbins1970statistical,robbins1974expected,lai1977power}, whose validity rests on the maximal inequality of \citet{ville1939etude} for nonnegative supermartingales.
In recent years, these tools have been recast in terms of e-values, test martingales and e-processes, which measure the evidence against a null and remain valid under optional stopping and optional continuation \citep{shafer2011test,vovk2021evalues,shafer2021testing,howard2021timeuniform,ruf2023composite,grunwald2024safe}.
That point of view led to general constructions, such as testing by betting \citep{shafer2021testing,waudbysmith2024estimating} and universal inference \citep{wasserman2020universal}, and to notions of optimality, such as admissibility \citep{ramdas2020admissible} and the growth-rate optimality of \citet{grunwald2024safe}.
The latter measures the power of an e-variable by its expected logarithm under the alternative, as in the betting criterion of \citet{kelly1956new}.
For a composite null, the optimal e-variable is then the numeraire, or reverse information projection \citep{lardy2024reverse,larsson2025numeraire}.
We refer to the survey of \citet{ramdas2023game}, to the book of \citet{ramdas2025hypothesis} and to the game-theoretic foundations of \citet{shafer2019game} for an introduction to the field.

Let $X_1, X_2, \dots$ be independent observations with law $Q$, and let $\cP$ be a set of laws (the null).
A sequential test of $\cP$ that is valid at all data-dependent times is built from an e-process.
An e-process is a nonnegative process whose value at any stopping time is an e-variable, in the sense that its expectation is at most one under all the laws of the null \citep{ramdas2023game,ramdas2025hypothesis}.
If we reject the null the first time the e-process exceeds $1/\alpha$, we obtain a test of level $\alpha$.
We are interested in the quantitative question of how fast the evidence can grow under $Q$, or equivalently of how many observations a test of level $\alpha$ needs.
For a null with a single law $P$, the answer is the relative entropy $\KL(Q, P)$.
Indeed, the likelihood ratio grows at that rate, and no test needs fewer than about $\log(1/\alpha)/\KL(Q, P)$ observations.
For a composite null, the natural candidate is the smallest relative entropy
\[
  \KLinf(Q, \cP) = \inf_{P \in \cP} \KL(Q, P),
\]
which is the constant that the literature on bandits uses throughout.
It appears in the lower bound of \citet{lai1985asymptotically} and \citet{burnetas1996optimal} on the regret, in the algorithms of \citet{honda2010asymptotically}, and in the characteristic time $T^\star$ of best-arm identification \citep{garivier2016optimal}.

\paragraph{A game with two values.}
We consider the game in which a statistician chooses a positive function $X$ of $n$ observations and Nature chooses a law $P \in \cP$.
The payoff is $\E_{Q^{\otimes n}}[\log X] - \log \E_{P^{\otimes n}}[X]$.
If Nature moves first, the statistician can adapt $X$ to the chosen law, and the value of the game is $n \KLinf(Q, \cP)$.
If the statistician moves first, then $X$ has to work against all the laws of the null at once.
The value is then $a_n(Q, \cP)$, the best expected logarithm of an e-variable for the null of $n$ i.i.d.\ observations (\cref{rate-and-entropy-game}).
The \emph{bipolar rate} is the limit of the normalized max--min values,
\[
  d_\star(Q, \cP) = \lim_{n \to \infty} \frac{a_n(Q, \cP)}{n} = \sup_{n \ge 1} \frac{a_n(Q, \cP)}{n},
\]
which was introduced by \citet{ram2026optimal} as the optimal growth rate of e-processes.
We always have $a_1 \le d_\star \le \KLinf$ (\cref{rate-chain}).
The two values differ because Nature commits to its choice: the null law is chosen once and generates all the observations, while $X$ is chosen once and must work against all of them.

\paragraph{The thesis of the paper.}
\citet{ram2026optimal} showed that the best growth rate of e-processes is the max--min value $d_\star$ instead of the min--max value $\KLinf$.
We show that the max--min value is also the constant of sequential statistics beyond that growth rate.
For one stream of observations, it is the constant of the stopping times, of the almost sure growth and of the error exponents.
It is also the constant of identification when the statistician chooses which source to observe, as in bandit identification.
We summarize the two settings in \cref{tab:thesis}.
In each setting, we prove a Wald inequality that bounds any procedure by the max--min constant, and we show that an algorithm or a test attains it.
The two constants are equal under conditions that cover the classical models, and we give explicit models in which they differ.
When they differ, no procedure attains the bounds written with $\KLinf$.

\begin{table}[ht]
\centering
\small
\renewcommand{\arraystretch}{1.25}
\setlength{\tabcolsep}{5pt}
\begin{tabular}{@{}>{\raggedright\arraybackslash}p{1.5cm}>{\raggedright\arraybackslash}p{2.4cm}%
  >{\raggedright\arraybackslash}p{1.4cm}>{\raggedright\arraybackslash}p{4.1cm}%
  >{\raggedright\arraybackslash}p{4.2cm}@{}}
\toprule
Setting & True constant & Classical & Equal when & Gap \\
\midrule
One stream & $d_\star$ \newline (\cref{sec:one-stream}) & $\KLinf$
  & finite alphabets; lower semicontinuity; constraint nulls under an integrability condition, where the game has a value at $n = 1$
    (\cref{sec:value})
  & a closed null on $\N$ with $d_\star = \log 2$, $\KLinf = \infty$ (\cref{rate-and-entropy-gap}) \\
Design & $D^\star$ \newline (\cref{sec:design}) & $1/T^\star$
  & finite alphabets; best arm in a one-parameter exponential family
  & $D^\star = \log 2$, $1/T^\star = \infty$ (\cref{design-vacuous}); $D^\star \approx 0.169 < \log(5/4)$
    (\cref{design-two-arms}) \\
\bottomrule
\end{tabular}
\caption{The two settings of the paper.
The second column is the constant that we prove to be the right one, and the third column is the classical constant.
For one stream, \citet{ram2026optimal} proved that $d_\star$ is the best growth rate in expectation at fixed times.
In \cref{sec:one-stream}, we add stopping times, almost sure growth, Stein's lemma and the slope of p-values.}
\label{tab:thesis}
\end{table}

\paragraph{Results for one stream.}
In \cref{sec:one-stream}, we show that any e-process $W$ for the i.i.d.\ null and any stopping time $\tau$ with $\E_Q[\tau] < \infty$ satisfy the Wald inequality $\E_Q[\log W_\tau] \le d_\star(Q, \cP) \, \E_Q[\tau]$ (\cref{rate-wald}).
As a consequence, a test of level $\alpha$ needs $\log(1/\alpha)/d_\star$ observations in expectation, and some tests attain that number to first order (\cref{rate-stopping,rate-tests}).
The rate $d_\star$ is also the almost sure growth rate of the numeraires, the exponent of Stein's lemma for a composite null and the best slope of p-values (\cref{rate-as-numeraire,rate-stein,rate-slope}).
In \cref{sec:value}, we show that $d_\star = \KLinf$ in three cases: under a lower semicontinuity of $\KLinf(\cdot, \cP)$ that needs no topology on the sample space, on any finite alphabet, and for nulls defined by finitely many constraints, under an integrability condition (\cref{rate-and-entropy-semicontinuity,rate-and-entropy-finite,betting-rate}).
For those nulls, one observation already attains the rate, with no constraint qualification.
We also give a closed null on $\N$ with $d_\star = \log 2$ and $\KLinf = \infty$ (\cref{rate-and-entropy-gap}).
In \cref{sec:universal}, we show that the numeraires against a prior grow at rate $d_\star$ on the Kullback--Leibler support of the prior (\cref{universal-mixture}), which settles a conjecture of \citet{ramdas2025hypothesis} with $d_\star$ in place of its constant $a_1$.

\paragraph{Results with a design.}
In \cref{sec:design}, an algorithm chooses which of $K$ arms to observe.
We show that any e-variable at a stopping time with finite mean satisfies a Wald inequality with the constant $D^\star$, which is the best rate per observation of the designs that sample the arms in fixed blocks (\cref{design-wald}).
This means that adaptive sampling does not beat the best fixed design.
That inequality contains both the one-stream inequality and the transportation lemma of \citet{kaufmann2016complexity}, and it gives the lower bound $\E_\mu[\tau] \ge \kl(\delta, 1 - \delta)/D^\star$ for identification, where $D^\star \le 1/T^\star(\mu)$ (\cref{design-identification}).
The constant $D^\star$ is exact for testing, and also for identification with countably many answers at all dominated instances, through an algorithm that learns the design (\cref{design-testing,design-learning-dominated}).
It equals $1/T^\star$ on finite alphabets and for the best arm in exponential families, and it is smaller in two models on countable alphabets (\cref{design-countable,design-expfam,design-vacuous,design-two-arms}).

\paragraph{Related work.}
\citet{ram2026optimal} introduced the bipolar rate $d_\star$, proved its superadditivity and the theorem that it is the best growth rate in expectation at fixed times, and showed that products of block e-variables grow almost surely at a rate within $\varepsilon$ of $d_\star$.
They also characterized the nulls and alternatives that admit a test of power one by the condition $d_\star > 0$.
They proved that $d_\star = \KLinf$ under weak lower semicontinuity on a Polish space, and that $a_1 = \KLinf$ for weakly compact convex nulls.
Their paper also contains the bounded-function formula for $a_1$, the best uniform growth rate over a class of alternatives, and examples of the gap between $d_\star$ and $\KLinf$.
Tests of power one against the complement of a weakly compact null are due to \citet{ram2026power}.
\citet{ramdas2026complete} characterized the classes of alternatives against which some e-process tends to infinity.
The second version of that paper, which is concurrent with this one, also characterizes the classes on which a single e-process attains the rate, gives a sufficient condition for it, and proves that the smallest expected number of observations of a test of level $\alpha$ is $(1 + o(1)) \log(1/\alpha)/d_\star$.
That version writes $\Gamma(Q)$ for $d_\star(Q, \cP)$.
\Cref{universal-countable,universal-family,rate-stopping,rate-tests} are our versions of these results.
The numeraire and the reverse information projection, on which all the optimal e-variables of the paper rest, are due to \citet{larsson2025numeraire} in the generality that we use, building on \citet{li1999estimation}, \citet{grunwald2024safe} and \citet{lardy2024reverse}.
The strong duality that we use for the rate on a general space is due to \citet{ram2026strong}, and the growth-rate optimality criterion is due to \citet{grunwald2024safe}.
Dual formulas for $\KLinf$ under constraints go back to \citet{honda2010asymptotically}.
They appear in \citet{agrawal2020optimal}, \citet{agrawal2025stopping}, \citet{shekhar2026dual} and \citet{wang2026certification}, under compactness assumptions or constraint qualifications that we do not need in \cref{betting-dual}.
The max--min game between experiments and alternatives that underlies $T^\star$ goes back to \citet{chernoff1959sequential}.
The characteristic time, its lower bound and Track-and-Stop are those of \citet{garivier2016optimal}, and the transportation lemma is that of \citet{kaufmann2016complexity}.

\paragraph{Lean libraries.}
All the numbered statements of \cref{sec:setting,sec:one-stream,sec:value,sec:universal,sec:design} have been implemented in the Lean theorem prover \citep{demoura2021lean4}, and thus all proofs are checked by Lean.
Our formalization relies on five libraries.
Mathlib \citep{mathlib2020lean} is the community library of formalized mathematics. For our needs, it notably provides measure theory and probability theory \citep{ying2023formalization,degenne2025markov}.
Statlib\footnote{\url{https://github.com/stat-lib/statlib}} is a community library of mathematical statistics.
In the process of preparing this work, we added to it the e-variables, the numeraire and its proof of existence, and the reverse information projection of \citet{larsson2025numeraire}.
Lean Machine Learning (LML)\footnote{\url{https://leanmachinelearning.org}} is a library of machine learning theory with two repositories: one for core definitions that are checked by humans, and one for AI developments.
Tau Ceti\footnote{\url{https://github.com/TauCetiProject/TauCeti}} is a library of formal mathematics written by AI agents, under roadmaps written and reviewed by people.
LMLExplore\footnote{\url{https://github.com/LeanMachineLearning/LMLExplore}} is the AI-generated part of Lean Machine Learning, built on the four others.
It is written in the same way as Tau Ceti: people write its roadmaps, AI agents write its code, and AI reviewers judge each change against fixed rubrics.
Most of the results of this paper are proved in LMLExplore, using definitions from Statlib and LML.
The other results, mainly the examples, are proved in the repository of the paper\footnote{\url{https://github.com/RemyDegenne/bandit-rate}, at the commit \texttt{\leanrepocommitshort}.}, on top of LMLExplore.
Each statement ends with a link \textsf{Lean} to its row in \cref{app:lean}, which gives the names of the Lean declarations that define or prove it.
The names of the declarations of Statlib, LML and LMLExplore are themselves links to their pages on the website of the LML library, and the names of the declarations of the repository of the paper are links to their source at that commit.

\paragraph{Use of AI and of Lean.}

The proofs of the results that are new in this paper were found and written with the help of AI models (Claude Opus 5.5 and Fable 5.2).
The core Lean definitions of e-variables, the numeraire and the reverse information projection were formalized by the authors, manually. Further Lean developments in LMLExplore and the paper's repository were written by AI agents.

The authors know the literature about the topic of this paper and they chose the questions, interpreted the AI results, and reacted to them by guiding the agents towards new directions.
For example, after seeing the importance of the value $d_\star$ in the e-process setting, they decided to investigate whether it also plays a role in bandit identification, leading to the main question of \cref{sec:design}.
However, once that question was formulated, the AI agents found the proofs of the main results.
The authors checked that the Lean code matches the definitions and the statements of the paper.
The Lean code was also used to let the agents have a global view of the literature and find reformulations and generalizations of the results.

\paragraph{Writing a paper about AI-assisted mathematics.} AI agents enable researchers to quickly produce proofs of new results, and to easily give several examples and counterexamples for every statement. 
All of that makes for a large amount of material that could overwhelm the reader and more generally the scientific community if it were presented in a single gigantic paper or in a series of smaller papers.
We intend however to write for humans, which means that we have to select what to present and how to present it.

First, the content of this paper is a selection of new results that we found interesting and that make for a coherent narrative, not all the facts that we proved in Lean. The LMLExplore repository contains many more new theorems about e-variables and e-processes, which we do not discuss here.

Second, we leverage the fact that Lean checks the proofs of the statements, by omitting the proofs of most theorems.
We only include proofs when the argument is of interest, that is, when the proof does not follow standard arguments. In those cases, the main paper contains proof ideas and the full proofs are in \cref{app:proofs}.
In traditional papers, many proofs are included only to convince the reader that the statements are true, not because the argument is interesting. Lean lets us omit those.
Each definition and theorem is linked to its Lean form in \cref{app:lean}.
\Cref{app:hypotheses} lists, for each main theorem, what shows that each hypothesis is needed.

\paragraph{Notation and reminders on measure theory.}
We denote by $(\cX, \cA)$ a measurable space (a set together with a $\sigma$-algebra of subsets).
For two measures, $Q \ll \rho$ means that $\rho(A) = 0$ implies $Q(A) = 0$.
A set of probability measures is \emph{dominated} if there exists a $\sigma$-finite measure $\rho$ such that $Q \ll \rho$ for all its members $Q$, which then have densities with respect to $\rho$.
Countable sets of laws, exponential families and all the laws on a countable space are dominated.
The set of all the laws on $[0, 1]$, which is the model of bounded bandits, is not dominated since it contains all the point masses.
We write $\mathrm{TV}(Q, R) = \sup_{A \in \cA} \lvert Q(A) - R(A) \rvert$.

We say that a measurable space is \emph{countably generated} if its $\sigma$-algebra is generated by a countable family of sets.
Unless we state otherwise, $\cX$ is an arbitrary measurable space, and a few results require it to be countably generated.
A \emph{Polish space} is a separable topological space whose topology is given by a complete metric.
A \emph{standard Borel space} is a measurable space that is isomorphic to a Borel subset of a Polish space (equivalently, of $[0, 1]$).
Any standard Borel space is countably generated.
The spaces of observations used in practice are almost always standard Borel: countable sets, $\R^d$, separable Banach spaces, spaces of continuous or càdlàg functions, and countable products of these.
Examples that are not countably generated are uncountable products such as $\{0, 1\}^{\R}$, and $\R$ with the Lebesgue measurable sets.
On a Polish space, $P_n$ converges \emph{weakly} to $P$ if $\int f \, \dd P_n \to \int f \, \dd P$ for all bounded continuous functions $f$.

\section{Setting and prior work}\label{sec:setting}

In this section, we describe the setting and we recall the objects that we use from prior work.
These are the e-variables and the numeraire, as in \citet{larsson2025numeraire} (\cref{sec:setting-evariables}), e-processes and sequential tests (\cref{sec:setting-time}), the bipolar rate $d_\star$ of \citet{ram2026optimal}, which is the first of the two constants of the thesis (\cref{sec:setting-rate}), and the model of adaptive sampling in which the characteristic time $T^\star$ of \citet{garivier2016optimal} is defined (\cref{sec:setting-design}).
The objects that are new in this paper are defined in the sections that use them.
As for all the statements of the paper, each definition has a link to its corresponding Lean declaration.

\subsection{E-variables}\label{sec:setting-evariables}

A \emph{null} $\cP$ is a nonempty set of probability measures on the measurable space $(\cX, \cA)$, and an \emph{alternative} is a probability measure $Q$.
Some of our statements allow the members of a null to be finite measures, and those statements say so explicitly.

\paragraph{Conventions.} E-variables take values in $[0, \infty]$.
Arithmetic in $[0, \infty]$ follows the conventions $0 \cdot \infty = 0$, $x / \infty = 0$ for all $x$, $x / 0 = \infty$ for $x > 0$ and $0 / 0 = 0$.
We set $\log 0 = -\infty$ and $\log \infty = \infty$.
For a measurable $E \ge 0$, the expectation $\E_Q[\log E]$ is the integral of the positive part of $\log E$ minus the integral of its negative part, and it is equal to $-\infty$ when both integrals are infinite.
The rates $d_\star$ and $\KLinf$ defined below can be infinite, and a bound such as $\E_Q[\log E_\tau] \le d_\star \, \E_Q[\tau]$ is read with the convention $0 \cdot \infty = 0$.
These conventions are those of the Lean libraries, which work in $[0, \infty]$ and in the extended reals.

\begin{definition}[E-variables]\label{defs-evariable}
\lean{ProbabilityTheory.IsEVar}
An \emph{e-variable} of $\cP$ is a measurable function $E : \cX \to [0, \infty]$ such that $\int E \, \dd P \le 1$ for all $P \in \cP$.
We denote by $\cE(\cP)$ the set of the e-variables of $\cP$.
\end{definition}

A large value of an e-variable is evidence against the null.
Indeed, by Markov's inequality, $P(E \ge 1/\alpha) \le \alpha$ for all $P \in \cP$.
The definition of e-variables involves the null only through the integrals under its members.

\begin{definition}[Effective null]\label{defs-effective}
\lean{ProbabilityTheory.effectiveSet}
The \emph{effective null} $\eff(\cP)$ is the set of the measures $\mu$ on $(\cX, \cA)$ such that $\int E \, \dd \mu \le 1$ for all $E \in \cE(\cP)$.
\end{definition}

The effective null contains $\cP$, its members have mass at most one, and it has the same e-variables as $\cP$ \citep{larsson2025numeraire}.
It can contain measures with mass less than one, and the closures of \cref{sec:value} are made of such measures.

\begin{definition}[Divergences]\label{defs-divergence}
\lean{ProbabilityTheory.klIntegral, ProbabilityTheory.klInf}
For finite measures $\mu$ and $\nu$ on $(\cX, \cA)$, the relative entropy is $\KL(\mu, \nu) = \int \log(\dd \mu / \dd \nu) \, \dd \mu$ if $\mu \ll \nu$, and $\infty$ otherwise.
The negative part of the integrand is integrable, hence $\KL(\mu, \nu) \in (-\infty, \infty]$.
The \emph{smallest relative entropy} from a probability measure $Q$ to $\cP$ is

\[
  \KLinf(Q, \cP) = \inf_{P \in \cP} \KL(Q, P) \in [0, \infty].
\]
For $p, q \in [0, 1]$, we write $\kl(p, q) = p \log(p / q) + (1 - p) \log((1 - p) / (1 - q))$ for the relative entropy between Bernoulli laws.
\end{definition}

For probability measures, $\KL$ is the usual relative entropy.
For a probability measure $Q$, we have $\KL(Q, \nu) \ge \log(1/\nu(\cX)) \ge 0$ when $\nu$ has mass at most one, while $\KL(Q, \nu)$ can be negative when $\nu$ has mass above one.
We use the relative entropy with a second argument of mass below one in several places: in the reverse information projection below, and in the closures of the null in \cref{sec:value}.

The smallest relative entropy $\KLinf$ is the classical constant of the thesis.
Against a single law $P$, the likelihood ratio is the best e-variable, and its expected logarithm is $\KL(Q, P)$.
The lower bounds of the literature on composite nulls and on bandits are also written with $\KLinf$.
For a composite null, the best e-variable is the numeraire.

\begin{definition}[Numeraire]\label{defs-numeraire}
\lean{ProbabilityTheory.IsNumeraire, ProbabilityTheory.numeraire, ProbabilityTheory.ripr}
A \emph{numeraire} of $\cP$ against $Q$ is an e-variable $E^\star \in \cE(\cP)$ such that
\[
  \int \frac{F}{E^\star} \, \dd Q \le Q\{0 < E^\star < \infty\} \qquad \text{for every } F \in \cE(\cP).
\]
The \emph{reverse information projection} of $Q$ on $\cP$ is the measure $\mu^\star = Q / E^\star$, which has density $1 / E^\star$ with respect to $Q$.
\end{definition}

The definition of \citet{larsson2025numeraire} might look different: they have 1 at the r.h.s.\ of the inequality instead of $Q\{0 < E^\star < \infty\}$.
The difference is only due to different conventions about the value of $\infty/\infty$.
\citet{larsson2025numeraire} showed that a numeraire exists for all nulls and alternatives, that it is unique $Q$-almost surely, that it maximizes $\E_Q[\log E]$ over $E \in \cE(\cP)$, and that $\mu^\star$ belongs to $\eff(\cP)$.
As a consequence, the best expected logarithm of an e-variable is attained, and it is equal to $\KL(Q, \mu^\star) = \min_{\mu \in \eff(\cP)} \KL(Q, \mu)$.
These results are formalized in Statlib.

\subsection{Sequential tests}\label{sec:setting-time}

\begin{definition}[Stopping times and e-processes]\label{defs-eprocess}
\lean{ProbabilityTheory.IsEProcess, ProbabilityTheory.IsTestSupermartingale}
Let $(\Omega, \cF)$ be a measurable space and $(\cF_n)_{n \ge 0}$ a filtration, that is, an increasing sequence of sub-$\sigma$-algebras of $\cF$.
We say that a process $(E_n)_{n \ge 0}$ is \emph{adapted} if $E_n$ is $\cF_n$-measurable for all $n$.
A \emph{stopping time} is a map $\tau : \Omega \to \N \cup \{\infty\}$ such that $\{\tau \le n\} \in \cF_n$ for all $n \ge 0$.
An \emph{e-process} for a set $\cP$ of probability measures on $(\Omega, \cF)$ is an adapted process $(E_n)_{n \ge 0}$ with values in $[0, \infty]$ such that $\E_P[E_\tau] \le 1$ for all $P \in \cP$ and all finite stopping times $\tau$.
A \emph{test supermartingale} for $\cP$ is an adapted process with values in $[0, \infty]$ which, under any $P \in \cP$, is a supermartingale with $\E_P[E_0] \le 1$.
\end{definition}

The Lean definition of an e-process requires the inequality for bounded stopping times.
The inequality for finite stopping times then follows by Fatou's lemma (\leanitem{ProbabilityTheory.IsEProcess.isEVar_stoppedValue}).
By optional stopping, any test supermartingale is an e-process, but the converse is false.
An e-process is an e-variable at any data-dependent time, and this is what makes it a sequential test.
Indeed, stopping the first time $E_n \ge 1/\alpha$ gives a test of level $\alpha$.

The Lean formalization uses the following remark several times.
Equip $\N \times \Omega$ with the optional $\sigma$-algebra, whose measurable sets are the sets $B$ such that $\{\omega : (n, \omega) \in B\} \in \cF_n$ for all $n$.
For $P \in \cP$ and a finite stopping time $\tau$, let $P^\tau$ be the image of $P$ by $\omega \mapsto (\tau(\omega), \omega)$.
Then $E$ is an e-process for $\cP$ if and only if $(n, \omega) \mapsto E_n(\omega)$ is an e-variable for the null $\{P^\tau : P \in \cP,\ \tau \text{ a finite stopping time}\}$ (\citealt[Section~3]{koolen2022logoptimal}; \citealt[Sections~3 and S2.1]{corenflos2026iterated}).
Indeed, the measurable functions for that $\sigma$-algebra are the adapted processes, and $\int E \, \dd P^\tau = \E_P[E_\tau]$.
For example, the existence of an e-process that maximizes $\E_Q[\log E_\sigma]$, for a given $Q$ and a given finite stopping time $\sigma$, follows from the existence of a numeraire of that null against $Q^\sigma$.

\begin{definition}[Samples and i.i.d.\ nulls]\label{defs-iid}
\lean{ProbabilityTheory.sampleNull, ProbabilityTheory.iidNull}
For a probability measure $P$, we denote by $P^{\otimes n}$ the law on $\cX^n$ of $n$ independent observations from $P$, and by $P^{\otimes \N}$ the law on $\cX^{\N}$ of an infinite i.i.d.\ sequence.
The null of an i.i.d.\ sample of size $n$ is $\cP^{\otimes n} = \{P^{\otimes n} : P \in \cP\}$, and the \emph{i.i.d.\ null} of $\cP$ is $\{P^{\otimes \N} : P \in \cP\}$, a null on $\cX^{\N}$ with the filtration of the observations.
\end{definition}

The null $\cP^{\otimes n}$ is not the set of all products of members of $\cP$, and it is not convex.
Under that null, Nature chooses one law at time zero and then keeps it.
The fact that Nature keeps the same law is the reason why the rate of \cref{sec:setting-rate} can differ from the relative entropy.

In \cref{sec:one-stream,sec:value,sec:universal}, the observations $X_1, X_2, \dots$ are the coordinates of $\cX^{\N}$ and $\cF_n = \sigma(X_1, \dots, X_n)$.
The null of the sequence is the i.i.d.\ null of $\cP$, and the expectations $\E_Q$ are under $Q^{\otimes \N}$.

\begin{definition}[Sequential test]\label{power-one-test}
\lean{ProbabilityTheory.IsLevelStoppingTime}
A \emph{sequential test} is a stopping time $\tau$ of $(\cF_n)$.
The test rejects the null when it stops, and it has \emph{level} $\alpha$ if $\sup_{P \in \cP} P^{\otimes \N}(\tau < \infty) \le \alpha$.
\end{definition}

\begin{definition}[P-variable]\label{calibration-pvariable}
\lean{ProbabilityTheory.IsPVar}
A \emph{p-variable} of $\cP$ is a measurable function $p : \cX \to [0, \infty]$ such that $P(p \le u) \le u$ for all $P \in \cP$ and all $u \in [0, \infty]$.
\end{definition}

For a null of probability measures, only the levels $u \in (0, 1)$ matter in that definition.
By Markov's inequality, the inverse $1/E$ of an e-variable is a p-variable.

\subsection{The bipolar rate}\label{sec:setting-rate}

We now ask how fast the evidence against the i.i.d.\ null can grow under $Q$.
With a number $n$ of observations fixed in advance, the best that an e-variable can achieve is the following value.
\citet{ram2026optimal} took its growth per observation as the optimal growth rate of e-processes.

\begin{definition}[The value of $n$ observations]\label{rate-an}
\lean{ProbabilityTheory.maxLogGrowth}
For $n \ge 0$,
\[
  a_n(Q, \cP) = \sup\bigl\{\E_{Q^{\otimes n}}[\log E] : E \in \cE(\cP^{\otimes n})\bigr\} \in [0, \infty].
\]
\end{definition}

Since the constant $1$ is an e-variable, we have $a_n \ge 0$.
A larger null has fewer e-variables, hence $a_n$ decreases when $\cP$ grows.
By the results quoted after \cref{defs-numeraire}, the supremum is attained by the numeraire $E^\star_n$ of $\cP^{\otimes n}$ against $Q^{\otimes n}$, and $a_n$ is the smallest value of $\KL(Q^{\otimes n}, \mu)$ over the effective null of $\cP^{\otimes n}$.
That effective null contains the mixtures $\int P^{\otimes n} \, \pi(\dd P)$, which are not product laws.
This is why $a_n$ is not equal to $n \, a_1$ in general.

\begin{remark}[{Superadditivity; \citealt[Lemma~3.2]{ram2026optimal}}]\label{rate-superadditive}
\lean{ProbabilityTheory.maxLogGrowth_add_le, ProbabilityTheory.tendsto_maxLogGrowth_div_bipolarRate}
For all $m, n \ge 0$, $a_{m+n}(Q, \cP) \ge a_m(Q, \cP) + a_n(Q, \cP)$.
Indeed, if $E \in \cE(\cP^{\otimes m})$ and $F \in \cE(\cP^{\otimes n})$, then $(x, y) \mapsto E(x) F(y)$ is an e-variable of $\cP^{\otimes(m+n)}$, since the two blocks are independent under $P^{\otimes(m+n)}$.
Its expected logarithm under $Q^{\otimes(m+n)}$ is the sum of the two expected logarithms.
By Fekete's lemma (which holds in $[0, \infty]$), the sequence $a_n(Q, \cP)/n$ converges to its supremum over $n \ge 1$.
\end{remark}

\begin{definition}[{The bipolar rate; \citealt[Section~3]{ram2026optimal}}]\label{rate-d}
\lean{ProbabilityTheory.bipolarRate}
The \emph{bipolar rate} of $Q$ against $\cP$ is
\[
  d_\star(Q, \cP) = \sup_{n \ge 1} \frac{a_n(Q, \cP)}{n} \in [0, \infty].
\]
\end{definition}

The name and the notation are those of \citet{ram2026optimal}.
They denote by $(\cP^{\otimes n})^{\circ\circ}$ (the bipolar) the set of the probability measures in the effective null of $\cP^{\otimes n}$.
We also say \emph{the rate} for short.
The supremum in the definition is a limit, and $a_1 \le d_\star \le \KLinf$ (\cref{rate-superadditive,rate-chain}).
\citet{ram2026optimal} showed that the best growth rate of e-processes is $d_\star$, rather than $\KLinf$.
We show in \cref{sec:one-stream} that it is also the constant of several other quantitative questions about the stream.
In \cref{sec:value}, we interpret $d_\star$ and $\KLinf$ as the max--min and min--max values of a single game.

\subsection{Sampling by design and identification}\label{sec:setting-design}

In \cref{sec:design}, the statistician chooses at each time which of $K$ sources to observe, as in a bandit problem.

\begin{definition}[Instances, tables and algorithms]\label{design-setting}
\lean{Bandits.ArrayModel.arrayMeasure, ProbabilityTheory.arrayLaw, Bandits.ArrayModel.IsStoppedVar}
There are $K \ge 1$ \emph{arms} $a \in \{1, \dots, K\}$, and the observations of all the arms take values in a measurable space $\cX$.
An \emph{instance} is a family $\lambda = (\lambda_a)_{a \le K}$ of probability measures on $\cX$.

\emph{Tables.} The sample space carries random variables $X_{a,i}$ with values in $\cX$, for all arms $a$ and all $i \ge 1$, and \emph{seeds} $U_1, U_2, \dots$ with values in a measurable space $\cU$.
Under the law $\Prob_\lambda$ of the instance $\lambda$, all these variables are independent, $X_{a,i}$ has law $\lambda_a$, and all the seeds have the same law, which does not depend on $\lambda$.
For $n \in \N^K$, we write $\lvert n \rvert = \sum_a n_a$.
The \emph{table of size $n$} is the family of the $X_{a,i}$ with $i \le n_a$, and $\cT_n$ is the $\sigma$-algebra that it generates.

\emph{Algorithms.} For $t \ge 0$, an algorithm chooses the arm $A_{t+1}$ as a measurable function of the seed $U_1$ and of the history $(A_1, Z_1, \dots, A_t, Z_t)$.
Here $N_a(t)$ is the number of $s \le t$ such that $A_s = a$, and $Z_t = X_{A_t, N_{A_t}(t)}$.
That is, the observation at time $t$ is the first entry of the row of $A_t$ that has not yet been read.
We denote by $\cH_t$ the $\sigma$-algebra generated by $U_1$ and the history up to time $t$.
In this setting, a \emph{stopping time} is a stopping time $\tau$ of $(\cH_t)_{t \ge 0}$, and $N(\tau) = (N_a(\tau))_a$ is the vector of the numbers of pulls, which sums to $\tau$ when $\tau$ is finite.
\end{definition}

We do not assume any structure on a set of instances.
In particular, products of arm models and models with constraints between the arms are both covered.
The law of the history is that of the usual sequential description of a bandit, in which an observation with law $\lambda_{A_t}$ is drawn at time $t$.
The table adds two features that we use in the proofs.
First, at any time, the entries read so far form the table of size $N(t)$, which consists of an initial segment of each row.
Second, the seeds $U_2, U_3, \dots$ are not seen by the algorithm, and we use them to run it again.

For a nonempty set $\Lambda$ of instances and an algorithm with a stopping time $\tau$, an \emph{e-variable at $\tau$ for $\Lambda$} is an $\cH_\tau$-measurable random variable $Y$ with values in $[0, \infty]$ such that $\E_\lambda[Y\,\ind\{\tau < \infty\}] \le 1$ for every $\lambda \in \Lambda$.
The set $\Lambda$ plays the role of the null, and an instance $\mu$ plays the role of the alternative.

An algorithm identifies the instance up to an answer.
The classical constant of identification is the characteristic time.

\begin{definition}[Models, $\delta$-correct algorithms, the entropy constant]\label{design-correct}
\lean{LMLExplore.Identification.IdentTask.alt, LMLExplore.Identification.IdentTask.answerValue, LMLExplore.Identification.IdentTask.charTime, LMLExplore.Identification.IdentTask.IsDeltaCorrectOnStop}
A \emph{model} is a set $\cM$ of instances, together with a countable set $\cI$ of answers (all its subsets being measurable) and a map $i^\star : \cM \to \cI$ that gives the correct answer of each instance.
For $j \in \cI$ and $\mu \in \cM$, the alternatives are
\[
  \Alt_j = \{\lambda \in \cM : i^\star(\lambda) \ne j\}, \qquad \Alt(\mu) = \Alt_{i^\star(\mu)}.
\]
Consider an algorithm with a stopping time $\tau$ and an $\cH_\tau$-measurable \emph{recommendation} $\hat\imath$ with values in $\cI$.
That algorithm is \emph{$\delta$-correct} on $\cM$ if
\[
  \Prob_\lambda\bigl(\tau < \infty,\ \hat\imath \ne i^\star(\lambda)\bigr) \le \delta
  \qquad \text{for every } \lambda \in \cM.
\]
Let $\Delta_K$ be the set of the probability vectors on the arms.
With the convention $0 \cdot \infty = 0$, the \emph{entropy constant} of an instance $\mu$ and a set $\Lambda$ of instances, and the characteristic time $T^\star(\mu) \in [0, \infty]$ of $\mu \in \cM$, are defined by
\[
  v(\mu, \Lambda) = \sup_{w \in \Delta_K}\ \inf_{\lambda \in \Lambda}\ \sum_a w_a\,\KL(\mu_a, \lambda_a)
  \in [0, \infty], \qquad
  \frac{1}{T^\star(\mu)} = v\bigl(\mu, \Alt(\mu)\bigr).
\]
\end{definition}

The max--min game behind $T^\star(\mu)$, between the experiments and the alternatives, appears in \citet{chernoff1959sequential}, for finitely many states of nature.
The characteristic time and its lower bound for bandits are those of \citet[Section~2.1]{garivier2016optimal}, in one-parameter exponential families.
Our notion of correctness does not require the algorithm to stop.
In contrast, the $\delta$-PAC strategies of \citet{garivier2016optimal} also stop almost surely on every instance of the model.
For each allocation $w$, the infimum in $v(\mu, \Lambda)$ is the growth of the best e-variable, computed for one alternative at a time.
The entropy constant $v$ is thus a min--max value, like $\KLinf$, and in \cref{sec:design} we replace it by a max--min value.

\section{One stream of observations}\label{sec:one-stream}

In this section, we consider the first setting of \cref{tab:thesis}.
We observe one stream of independent observations with law $Q$, and we test the i.i.d.\ null of $\cP$.
The constant that classically appears in that setting is the min--max value $\KLinf(Q, \cP)$.
\citet{ram2026optimal} showed that the bipolar rate $d_\star(Q, \cP)$ (\cref{rate-an,rate-d}) is the best growth rate in expectation of e-processes at fixed times.
That rate is the limit of the max--min values $a_n/n$ of the game of \cref{rate-and-entropy-game}.
We show that it is also the constant of several other quantitative questions about the stream.
It bounds the expected logarithm of any e-process at any stopping time with finite mean (\cref{rate-wald}).
It is the constant that appears in the expected number of observations of the best tests with small level (\cref{rate-stopping,rate-tests}), in the almost sure growth of all sequences of e-variables (\cref{rate-as-upper,rate-as-numeraire}), in Stein's lemma (\cref{rate-stein}) and in the slope of p-values (\cref{rate-slope}).
We work in the setting of \cref{sec:setting-time,sec:setting-rate}, and we make no other assumption.
In particular, we do not assume a topology, a dominating measure or convexity.
\Cref{sec:value} is devoted to the comparison of $d_\star$ with $\KLinf$, and in \cref{sec:universal} we attain $d_\star$ without knowledge of $Q$.

\subsection{Between one observation and the relative entropy}

\begin{proposition}[{Between one observation and the relative entropy; \citealt[Section~2 and Proposition~4.5]{ram2026optimal}}]\label{rate-chain}
\lean{ProbabilityTheory.maxLogGrowth_one_le_bipolarRate, ProbabilityTheory.bipolarRate_le_klInf, ProbabilityTheory.bipolarRate_singleton, ProbabilityTheory.bipolarRate_anti}
\[
  a_1(Q, \cP) \le d_\star(Q, \cP) \le \KLinf(Q, \cP).
\]
For a null with a single law, $d_\star(Q, \{P\}) = \KL(Q, P)$.
If $\cP \subseteq \cP'$, then $d_\star(Q, \cP') \le d_\star(Q, \cP)$.
\end{proposition}

The first inequality follows directly from the definition of $d_\star$ as a supremum.
The equality for a single law is classical: the likelihood ratio is the best e-variable.
The monotonicity holds because a larger null has fewer e-variables.

The null $\cP^{\otimes n}$ is not convex, and it is the mixtures of product laws in its effective null that separate $a_n$ from $n \, a_1$.
Both inequalities of \cref{rate-chain} can be strict.

\begin{example}[Two coins against a fair coin]\label{rate-two-coins}
\lean{ProbabilityTheory.convexHull_subset_effectiveSet, ProbabilityTheory.maxEPower_eq_zero_of_mem_effectiveSet, ProbabilityTheory.maxLogGrowth_one, ProbabilityTheory.bipolarRate_eq_klInf_of_finite, LMLExplore.klDiv_bernoulliMeasure}
Let $\cX = \{0, 1\}$, $\cP = \{\Ber(1/5), \Ber(4/5)\}$ and $Q = \Ber(1/2)$.
An e-variable $E = (e_0, e_1)$ of $\cP$ satisfies $\frac45 e_0 + \frac15 e_1 \le 1$ and $\frac15 e_0 + \frac45 e_1 \le 1$.
Hence $e_0 + e_1 \le 2$ and $\E_Q[\log E] = \frac12 \log(e_0 e_1) \le 0$.
We obtain $a_1(Q, \cP) = 0$.
Indeed, the fair coin is the midpoint of the two null laws, and a single toss does not give any evidence against the null.
On a finite alphabet, the rate is equal to the smallest relative entropy (\cref{rate-and-entropy-finite}), and we thus have
\[
  d_\star(Q, \cP) = \kl(1/2, 1/5) = \log(5/4) \approx 0.223 > 0 = a_1(Q, \cP).
\]
\end{example}

\citet[Proposition 5.6]{ram2026optimal} use that example, with $\frac14$ and $\frac34$, to show that $a_1 < \KLinf$ is possible for a weakly compact null that is not convex.
We complement it with the value of the rate.

With two tosses, the null is $\{\Ber(1/5)^{\otimes 2}, \Ber(4/5)^{\otimes 2}\}$, and the fair product law is no longer a mixture of its members.
Indeed, the two tosses agree more often under the null laws than under the fair coin.
In the extreme case $\cP = \{\delta_0, \delta_1\}$ of \citet[Example 3.15]{ram2026optimal}, we have again $a_1 = 0$ for $Q = \Ber(1/2)$.
However, the event that the first two tosses differ is null under both laws and has probability $\frac12$ under $Q$.
With the e-variable equal to $\infty$ on that event and to $1$ elsewhere, we obtain $a_2 = d_\star = \infty$.
The gap between $d_\star$ and $\KLinf$ can also be large: for a closed null on $\N$, we can have $d_\star = \log 2$ and $\KLinf = \infty$ (\cref{rate-and-entropy-gap}).

\subsection{The Wald inequality}

For a null with a single law and the likelihood ratio process, the next statement is Wald's identity with $\KL(Q, P)$.
For a composite null, the constant is the max--min rate $d_\star$ rather than $\KLinf$.
Furthermore, the statement holds for any e-process, and it is thus not restricted to products of e-variables.
At a fixed time $n$, this is the bound $\E_Q[\log W_n] \le a_n \le n\,d_\star$ of \citet[Lemma 3.3]{ram2026optimal}.
At a stopping time, the number of observations is random.
The idea of the proof is to turn the stopped process back into an e-variable for a fixed number of observations.

\begin{theorem}[Wald inequality at the rate]\label{rate-wald}
\lean{ProbabilityTheory.IsEProcess.eintegral_log_stoppedValue_le_mul_bipolarRate}
Let $W$ be an e-process for the i.i.d.\ null of $\cP$ and let $\tau$ be a stopping time with $\E_Q[\tau] < \infty$.
Then
\[
  \E_Q[\log W_\tau] \le d_\star(Q, \cP) \, \E_Q[\tau],
\]
with the conventions $\E_Q[\log W_\tau] = -\infty$ when the negative part of $\log W_\tau$ is not integrable, and $0 \cdot \infty = 0$.
\end{theorem}

\begin{proof}[Proof idea]
We stop the e-process at the bounded time $\tau \wedge k$, and we replace $W_\tau$ by $V = (1 - \delta)\,W_\tau \ind\{\tau \le k\} + \delta$, which is an e-variable at that time.
We restart that round $m$ times, each round reading the observations that the earlier rounds have not read.
By the strong Markov property of the i.i.d.\ sequence, $\frac12 + \frac12 \prod_{i < m} V_i$, kept when the $m$ rounds end before a fixed time $N$, is an e-variable of $\cP^{\otimes N}$, and its expected logarithm is thus at most $a_N \le N d_\star$.
Under $Q$, the rounds are independent copies of $(\tau \wedge k, V)$, and by Chebyshev's inequality they end before $N = \lceil m(\E_Q[\tau \wedge k] + \varepsilon) \rceil$ with probability $1 - O(1/m)$.
We truncate $\log V$ at a level $c$, we let $m \to \infty$, and we then let $k \to \infty$, $\delta \to 0$ and $c \to \infty$.
We give a complete proof in \cref{app:proofs}.
\end{proof}

The proof uses two facts about the null.
First, it is i.i.d., so that e-variables on disjoint blocks multiply, also when the block boundaries are stopping times.
Second, $a_N \le N d_\star$.
Both facts are lost for nulls that are not i.i.d., and the proof does not apply to such nulls.
The first consequence of that theorem is the bound on the number of observations of a test.

\begin{corollary}[{The number of observations of a test; see also \citealt[Proposition~3.24]{ramdas2026complete}}]\label{rate-stopping}
\lean{ProbabilityTheory.toENNReal_log_inv_div_bipolarRate_le_lintegral}
Let $\alpha \in (0, 1)$ and let $\tau$ be a sequential test of level $\alpha$ (\cref{power-one-test}).
Then
\[
  \E_Q[\tau] \ge \frac{\log(1/\alpha)}{d_\star(Q, \cP)}.
\]
In particular, if $d_\star(Q, \cP) = 0$, then any test of level $\alpha < 1$ has $\E_Q[\tau] = \infty$.
\end{corollary}

When $d_\star(Q, \cP) = 0$, a test of level $\alpha$ even satisfies $Q(\tau < \infty) \le \alpha$, as follows from \citet[Lemma 3.9 and Proposition 5.3]{ram2026optimal}.
Indeed, if $Q(\tau \le n) > \alpha$ for some $n$, then a mixture of the constant $1$ with a small weight on the e-variable $\ind\{\tau \le n\}/\alpha$ has a positive expected logarithm under $Q^{\otimes n}$, hence $a_n > 0$.

Since $d_\star \le \KLinf$, \cref{rate-stopping} improves on the bound $\log(1/\alpha)/\KLinf(Q, \cP)$ of \citet[Theorem~3.1]{agrawal2025stopping} whenever the two constants differ.
For example, for the convex null of \cref{universal-convex}, we have $\KLinf = \infty$ and $d_\star = 0$.
The classical bound is then $0$, while any test of level $\alpha < 1$ needs infinitely many observations in expectation.

The bound is attained by the tests of \citet[proof of Theorem 3.14]{ram2026optimal}, which are the products of a single block e-variable, mixed with the constant $1$ and stopped when they reach $1/\alpha$.
We choose that block e-variable within $\varepsilon$ of the rate.

\begin{theorem}[{Tests at the rate; see also \citealt[Proposition~3.24]{ramdas2026complete}}]\label{rate-tests}
\lean{ProbabilityTheory.exists_isLevelStoppingTime_limsup_lintegral_div_log_le}
Let $d'$ be a real number such that $0 < d' < d_\star(Q, \cP)$.
There exist sequential tests $\tau_\alpha$ of level $\alpha$, for $\alpha \in (0, 1)$, such that
\[
  \limsup_{\alpha \to 0} \frac{\E_Q[\tau_\alpha]}{\log(1/\alpha)} \le \frac{1}{d'}.
\]
\end{theorem}

Together with \cref{rate-stopping}, that theorem shows that the smallest expected number of observations of a test of level $\alpha$ is $(1 + o(1)) \log(1/\alpha)/d_\star$ as $\alpha \to 0$ when $0 < d_\star < \infty$.
That number is $o(\log(1/\alpha))$ when $d_\star = \infty$, and it is infinite when $d_\star = 0$.
In concurrent work, \citet[Proposition~3.24]{ramdas2026complete} proved both bounds, the lower one by repeating a test on fresh observations instead of using a Wald inequality.
The tests depend on the alternative through the block e-variable, and we remove that dependence for a dominated class of alternatives in \cref{universal-tests}.

\subsection{Almost sure growth}

The Wald inequality is a statement about expectations.
We now show that along almost every path of $Q$, no sequence of e-variables grows faster than the rate, and that the numeraires grow exactly at the rate.
For the lower bound, \citet[Proposition 3.4]{ram2026optimal} showed that the products of a single block e-variable grow almost surely at a rate within any $\varepsilon$ of $d_\star$, along the block times.
An e-process with the exact limit $d_\star$, in the filtration of the observations, is given by \cref{universal-countable}, since the class $\{Q\}$ satisfies its statement 3 (\cref{sec:universal-undominated}).

\begin{theorem}[No sequence of e-variables grows faster than the rate]\label{rate-as-upper}
\lean{ProbabilityTheory.ae_limsup_log_div_le_bipolarRate, ProbabilityTheory.IsEProcess.ae_limsup_log_div_le_bipolarRate}
For all $n$, let $M_n$ be an e-variable of $\cP^{\otimes n}$ (for example $M_n = W_n$ for an e-process $W$ for the i.i.d.\ null).
Then, $Q^{\otimes \N}$-almost surely,
\[
  \limsup_{n \to \infty} \frac1n \log M_n(X_1, \dots, X_n) \le d_\star(Q, \cP).
\]
\end{theorem}

\begin{theorem}[The numeraires grow at the rate]\label{rate-as-numeraire}
\lean{ProbabilityTheory.ae_tendsto_log_numeraire_div_bipolarRate}
Let $E^\star_n$ be the numeraire of $\cP^{\otimes n}$ against $Q^{\otimes n}$ (\cref{defs-numeraire}).
Then, $Q^{\otimes \N}$-almost surely,
\[
  \frac1n \log E^\star_n(X_1, \dots, X_n) \longrightarrow d_\star(Q, \cP),
\]
also when $d_\star(Q, \cP) = \infty$.
\end{theorem}

For a null with a single law, \cref{rate-as-numeraire} is the strong law of large numbers for the log-likelihood ratio.
For a composite null, the numeraires are not products, and they need not form an e-process.
For those numeraires, the theorem plays the role of the Shannon--McMillan--Breiman theorem.

\begin{proof}[Proof idea]
We first prove \cref{rate-as-upper}.
Suppose that $M_n \ge e^{nL}$ for infinitely many $n$ with positive probability, for some $L > d_\star$, and let $d_\star < L' < L$.
By the ergodicity of the shift, the mixture over $s$ of the e-variables $M_{n-s}$ read after the first $s$ observations then exceeds $e^{nL'}$ for infinitely many $n$, almost surely.
We build an e-variable of $\cP^{\otimes N}$ that, at each position, mixes skipping one observation and taking a block of length $k$ on which that mixture exceeds $e^{kL'}$.
By stationarity, the expected number of skips is a small fraction of $N$, hence that e-variable has an expected logarithm close to $N L'$, which contradicts $a_N \le N d_\star$.
For \cref{rate-as-numeraire}, the upper bound is \cref{rate-as-upper} applied to the numeraires.
For the lower bound, let $\Lambda_n = \log E^\star_n(X_1, \dots, X_n)$.
By the numeraire property and the Borel--Cantelli lemma, almost surely, $\Lambda_n \ge \log G_n - n\varepsilon$ for all large $n$, for any sequence of e-variables $G_n$ of $\cP^{\otimes n}$, as in \citet[Theorem~5]{algoet1988asymptotic}.
With products of copies of $E^\star_m$ over blocks, this gives $\liminf_n \Lambda_n/n \ge a_m/m$ for all $m$.
We give a complete proof in \cref{app:proofs}.
\end{proof}

The covering e-variable is the covering argument of Kingman's subadditive ergodic theorem, written as an e-variable.
It does not use any moment of the first time $k$ at which the mixture exceeds $e^{kL'}$.
The restart argument of the proof of \cref{rate-wald} fails here, because that time can have a heavy tail, and the observations of the rounds that do not end before the fixed time $N$ are lost.

\subsection{Stein's exponent and the slope of p-values}

For a fixed number of observations, the rate is the exponent of the smallest size of a test with a given power.

\begin{theorem}[Stein's lemma for a composite null, with strong converse]\label{rate-stein}
\lean{ProbabilityTheory.tendsto_neg_log_minTestSize_div_bipolarRate}
For $\beta \in (0, 1)$, let
\[
  \alpha^\star_n(\beta) = \inf\Bigl\{\sup_{P \in \cP} P^{\otimes n}(C) : C \subseteq \cX^n \text{ measurable},\ Q^{\otimes n}(C) \ge \beta\Bigr\}
\]
be the smallest size of a test of $n$ observations with power at least $\beta$.
Then, for all $\beta \in (0, 1)$, and also when $d_\star(Q, \cP) = \infty$,
\[
  -\frac1n \log \alpha^\star_n(\beta) \longrightarrow d_\star(Q, \cP).
\]
\end{theorem}

\begin{proof}[Proof idea]
Let $r < d_\star(Q, \cP)$ be real.
The sets $C_n = \{E^\star_n \ge e^{nr}\}$ have size at most $e^{-nr}$ by Markov's inequality, and their power tends to one by \cref{rate-as-numeraire}.
Conversely, let $r > d_\star(Q, \cP)$, and let $C_n$ be sets of size at most $e^{-nr}$.
Then $e^{nr}\,\ind_{C_n}$ is an e-variable of $\cP^{\otimes n}$, and by \cref{rate-as-upper}, $Q^{\otimes \N}$-almost surely, $C_n$ occurs only finitely often.
Hence $Q^{\otimes n}(C_n) \to 0$, and no power $\beta > 0$ is possible at that size, even along a subsequence.
We give a complete proof in \cref{app:proofs}.
\end{proof}

The exponent does not depend on the power $\beta$, which is the strong converse part of the theorem.
For a null with a single law, the theorem is the Chernoff--Stein lemma with $\KL(Q, P)$.
The fact that the Stein exponent of a composite null can be strictly smaller than the smallest relative entropy can be found in \citet{mosonyi2022error}.
They showed that for composite hypotheses, the exponent is at most the corresponding divergence, and that equality can fail for classical laws on an infinite space with countably many laws in the hypothesis.
Their example is the uniform law on $[0, 1]$ against laws with density $2$ on sets of measure $\frac12$, which gives exponent zero and infinite relative entropies.
\citet{berta2021composite} gave the exponent of a composite hypothesis as a regularized relative entropy, and showed that the regularization is needed in general for quantum states.
\Cref{rate-stein} shows that the exponent of an i.i.d.\ composite null is the max--min rate $d_\star$.

\begin{theorem}[The best slope of p-values]\label{rate-slope}
\lean{ProbabilityTheory.ae_limsup_log_inv_div_le_bipolarRate, ProbabilityTheory.isPVar_inv_numeraire, ProbabilityTheory.ae_tendsto_log_numeraire_div_bipolarRate}
For all $n$, let $p_n$ be a p-variable of $\cP^{\otimes n}$ (\cref{calibration-pvariable}).
Then, $Q^{\otimes \N}$-almost surely,
\[
  \limsup_{n \to \infty} \frac1n \log \frac{1}{p_n(X_1, \dots, X_n)} \le d_\star(Q, \cP).
\]
The inverses $p^\star_n = 1/E^\star_n$ of the numeraires are p-variables of $\cP^{\otimes n}$, and $\frac1n \log(1/p^\star_n) \to d_\star(Q, \cP)$ almost surely, also when $d_\star(Q, \cP) = \infty$.
\end{theorem}

\section{When the game has a value}\label{sec:value}

The lower bounds on sequential tests in the literature are written with $\KLinf(Q, \cP)$.
However, the constant that is relevant for testing against an i.i.d.\ null is the bipolar rate $d_\star(Q, \cP)$ of \cref{rate-d}, and we have $a_1 \le d_\star \le \KLinf$ (\cref{rate-chain}).
In this section, we interpret these three numbers as values of one family of games between a statistician, who chooses a function of the observations, and Nature, who chooses a null law.
In those games, $\KLinf$ is the min--max value and $d_\star$ is the limit of the max--min values (\cref{rate-and-entropy-game}).
We show that the game has a value, that is $d_\star = \KLinf$, when $\KLinf(\,\cdot\,, \cP)$ is lower semicontinuous at $Q$ for a topology that uses no structure of the sample space.
It also has a value on any finite alphabet, and for nulls given by finitely many moment constraints, under an integrability condition on $Q$.
For those constraint nulls, one observation already attains the value.
In general, the rate is the smallest divergence from $Q$ to a closure of the null, and the members of that closure are measures that may have lost mass.
The gap between the two constants can be infinite for a closed null on $\N$.
Finally, we consider two natural notions of lower semicontinuity of $\KLinf(\,\cdot\,, \cP)$ at $Q$, and neither of them is both necessary and sufficient for the game to have a value.

Throughout the section, $\cP$ is a null on $(\cX, \cA)$ and $Q$ is an alternative.
We write $a_n = a_n(Q, \cP)$ for the value of $n$ observations (\cref{rate-an}) and $d_\star = d_\star(Q, \cP)$.
We assume no topology, no dominating measure and no convexity, unless a statement says so.

\subsection{Three values of one family of games}

The statistician chooses a positive function $X$ of $n$ observations and Nature chooses $P \in \cP$.
The statistician receives the expected logarithm of $X$ under $Q^{\otimes n}$ minus the logarithm of its expectation under $P^{\otimes n}$.
That payoff is the expected logarithm of the e-variable $X / \E_{P^{\otimes n}}[X]$ of $\{P^{\otimes n}\}$.
We restrict the functions to be bounded and bounded away from zero, so that the payoff is a real number.

\begin{proposition}[Max--min and min--max]\label{rate-and-entropy-game}
\lean{ProbabilityTheory.betPayoff, ProbabilityTheory.iSup_iInf_betPayoff_sampleNull_eq_maxLogGrowth, ProbabilityTheory.iInf_iSup_betPayoff_sampleNull_eq_mul_klInf, ProbabilityTheory.tendsto_iSup_iInf_betPayoff_sampleNull_div_bipolarRate}
For $n \ge 1$, let $\cB_n$ be the set of measurable functions on $\cX^n$ with values in a compact subinterval of $(0, \infty)$.
For $X \in \cB_n$ and $P \in \cP$, let $v_n(X, P) = \E_{Q^{\otimes n}}[\log X] - \log \E_{P^{\otimes n}}[X]$.
Then
\[
  \sup_{X \in \cB_n}\,\inf_{P \in \cP} v_n(X, P) = a_n(Q, \cP), \qquad
  \inf_{P \in \cP}\,\sup_{X \in \cB_n} v_n(X, P) = n\,\KLinf(Q, \cP).
\]
In particular, $a_1$ is the max--min value of the game with one observation and $\KLinf$ is its min--max value.
The bipolar rate $d_\star$ is the limit of the max--min values of the games with $n$ observations divided by $n$, while their min--max values divided by $n$ are all equal to $\KLinf$.
\end{proposition}

\citet[Theorem 4.4]{ram2026optimal} proved the max--min equality for one observation.
We add the min--max equality, and we state both for $n$ observations.

Neither extremum is attained in general.
For example, no member of $\{\Ber(p) : \tfrac12 < p < 1\}$ attains $\KLinf(\Ber(\tfrac12), \cP) = 0$.
When $a_n = \infty$, no member of $\cB_n$ attains the supremum, since all payoffs are finite.

Each of the two values corresponds to a null of its own.
In the max--min value, the statistician commits to one function.
By the duality of \citet[Theorems 3.6 and 3.13]{larsson2025numeraire}, $a_1 = \min_{\mu \in \eff(\cP)} \KL(Q, \mu)$.
It is thus the min--max value of the game in which Nature may choose any member of the effective null.
In the min--max value, Nature commits to a law first.
The bound $\E_Q[\tau] \ge \log(1/\alpha)/\KLinf(Q, \cP)$ of \citet[Theorem~3.1]{agrawal2025stopping} on the tests of level $\alpha$ is of that second kind.
The bound of \cref{rate-stopping} has $d_\star$ in its place, and it is attained (\cref{rate-tests}).
As a consequence, the bound with $\KLinf$ is sharp at first order exactly when the game has a value, and it is loose by the factor $\KLinf/d_\star$ otherwise.
Already on two points, the game with one observation may have no value.
Let $\cP = \{\Ber(\frac15), \Ber(\frac45)\}$ and let $Q = \Ber(\frac12)$ be the midpoint of the null.
Then $a_1 = 0$, while $d_\star = \KLinf = \log\frac54$ by \cref{rate-and-entropy-finite} below (\cref{rate-two-coins}).

\subsection{Equality under lower semicontinuity}

The max--min values reach the min--max value in the limit when Nature gains nothing by moving the alternative, that is, when the laws close to $Q$ are not much closer to the null than $Q$ is.
We measure closeness in a topology that uses no structure of $\cX$: the topology generated by the integrals of bounded measurable functions.

\begin{definition}[The topology of bounded measurable functions, and two envelopes]\label{rate-and-entropy-envelopes}
\lean{MeasureTheory.tauNbhdInf, MeasureTheory.tauEnvelope, MeasureTheory.seqTauEnvelope}
For $n \ge 1$, the \emph{$\tau$-topology} on the probability measures on $\cX^n$ is the coarsest topology for which $S \mapsto \int g\,\dd S$ is continuous for all bounded measurable $g$.
A \emph{basic neighborhood} of $Q^{\otimes n}$ is a set
\[
  U = \Bigl\{S : \Bigl\lvert \int g_i\,\dd S - \int g_i\,\dd Q^{\otimes n} \Bigr\rvert \le \varepsilon
  \text{ for } i = 1, \dots, k\Bigr\}
\]
where $g_1, \dots, g_k$ are bounded measurable functions and $\varepsilon > 0$.
Every neighborhood of $Q^{\otimes n}$ contains a basic neighborhood.
For a law $S$ on $\cX^n$, let $\Phi_n(S) = \inf_{P \in \cP} \KL(S, P^{\otimes n})$, so that $\Phi_1(R) = \KLinf(R, \cP)$.
The \emph{neighborhood envelope} of $\Phi_n$ at $Q^{\otimes n}$ and the \emph{sequential envelope} of $\Phi_1$ at $Q$ are
\begin{gather*}
  \Phi_n^\tau(Q^{\otimes n}) = \sup_{U}\,\inf_{S \in U} \Phi_n(S), \\
  \Phi_1^{\tau,\mathrm{seq}}(Q) = \inf\Bigl\{\liminf_{k} \Phi_1(R_k) : R_k(A) \to Q(A) \text{ for every } A \in \cA\Bigr\},
\end{gather*}
where the supremum is over the neighborhoods $U$ of $Q^{\otimes n}$.
The function $\KLinf(\,\cdot\,, \cP)$ is \emph{lower semicontinuous at $Q$ in the neighborhood sense} if $\Phi_1^\tau(Q) = \KLinf(Q, \cP)$, and \emph{in the sequential sense} if $\Phi_1^{\tau,\mathrm{seq}}(Q) = \KLinf(Q, \cP)$.
\end{definition}

The $\tau$-topology is the one considered by \citet{groeneboom1979large}, in which Sanov's theorem for empirical measures holds \citep[Section~6.2]{csiszar1984sanov,dembo1998large}.
On the probability measures, it is the topology of setwise convergence, which is generated by the maps $S \mapsto S(A)$.
Indeed, a bounded measurable function is a uniform limit of simple functions.

The envelope $\Phi_n^\tau(Q^{\otimes n})$ is the min--max value of a game in which Nature may also move the alternative within a neighborhood.
We always have $\Phi_1^\tau(Q) \le \Phi_1^{\tau,\mathrm{seq}}(Q) \le \KLinf(Q, \cP)$.
The $\tau$-topology is not first countable in general, and the two senses of lower semicontinuity differ (\cref{rate-and-entropy-coset}).

\begin{theorem}[A variational formula for the rate]\label{rate-and-entropy-variational}
\lean{ProbabilityTheory.maxLogGrowth_le_tauEnvelope, ProbabilityTheory.tauEnvelope_le_mul_bipolarRate, ProbabilityTheory.bipolarRate_eq_iSup_tauEnvelope_div, ProbabilityTheory.tendsto_tauEnvelope_div_bipolarRate, ProbabilityTheory.maxEPower_le_tauEnvelope_klInf, ProbabilityTheory.tauEnvelope_klInf_le_bipolarRate, ProbabilityTheory.bipolarRate_le_klInf}
For any null $\cP$ and any alternative $Q$:
\begin{enumerate}
  \item $a_n \le \Phi_n^\tau(Q^{\otimes n}) \le n\,d_\star$ for all $n \ge 1$,
  \item $d_\star = \sup_{n \ge 1} \frac1n \Phi_n^\tau(Q^{\otimes n}) = \lim_{n} \frac1n \Phi_n^\tau(Q^{\otimes n})$,
  \item $a_1 \le \Phi_1^\tau(Q) \le d_\star \le \KLinf(Q, \cP)$.
\end{enumerate}
\end{theorem}

\begin{proof}[Proof idea]
We first prove the first two inequalities of item 3, for any null and any alternative, and we obtain item 1 by applying them to blocks of $n$ observations, since $a_1(Q^{\otimes n}, \cP^{\otimes n}) = a_n$ and $d_\star(Q^{\otimes n}, \cP^{\otimes n}) \le n\,d_\star$.
For the first inequality, the e-variables with values in a compact subinterval of $(0, \infty)$ suffice in the definition of $a_1$, by the first equality of \cref{rate-and-entropy-game}.
For such an e-variable $E$ and $\varepsilon > 0$, the laws $R$ with $\int \log E\,\dd R > \E_Q[\log E] - \varepsilon$ form a neighborhood of $Q$, on which $\KLinf(R, \cP) \ge \int \log E\,\dd R$ by the inequality of Donsker and Varadhan.
For the second inequality, let $U$ be a basic neighborhood of $Q$ on which $\KLinf(\,\cdot\,, \cP) \ge r$, and let $A$ be the event that the empirical law of $m$ observations lies in $U$.
Under $P^{\otimes m}$ conditioned on $A$, the average of the laws of the observations lies in $U$, and the superadditivity and the convexity of the relative entropy give $P^{\otimes m}(A) \le e^{-mr}$.
By Chebyshev's inequality, $Q^{\otimes m}(A) \ge 1 - D/m$ for a constant $D$.
The e-variable $\frac12 + \frac12 e^{mr}\,\ind_A$ then gives $a_m \ge mr\,(1 - D/m) - \log 2$, and we divide by $m$.
Item 2 follows from item 1, since $a_n/n \to d_\star$, and the last inequality of item 3 is part of \cref{rate-chain}.
We give a complete proof in \cref{app:proofs}.
\end{proof}

We deduce from statement 2 that the rate is attained, up to any $\eta > 0$, by tests that compare the averages of finitely many bounded statistics of blocks with their means under $Q$.

\begin{theorem}[Equality under lower semicontinuity]\label{rate-and-entropy-semicontinuity}
\lean{ProbabilityTheory.bipolarRate_eq_klInf_of_forall_exists_forall_le}
Suppose that for all real $c < \KLinf(Q, \cP)$, there exist finitely many bounded measurable functions $f_1, \dots, f_k$ on $\cX$ and $\varepsilon > 0$ such that any probability measure $R$ with $\lvert \int f_i\,\dd R - \int f_i\,\dd Q \rvert \le \varepsilon$ for all $i$ satisfies $\KLinf(R, \cP) \ge c$.
Then $d_\star(Q, \cP) = \KLinf(Q, \cP)$.
The hypothesis is the lower semicontinuity of $\KLinf(\,\cdot\,, \cP)$ at $Q$ in the neighborhood sense, and the common value may be infinite.
\end{theorem}

\begin{proof}
The hypothesis says that $\Phi_1^\tau(Q) \ge \KLinf(Q, \cP)$, and item 3 of \cref{rate-and-entropy-variational} gives $\Phi_1^\tau(Q) \le d_\star(Q, \cP) \le \KLinf(Q, \cP)$.
\end{proof}

\citet[Theorem 4.1]{ram2026optimal} proved this result on a Polish space, in the case where $\KLinf(Q, \cP)$ is finite and $\KLinf(\,\cdot\,, \cP)$ is lower semicontinuous at $Q$ along weakly convergent sequences.
We extend it to lower semicontinuity for the $\tau$-topology, to any measurable space, and to the case $\KLinf(Q, \cP) = \infty$.

The hypothesis of \citet{ram2026optimal}, which holds for a weakly compact null \citep{ram2026power}, implies ours.
Indeed, the weak topology is metrizable, and its neighborhoods contain basic neighborhoods defined by bounded continuous functions.
The converse implication is false.
Take $Q = \delta_0$ and $\cP = \{\tfrac12\delta_0 + \tfrac12\delta_{1/k} : k \ge 1\}$ on $[0, 1]$ \citep[Proposition 5.5]{ram2026optimal}.
The null laws converge weakly to $Q$, and they are at relative entropy zero from the null.
However, every member of $\{S : S\{0\} \ge 1 - \varepsilon\}$ satisfies $\KL(S, P) \ge \kl(1 - \varepsilon, \tfrac12) \to \log 2 = \KLinf(Q, \cP)$.
The hypothesis cannot be dropped: null laws that converge in total variation to the uniform law $Q$ on $[0, 1]$ can have $\KLinf(Q, \cP) > \tfrac12$, while $\Phi_1^\tau(Q) = d_\star = 0$ \citep[Proposition 5.4]{ram2026optimal}.

\subsection{Finite alphabets}

On a finite alphabet, any law close to $Q$ keeps almost all the mass that $Q$ gives to each set.
We turn this into semicontinuity with one inequality, which holds on any space: if $(1 - \delta)\,Q(A) \le R(A)$ for all measurable $A$, then $(1 - \delta)\,\KL(Q, P) \le \KL(R, P) - \delta\log\delta - (1 - \delta)\log(1 - \delta)$ for any $P$.

\begin{theorem}[On a finite alphabet, the rate is the smallest relative entropy]\label{rate-and-entropy-finite}
\lean{ProbabilityTheory.bipolarRate_eq_klInf_of_finite_measurableSet, ProbabilityTheory.bipolarRate_eq_klInf_of_finite}
Let $(\cX, \cA)$ be a measurable space with finitely many measurable sets, for example a finite set with any $\sigma$-algebra.
For any probability measure $Q$ and any set $\cP$ of probability measures on it,
\[
  d_\star(Q, \cP) = \KLinf(Q, \cP).
\]
\end{theorem}

\begin{proof}[Proof idea]
We check the hypothesis of \cref{rate-and-entropy-semicontinuity}, with the indicators of the finitely many measurable sets as test functions.
Let $\delta \in (0, 1)$.
If a probability measure $R$ satisfies $R(A) \ge (1 - \delta)\,Q(A)$ for all $A \in \cA$, then $R = (1 - \delta)\,Q + \delta R'$ for a probability measure $R'$, and $\KL(R, P) \ge (1 - \delta)\KL(Q, P) - h(\delta)$ for all $P \in \cP$, where $h$ is the binary entropy.
Since $\cA$ is finite, this holds for all $R$ close enough to $Q$ on the sets of $\cA$, and the bound does not depend on $P$.
We give a complete proof in \cref{app:proofs}.
\end{proof}

The proof uses no compactness, and no limit of null laws appears in it.
The theorem is not contained in \citet[Theorem 4.1]{ram2026optimal}: that result needs a finite $\KLinf$, and for a closed null on a finite alphabet, it is the weakly compact case of our theorem.
By \cref{rate-stein}, the theorem says that the Stein exponent of any null on a finite alphabet is $\KLinf$.
For closed convex nulls, this is known: \citet{berta2021composite} refer to \citet{levitan2002competitive} and \citet{brandao2020adversarial}.
We did not find the equality for an arbitrary null in the literature, but it can also be deduced from the Sanov estimate of \citet[equation (3.3)]{hoeffding1965asymptotically}, which is uniform over all sets of laws.
A gap $d_\star < \KLinf$ requires infinitely many measurable sets (\cref{rate-and-entropy-gap}).

\subsection{Constraint nulls: a value with one observation}

Many nulls used in practice are given by moment constraints, for example a mean at most $m$, a mean equal to $m$ and a bounded support, or a quantile.
\citet{larsson2026testing} described the e-variables of such nulls, and we show in this subsection that for those nulls the game has a value already with one observation.
Let $\cP$ be a null on $(\cX, \cA)$ and $Q$ an alternative.
A measurable set is said to be \emph{polar} for $\cP$ if it is null for all members of $\cP$, and a property holds \emph{quasi-surely} if it holds outside a polar set.
We write $Q \ll \cP$ if all polar sets are $Q$-null.
We note that in Lean, the null sets of a measure define the almost-everywhere filter of that measure, and the quasi-surely filter of a null is implemented as the supremum of the almost-everywhere filters of its members.

\begin{definition}[{The null generated by constraints; \citealt[Definition 2.1]{larsson2026testing}}]\label{complete-classes-null}
\lean{ProbabilityTheory.constraintNull, ProbabilityTheory.mem_constraintNull_iff}
Let $g_1, \dots, g_d$ be measurable real functions on $\cX$.
The \emph{null generated by} $g_1, \dots, g_d$ is the set $\cP_g$ of probability measures $\mu$ on $\cX$ under which each $g_i$ is integrable with $\int g_i\,\dd\mu \le 0$.
We encode an equality constraint by putting both $g_i$ and $-g_i$ among the constraints.
\end{definition}

\begin{definition}[{The e-variables of finitely many constraints; \citealt[Corollary 3.3]{larsson2026testing}}]\label{complete-classes-bets}
\lean{ProbabilityTheory.constraintBets, ProbabilityTheory.mem_constraintBets_iff}
For $\pi \in \R_+^d$, we write $\pi \cdot g = \sum_i \pi_i g_i$.
The set of \emph{weights} is
\[
  \Pi = \bigl\{\pi \in \R_+^d : 1 + \pi \cdot g \ge 0 \text{ quasi-surely for } \cP_g\bigr\},
\]
and the \emph{constraint e-variable} of weights $\pi \in \Pi$ is $E_\pi = (1 + \pi \cdot g)^+$.
\end{definition}

For $\pi \in \Pi$ and $\mu \in \cP_g$, we have $\int E_\pi\,\dd\mu = 1 + \sum_i \pi_i \int g_i\,\dd\mu \le 1$, which shows that all constraint e-variables are indeed e-variables of $\cP_g$.
The notion of arbitrage determines which points the null can charge.

\begin{definition}[No arbitrage]\label{complete-classes-noarbitrage}
\lean{ProbabilityTheory.NoArbitrageOn, ProbabilityTheory.noArbitrageOn_iff}
Real functions $u_1, \dots, u_d$ on $\cX$ \emph{admit no arbitrage} on a set $Y \subseteq \cX$ if any $\rho \in \R_+^d$ with $\rho \cdot u \ge 0$ on $Y$ satisfies $\rho \cdot u = 0$ on $Y$.
\end{definition}

In the rest of this subsection, we assume that $\cP_g$ is nonempty.
Three numbers measure how far $Q$ is from the null:

\[
  \sup_{\pi \in \Pi} \E_Q[\log E_\pi] \;\le\; a_1(Q, \cP_g) \;\le\; \KLinf(Q, \cP_g).
\]
The first inequality holds because constraint e-variables are e-variables, and the second one is \cref{rate-chain}.
The expectations follow the conventions of \cref{sec:setting-evariables}.
With those conventions, they are defined also when $1 + \pi \cdot g$ is negative on a polar set that $Q$ charges.

\begin{proposition}[The constraint e-variables attain the value of all e-variables]\label{betting-bets-suffice}
\lean{ProbabilityTheory.maxEPower_constraintNull_eq_iSup_eintegral_log, ProbabilityTheory.maxEPower_constraintNull_le_iSup_eintegral_log_of_noArbitrageOn, ProbabilityTheory.iSup_eintegral_log_ofReal_one_add_eq_top}
For every probability measure $Q$, $\sup_{\pi \in \Pi} \E_Q[\log E_\pi] = a_1(Q, \cP_g)$.
If $Q \not\ll \cP_g$, then this value and $\KLinf(Q, \cP_g)$ are both $+\infty$.
\end{proposition}

\citet[Theorem 3.1]{larsson2026testing} proved that every e-variable of $\cP_g$ is dominated quasi-surely by a constraint e-variable, which gives the equality when $Q \ll \cP_g$.
We extend it to all $Q$, by showing that both values are infinite when $Q \not\ll \cP_g$.

To show that the game has a value, it remains to prove $\KLinf \le a_1$ when $Q \ll \cP_g$.

\begin{theorem}[The dual formula under logarithmic integrability]\label{betting-dual}
\lean{ProbabilityTheory.klInf_constraintNull_eq_iSup_eintegral_log, ProbabilityTheory.klInf_constraintNull_eq_maxEPower, ProbabilityTheory.klInf_constraintNull_le_maxEPower_of_noArbitrageOn, ProbabilityTheory.exists_mem_constraintBets_eintegral_log_eq_klInf, ProbabilityTheory.klInf_constraintNull_lt_top_iff, ProbabilityTheory.absolutelyContinuousSet_of_klInf_ne_top, ProbabilityTheory.eintegral_log_ofReal_one_add_lt_iSup_of_not_absolutelyContinuousSet}
Let $Q$ be a probability measure with $\E_Q[\log^+|g_i|] < \infty$ for all $i$.
Then
\[
  \KLinf(Q, \cP_g) = \sup_{\pi \in \Pi} \E_Q[\log E_\pi].
\]
If $Q \ll \cP_g$, both sides are finite and the supremum is attained.
Otherwise, both sides are $+\infty$, and the supremum is not attained.
\end{theorem}

\begin{proof}[Proof idea]
By elementary inequalities, $(\log E_\pi)^+ \le \log(1 + \sum_i \pi_i) + \sum_i \log(1 + |g_i|)$, an integrable bound, and therefore no $\E_Q[\log E_\pi]$ is $+\infty$.
If $Q \not\ll \cP_g$, we conclude by \cref{betting-bets-suffice}.
Otherwise, let $Y$ be a measurable set that carries $Q$ and all the members of $\cP_g$, and on which $g_1, \dots, g_d$ admit no arbitrage, which exists by an elimination argument.
On $Y$, the non-redundant weights of \citet[Lemmas 3.2 and 7.2]{larsson2026testing} give a theorem of the alternative.
For functions that admit no arbitrage on $Y$, any point of $Y$ is charged by a finitely supported law on $Y$ under which these functions have nonpositive means.
Applied to $g$, it shows that $\Pi$ is the set of the weights $\pi$ such that $1 + \pi \cdot g \ge 0$ on $Y$.
To prove $\KLinf \le a_1$, let $\delta, \varepsilon \in (0, 1)$ and let $\mu$ have density $(1 - \varepsilon)/(E^\star(1 + \delta\sum_i |g_i|))$ with respect to $Q$.
That measure is the projection, damped so that it integrates the constraints, and scaled so that all e-variables have mean at most $1 - \varepsilon$ under it.
Let $m = 1 - \mu(\cX)$ and $b_i = \int g_i\,\dd\mu$.
The shifted constraints $g_i + b_i/m$ also admit no arbitrage on $Y$.
Indeed, suppose that $\pi \cdot (g + b/m) \ge 0$ on $Y$.
If $\pi \cdot b > 0$, the constraint e-variable of weights $m\pi/(\pi \cdot b)$ has mean one under $\mu$, while all e-variables have mean at most $1 - \varepsilon$.
If $\pi \cdot b \le 0$, the absence of arbitrage for $g$ applies.
The theorem of the alternative, applied to the shifted constraints, then gives a finitely supported law $\rho$ on $Y$ with $P = \mu + m\rho \in \cP_g$, and
\[
  \KL(Q, P) \le \KL(Q, \mu) = a_1 + \E_Q\Bigl[\log\Bigl(1 + \delta \sum_i |g_i|\Bigr)\Bigr] + \log\frac{1}{1 - \varepsilon},
\]
which tends to $a_1$ as $\delta, \varepsilon \to 0$ by dominated convergence.
Finally, the supremum may be taken over the compact set of the non-redundant weights in $\Pi$.
On that set, $\pi \mapsto \E_Q[\log E_\pi]$ is upper semicontinuous by Fatou's lemma, and the supremum is thus finite and attained.
We give a complete proof in \cref{app:proofs}.
\end{proof}

We use the logarithmic integrability in two places: in the bound on $(\log E_\pi)^+$, and in the damping, which makes the constraints integrable under the damped projection.

\begin{corollary}[One observation attains the rate]\label{betting-rate}
\lean{ProbabilityTheory.klInf_constraintNull_eq_maxEPower, ProbabilityTheory.maxLogGrowth_one, ProbabilityTheory.bipolarRate_eq_klInf_of_klInf_le_maxLogGrowth_one, ProbabilityTheory.maxLogGrowth_eq_mul_of_klInf_le_maxLogGrowth_one, ProbabilityTheory.klInf_constraintNull_lt_top_iff, ProbabilityTheory.exists_mem_constraintBets_eintegral_log_eq_klInf, ProbabilityTheory.numeraire_sampleNull_constraintNull_ae_eq_prod}
Let $Q$ be a probability measure with $\E_Q[\log^+|g_i|] < \infty$ for all $i$.
Then, for the i.i.d.\ null of $\cP_g$,
\[
  a_n(Q, \cP_g) = n\,\KLinf(Q, \cP_g) \ \text{ for every } n \ge 1, \qquad a_1(Q, \cP_g) = d_\star(Q, \cP_g) = \KLinf(Q, \cP_g).
\]
If moreover $Q \ll \cP_g$, then the value is finite, and the numeraire of $\cP_g^{\otimes n}$ against $Q^{\otimes n}$ is $Q^{\otimes n}$-almost surely equal to the product $\prod_{i \le n} E_{\pi^\star}(x_i)$ of copies of a best constraint e-variable $E_{\pi^\star}$ on one observation.
\end{corollary}

As a consequence, under that integrability condition, the theorems of \cref{sec:one-stream} hold for a constraint null with $\KLinf$ in place of $d_\star$.
Furthermore, the product of copies of a single e-variable attains the rate.

\paragraph{Earlier dual formulas.}
In the literature, the dual formula was obtained either by Lagrange duality under Slater's condition, or under compactness.
Slater's condition asks for a member of the null that satisfies the inequality constraints strictly, and no equality constraint satisfies it.
\citet{honda2010asymptotically} obtained the formula for the mean of an observation in $[0, 1]$.
\citet{agrawal2025stopping} obtained it for finitely many constraints on a subset of $\R$, with a null compact for the L\'evy metric, atoms at every point, a finite value and integrable constraints.
\citet[Theorems 3.1 and 7.3]{larsson2026testing} proved the half of the formula on the side of the e-variables.
They showed that when $Q \ll \cP_g$ and the constraints are $Q$-integrable, a constraint e-variable maximizes $\E_Q[\log E]$ over all e-variables.
Hence $\sup_{\pi \in \Pi} \E_Q[\log E_\pi] = a_1(Q, \cP_g)$, and the supremum is attained.
Combined with the duality of the numeraire (\cref{defs-numeraire}), this is the dual formula with the effective null $\eff(\cP_g)$ in place of $\cP_g$.
However, they gave no formula for $\KLinf$.
\Cref{betting-dual} adds the equality $a_1 = \KLinf$, in which the right-hand side is the infimum over the null itself.
Its only hypothesis is the logarithmic integrability of the constraints.
In particular, it does not require a constraint qualification, a topology, domination or compactness.
\citet[Proposition 4.5]{ram2026optimal} obtained $a_1 = \KLinf$ for a weakly compact convex null on a metric space, from a dual formula for $\KLinf$ over bounded continuous functions.
A constraint null is convex, but it is not weakly compact in general, as is the case for the laws on $\R$ with a given mean.

The next counterexample shows the limits of \cref{betting-dual}.
Its first item shows that the slack $\varepsilon$ in our proof cannot be removed, because the infimum need not be attained.
Its second item shows that, without logarithmic integrability, the game may have no value, for one observation and in the limit.
Its third item shows that convexity is not the reason why the formula holds.
Indeed, a convex dominated null with a member at finite relative entropy has $a_1 = \KLinf$ \citep{li1999estimation}, see \citet[Corollary 4.11]{larsson2025numeraire}.
However, a constraint null need not be dominated, and for convex nulls that are not dominated, the identity can fail.

\begin{counterexample}[Limits of the dual formula]\label{betting-limits}
\lean{BanditRate.klInf_constraintNull_halfMeanConstraint, BanditRate.log_two_lt_klDiv_of_mem_constraintNull_halfMeanConstraint, ProbabilityTheory.isEVar_ofReal_one_add_of_mem_constraintBets, ProbabilityTheory.isEVar_meanZeroPosVarNull_iff, ProbabilityTheory.maxLogGrowth_meanZeroPosVarNull, ProbabilityTheory.klInf_constraintNull_eq_maxEPower, BanditRate.not_integrable_id_cauchyMeasure_and_klInf_eq_zero, BanditRate.maxEPower_expDyadicLaw_eq_zero_and_klInf_eq_top, BanditRate.not_forall_absolutelyContinuous_halfDiracNull, ProbabilityTheory.klInf_finitelySupported_mixtures, ProbabilityTheory.maxLogGrowth_finitelySupported_mixtures_eq_zero, ProbabilityTheory.absolutelyContinuousSet_of_klInf_ne_top, ProbabilityTheory.integrable_posLog_of_klInf_constraintNull_ne_top, ProbabilityTheory.klInf_constraintNull_eq_maxEPower_of_klInf_ne_top}
Consider the following three nulls.
\begin{enumerate}
  \item On $\cX = (0, 1]$, let $g_1(x) = x - \tfrac12$ and $g_2 = -g_1$, so that the null is the set of laws with mean $\tfrac12$, and let $Q = \delta_1$.
    Then $\KLinf(Q, \cP_g) = \log 2$, but $\KL(Q, P) > \log 2$ for every $P \in \cP_g$.
    The supremum $\log 2$ of the dual formula is attained by the constraint e-variable $2x$.
  \item On $\cX = \R$, let $g(x) = x$, so that the null is the set of laws with a finite first moment and a mean at most $0$.
    Then all e-variables are at most $1$, and $a_n(Q, \cP_g) = 0$ for all $Q$ and all $n$, hence $d_\star(Q, \cP_g) = 0$.
    If $\E_Q[\log^+|X|] < \infty$, then $\KLinf(Q, \cP_g) = 0$, also when $\E_Q|X| = \infty$, as for the Cauchy law.
    If $\E_Q[\log^+|X|] = \infty$, as for the law of $e^{2^N}$ with $\Prob(N = n) = 2^{-(n+1)}$ for $n \ge 0$, then $\KLinf(Q, \cP_g) = \infty > d_\star(Q, \cP_g)$.
  \item On $[0, 1]$, let $Q$ be the Lebesgue measure and let $\cP$ be the convex hull of the laws $\tfrac12 (Q + \delta_x)$ for $x \in [0, 1]$.
    Then $\cP$ is not dominated, $\KLinf(Q, \cP) = \log 2$ and $a_1(Q, \cP) = 0$.
\end{enumerate}
\end{counterexample}

\citet[Example 3.9]{larsson2026testing} showed that the constant $1$ is the only admissible e-variable of the laws with mean zero on $\R$.
Item 2 complements it with the values of $\KLinf$.
More generally, if $\KLinf(Q, \cP_g)$ is finite, then $Q \ll \cP_g$ and $\E_Q[\log^+|g_i|] < \infty$ for all $i$.
As a consequence, the dual formula holds whenever $\KLinf$ is finite.

\subsection{Formulas for the rate}

Outside of these cases, the rate is still a min--max value, provided that we replace the null by a closure in which mass can be lost.
On a countable alphabet $\cX$, with the $\sigma$-algebra of all its subsets, a measure is a function on $\cX$.
We denote by $\cP^{v}$ the closure of $\cP$ in $[0, 1]^{\cX}$ for pointwise convergence, and we call it the \emph{pointwise closure} of the null.
That set is compact and metrizable, and by Fatou's lemma its members are measures of mass at most one.
On such an alphabet, $\KL(Q, S) = \sum_x Q\{x\}\log(Q\{x\}/S\{x\})$.
We now define a second closure, directly from the e-variables.

\begin{definition}[The saturation of an i.i.d.\ null]\label{rate-and-entropy-saturation}
\lean{ProbabilityTheory.iidSaturation}
The \emph{saturation} of $\cP$ is the set
\[
  \bar\cS = \bigl\{S \text{ a finite measure on } \cX : S^{\otimes n} \in \eff(\cP^{\otimes n}) \text{ for every } n \ge 1\bigr\}.
\]
\end{definition}

The members of the saturation have mass at most one, and the saturation contains $\cP$.
It is the set of the measures such that any e-variable, for any number of observations, has expectation at most one under the i.i.d.\ product of that measure.

\begin{theorem}[On a countable alphabet, the rate is the smallest divergence to the pointwise closure]\label{rate-and-entropy-countable}
\lean{ProbabilityTheory.pointwiseClosure, ProbabilityTheory.bipolarRate_eq_klInf_pointwiseClosure, ProbabilityTheory.exists_mem_pointwiseClosure_bipolarRate_eq_klIntegral, ProbabilityTheory.bipolarRate_eq_klInf_iidSaturation, ProbabilityTheory.mem_effectiveSet_sampleNull_iff_exists_le_lintegral_pi}
For any null $\cP$ and any $Q$ on a countable alphabet,
\[
  d_\star(Q, \cP) = \min_{S \in \cP^{v}} \KL(Q, S) = \inf_{S \in \bar\cS} \KL(Q, S).
\]
Moreover, for all $n \ge 1$, $\eff(\cP^{\otimes n})$ is the set of the measures
$\mu \le \int S^{\otimes n}\,\nu(\dd S)$ for some probability measure $\nu$ on $\cP^{v}$.
\end{theorem}

\begin{proof}[Proof idea]
By Fatou's lemma, the pointwise closure is contained in the saturation.
For $S \in \bar\cS$ and an e-variable $E$ of $\cP^{\otimes n}$, we have $\E_{S^{\otimes n}}[E] \le 1$, hence $\E_{Q^{\otimes n}}[\log E] \le n\KL(Q, S)$ by the inequality of Donsker and Varadhan.
This gives $d_\star \le \inf_{S \in \bar\cS} \KL(Q, S) \le \inf_{S \in \cP^{v}} \KL(Q, S)$.
For the lower bound, we merge the complement of a finite set $F \subseteq \cX$ into one point.
The rate can only decrease, and on the finite alphabet so obtained, \cref{rate-and-entropy-finite} applies to the images of the null laws.
In the variational formula of Donsker and Varadhan for the merged laws, each term is a continuous function of the masses that the null law gives to the points of $F$.
By compactness of $\cP^{v}$, some $S \in \cP^{v}$ makes all these terms at most $d_\star$, for all finite sets $F$ at once, and letting $F$ increase to $\cX$ gives $\KL(Q, S) \le d_\star$.
The members of the effective null have masses in the smallest convex, solid and closed set of functions that contains the masses of the laws $P^{\otimes n}$ \citep[Lemma~4.5]{larsson2025numeraire}.
The measures below mixtures of the $S^{\otimes n}$ form such a set, by compactness of the probability measures on $\cP^{v}$.
We give a complete proof in \cref{app:proofs}.
\end{proof}

On a countable alphabet, the gap between $d_\star$ and $\KLinf$ comes only from the limits of null laws that are not in the null, including limits that have lost mass.
On a general space, we take the limits on all measurable sets of all blocks of observations, among finitely additive measures.
For $k \ge 1$, let $\ba(\cX^k)$ be the space of the bounded finitely additive signed measures on $(\cX^k, \cA^{\otimes k})$, with the topology of convergence on all measurable sets.
A nonnegative $\nu \in \ba(\cX^k)$ is the sum $\nu = \nu_c + \nu_p$ of a countably additive part and a purely finitely additive part.
For a probability measure $R$ on $\cX^k$, a nonnegative $\nu \in \ba(\cX^k)$ and a finite measurable partition $\pi$ of $\cX^k$, let
\[
  \KL_\pi(R, \nu) = \sum_{A \in \pi} R(A)\log\frac{R(A)}{\nu(A)}, \qquad \KL(R, \nu) = \sup_\pi \KL_\pi(R, \nu) = \KL(R, \nu_c),
\]
where the supremum is over all finite measurable partitions, with the conventions $0 \log(0/x) = 0$ and $r\log(r/0) = \infty$
for $r > 0$ \citep[Definition 2.2 and Proposition 2.5]{ram2026strong}.

\begin{definition}[Generalized null laws]\label{rate-and-entropy-generalized}
\lean{ProbabilityTheory.blockLaws, ProbabilityTheory.generalizedNullLaws, ProbabilityTheory.partitionDivergence, MeasureTheory.countablyAdditivePart}
The set $\cC$ of the \emph{generalized null laws} of $\cP$ is the closure of
$\{(P^{\otimes k})_{k \ge 1} : P \in \cP\}$ in the product over $k \ge 1$ of the spaces $\ba(\cX^k)$.
\end{definition}

The set $\cC$ is compact.
A member $\nu = (\nu_k)_{k \ge 1}$ of that set is a sequence of finitely additive probabilities, which is a product on product partitions in the following sense.
If $\pi$ is a finite measurable partition of $\cX^k$, then the restriction of $\nu_{mk}$ to the partition $\pi^{\otimes m}$ of $\cX^{mk}$ is the $m$-th power of the restriction of $\nu_k$ to $\pi$.
That property holds for each $(P^{\otimes k})_k$, and it passes to limits since it involves only finitely many cell masses.

\begin{theorem}[The rate on a general space]\label{rate-and-entropy-general}
\lean{ProbabilityTheory.bipolarRate_eq_iInf_generalizedNullLaws, ProbabilityTheory.exists_mem_generalizedNullLaws_bipolarRate_eq, ProbabilityTheory.bipolarRate_eq_iSup_iInf_klDiv_map, ProbabilityTheory.partitionDivergence_add_le_of_mem_generalizedNullLaws, ProbabilityTheory.tendsto_partitionDivergence_div_of_mem_generalizedNullLaws}
For any measurable space, any null $\cP$ and any $Q$,
\[
  d_\star(Q, \cP) = \min_{\nu \in \cC}\,\sup_{k \ge 1}\,\frac1k\,\KL(Q^{\otimes k}, \nu_k)
  = \sup_{k,\,\pi}\,\frac1k\,\inf_{P \in \cP} \KL_\pi(Q^{\otimes k}, P^{\otimes k}),
\]
where $\pi$ ranges over the finite measurable partitions of $\cX^k$.
For $\nu \in \cC$, the sequence $\KL(Q^{\otimes k}, \nu_k)$ is superadditive, hence the supremum over $k$ is a limit.
\end{theorem}

\begin{proof}[Proof idea]
Let $L$ be the last expression.
We first show that $d_\star = L$.
By truncation and discretization, an e-variable of $\cP^{\otimes k}$ is approximated, in expected logarithm under $Q^{\otimes k}$, by an e-variable that is constant on the cells of a finite partition $\pi$.
On these cells, the inequality of Donsker and Varadhan bounds its expected logarithm by $\inf_{P \in \cP} \KL_\pi(Q^{\otimes k}, P^{\otimes k})$, which gives $d_\star \le L$.
To prove $L \le d_\star$, we take the blocks of $k$ observations as observations, and we merge each block into its cell of $\pi$.
The rate of the blocks is $k\,d_\star$, merging can only decrease it, and \cref{rate-and-entropy-finite} gives the rate of the merged problem, on the finite alphabet $\pi$.
For $\nu \in \cC$, the finitely additive measure $\nu_k$ is a limit of the laws $P^{\otimes k}$, hence its countably additive part belongs to $\eff(\cP^{\otimes k})$, and $a_k \le \KL(Q^{\otimes k}, \nu_k)$ by the duality quoted after \cref{defs-numeraire}.
This gives $d_\star \le \sup_k \frac1k \KL(Q^{\otimes k}, \nu_k)$.
Finally, for $\varepsilon > 0$, the sets of the $\nu \in \cC$ with $\KL_\pi(Q^{\otimes k}, \nu_k) \le k(d_\star + \varepsilon)$ are closed.
By the inequality $L \le d_\star$, any finitely many of them contain the sequence $(P^{\otimes k})_k$ of some $P \in \cP$, as we see with a common multiple of the block lengths and a common refinement of the partitions.
By compactness of $\cC$, some $\nu$ lies in all of them, hence $\sup_k \frac1k \KL(Q^{\otimes k}, \nu_k) \le d_\star$, and the minimum is attained at $\nu$.
We give a complete proof in \cref{app:proofs}.
\end{proof}

\citet[Corollary 3.6]{ram2026strong} proved the duality for a single block.
They showed that $a_k(Q, \cP)$ is the smallest relative entropy from $Q^{\otimes k}$ to the weak-$*$ closed convex hull of $\cP^{\otimes k}$ in $\ba(\cX^k)$.
We extend that result to the rate, with a single generalized null law for all block lengths.

When the countably additive parts of the generalized null laws are powers, as is the case on a countable alphabet, the formula becomes single-letter: $d_\star = \inf_{S \in \bar\cS} \KL(Q, S)$.
It is not known whether that formula holds on all spaces.

The generalized null laws are limits for the weak-$*$ topology on the finitely additive set functions, seen as the dual of the bounded measurable functions.
On the probability measures, that topology is the $\tau$-topology.
\citet[Section~3.1]{ramdas2026complete} used the same closures, applied to the convex hulls of the laws of the blocks under the null and under a class of alternatives, in order to answer a qualitative question.
He showed that a test of power one exists if and only if the class is a countable union of pieces whose closed hulls are at positive total variation distance from the closed hull of the null, for some block length (his Proposition~3.8 and Corollary~3.9, after \citealt{larsson2026complete}).
\Cref{rate-and-entropy-general} is the quantitative counterpart of that result, since it expresses the rate as a divergence to these closures.

\subsection{Gaps}

On an infinite alphabet, a gap $d_\star < \KLinf$ is possible, even when the null is closed.

\begin{counterexample}[A closed null on $\N$ with $d_\star = \log 2$ and $\KLinf = \infty$]\label{rate-and-entropy-gap}
\lean{ProbabilityTheory.klInf_cond_dirac_mixtures, ProbabilityTheory.bipolarRate_cond_dirac_mixtures, ProbabilityTheory.isClosed_cond_dirac_mixtures}
On $\N$, let $Q\{x\} = 2^{-(x+1)}$, and for $j \ge 1$, let
$P_j = \tfrac12\,Q(\,\cdot \mid \N \setminus \{j\}) + \tfrac12\,\delta_{j+1}$ and $\cP = \{P_j : j \ge 1\}$.
\begin{enumerate}
  \item $\KL(Q, P_j) = \infty$ for all $j$, hence $\KLinf(Q, \cP) = \infty$.
  \item $d_\star(Q, \cP) = \log 2$.
  \item The null $\cP$ is closed in the set of probability measures on $\N$, for the topology of weak convergence.
\end{enumerate}
\end{counterexample}

\begin{proof}[Proof idea]
Item 1 holds because $P_j\{j\} = 0 < Q\{j\}$.
For the upper bound of item 2, the measure $P_j^{\otimes n}$ is at least $2^{-n}$ times the restriction of $Q^{\otimes n}$ to the samples in which $j$ does not occur.
By Fatou's lemma, we obtain $\int E\,\dd Q^{\otimes n} \le 2^n$ for all e-variables $E$ of $\cP^{\otimes n}$, and the bound follows by Jensen's inequality.
For the lower bound, a law $R$ that is close to $Q$ on finitely many points has $\KL(R, P_j) = \infty$ for small $j$.
For large $j$, the Donsker--Varadhan inequality applied to a multiple of the indicator of a tail gives a lower bound on $\KL(R, P_j)$ close to $\log 2$, and we conclude with statement 3 of \cref{rate-and-entropy-variational}.
Item 3 holds because $P_j\{j + 1\} \ge \frac12$: the laws $P_j$ with large $j$ stay away from any law that gives mass more than one half to a bounded set.
\end{proof}

\Cref{rate-and-entropy-countable} recovers that gap.
For $j > x$, we have $P_j\{x\} = \tfrac12 Q\{x\}/(1 - Q\{j\})$.
As a consequence, $\cP^{v} = \cP \cup \{\tfrac12 Q\}$ and $d_\star = \KL(Q, \tfrac12 Q) = \log 2$.
Half of the mass escapes to infinity with the atoms $\delta_{j+1}$.
The limit must be kept as a measure of mass $\tfrac12$, since the only probability measures in the saturation are the null laws.
The property that fails here is the lower semicontinuity of $\KLinf(\,\cdot\,, \cP)$ at $Q$.
Indeed, the laws $R_j = Q(\,\cdot \mid \N \setminus \{j\})$ tend to $Q$ in total variation, and $\KLinf(R_j, \cP) = \log 2 - q_j\log(1 + 1/q_j)$ with $q_j = Q\{j + 1\}/(1 - Q\{j\})$.
Numerically, that value is about $0.369$ for $j = 1$, and it tends to $\log 2$ from below.
The rate lies between the two envelopes of \cref{rate-and-entropy-envelopes}.

\begin{theorem}[Sequential lower semicontinuity is necessary]\label{rate-and-entropy-sequential}
\lean{ProbabilityTheory.tauEnvelope_klInf_le_bipolarRate, ProbabilityTheory.bipolarRate_le_seqTauEnvelope, MeasureTheory.seqTauEnvelope_le}
For any null $\cP$ and any $Q$,
$\Phi_1^\tau(Q) \le d_\star(Q, \cP) \le \Phi_1^{\tau,\mathrm{seq}}(Q) \le \KLinf(Q, \cP)$.
In particular, if $d_\star = \KLinf$, then $\KLinf(\,\cdot\,, \cP)$ is lower semicontinuous at $Q$ in the sequential sense.
\end{theorem}

For the gap null, both envelopes are therefore equal to $\log 2$.
We now give two nulls on the circle, which show that neither notion of semicontinuity is both necessary and sufficient.
Let $\cX = [0, 1)$, with addition modulo one and its Borel sets.
Let $Q$ be Lebesgue measure, and let $U_{x_0, N}$ be the uniform law on the coset $\{x_0 + j/N : 0 \le j < N\}$.

\begin{theorem}[The coset null: equality without neighborhood semicontinuity]\label{rate-and-entropy-coset}
\lean{ProbabilityTheory.maxLogGrowth_one_coset_mixtures_eq_zero, ProbabilityTheory.klInf_coset_mixtures, ProbabilityTheory.bipolarRate_coset_mixtures, ProbabilityTheory.exists_coset_mixture_forall_abs_integral_sub_le, ProbabilityTheory.tauEnvelope_klInf_coset_mixtures_eq_zero, BanditRate.maxLogGrowth_two_cosetNull_zero, ProbabilityTheory.seqTauEnvelope_klInf_coset_mixtures, MeasureTheory.seqTauEnvelope_le_liminf}
Let $\varepsilon \in [0, 1)$ and
$\cP_\varepsilon = \{(1 - \varepsilon)\,U_{x_0, N} + \varepsilon\,Q : x_0 \in \cX,\ N \ge 1\}$.
\begin{enumerate}
  \item Any neighborhood of $Q$ for the $\tau$-topology contains a member of $\cP_\varepsilon$.
  Hence $\Phi_1^\tau(Q) = 0$ and $a_1(Q, \cP_\varepsilon) = 0$.
  \item $\KLinf(Q, \cP_\varepsilon) = \log(1/\varepsilon)$, which is infinite for $\varepsilon = 0$.
  \item $d_\star(Q, \cP_\varepsilon) = \log(1/\varepsilon)$. For $\varepsilon = 0$, $a_2 = \infty$.
  \item $\Phi_1^{\tau,\mathrm{seq}}(Q) = \log(1/\varepsilon)$, and no sequence of members of $\cP_\varepsilon$
  converges to $Q$ on all measurable sets.
\end{enumerate}
\end{theorem}

Lebesgue measure is in the $\tau$-closure of the coset laws.
However, the squares of the coset laws give mass at least $(1 - \varepsilon)^2$ to $\{x_1 - x_2 \in \mathbb{Q}\}$, which is a null set for $Q^{\otimes 2}$.
Thus, statistics of pairs of observations give the statistician evidence against the null that no statistic of a single observation provides.

\begin{counterexample}[The finite-support null: sequential semicontinuity without equality]\label{rate-and-entropy-finite-support}
\lean{ProbabilityTheory.maxLogGrowth_finitelySupported_mixtures_eq_zero, ProbabilityTheory.bipolarRate_finitelySupported_mixtures_eq_zero, ProbabilityTheory.klInf_finitelySupported_mixtures, ProbabilityTheory.tauEnvelope_klInf_finitelySupported_mixtures_eq_zero, ProbabilityTheory.seqTauEnvelope_klInf_finitelySupported_mixtures}
Let $\varepsilon \in [0, 1)$ and let
$\cP'_\varepsilon = \{(1 - \varepsilon) F + \varepsilon Q : F \text{ a law carried by a finite set}\}$, which
contains $\cP_\varepsilon$.
Then $\Phi_1^\tau(Q) = 0$,
$\Phi_1^{\tau,\mathrm{seq}}(Q) = \KLinf(Q, \cP'_\varepsilon) = \log(1/\varepsilon)$, and
$a_n(Q, \cP'_\varepsilon) = 0$ for all $n$.
In particular, $d_\star(Q, \cP'_\varepsilon) = 0$.
\end{counterexample}

\begin{corollary}[No single-letter envelope gives the rate]\label{rate-and-entropy-no-envelope}
\lean{ProbabilityTheory.not_exists_forall_bipolarRate_eq_envelopes, ProbabilityTheory.maxLogGrowth_one_coset_mixtures_eq_zero, ProbabilityTheory.maxLogGrowth_finitelySupported_mixtures_eq_zero, ProbabilityTheory.tauEnvelope_klInf_coset_mixtures_eq_zero, ProbabilityTheory.tauEnvelope_klInf_finitelySupported_mixtures_eq_zero, ProbabilityTheory.seqTauEnvelope_klInf_coset_mixtures, ProbabilityTheory.seqTauEnvelope_klInf_finitelySupported_mixtures, ProbabilityTheory.klInf_coset_mixtures, ProbabilityTheory.klInf_finitelySupported_mixtures, ProbabilityTheory.bipolarRate_coset_mixtures, ProbabilityTheory.bipolarRate_finitelySupported_mixtures_eq_zero}
At the Lebesgue measure $Q$, the nulls $\cP_\varepsilon$ and $\cP'_\varepsilon$, with $0 < \varepsilon < 1$, have the same $a_1 = 0$, the same
neighborhood envelope $\Phi_1^\tau(Q) = 0$, the same sequential envelope and the same
$\KLinf = \log(1/\varepsilon)$.
However, their rates are $\log(1/\varepsilon)$ and $0$ respectively.
Thus $d_\star$ is not a function of these four numbers.
Lower semicontinuity in the neighborhood sense is sufficient but not necessary for $d_\star = \KLinf$, while lower semicontinuity in the sequential sense is necessary but not sufficient.
Finally, the supremum over $n$ in statement 2 of \cref{rate-and-entropy-variational} cannot be dropped.
\end{corollary}

\Cref{tab:value-five-numbers} collects the numbers of the chain
$a_1 \le \Phi_1^\tau \le d_\star \le \Phi_1^{\tau,\mathrm{seq}} \le \KLinf$ in the examples.
Each inequality is strict in some row of the table.
For the two coins, $\Phi_1^\tau(Q) = \KLinf$, since on a finite alphabet the hypothesis of \cref{rate-and-entropy-semicontinuity} holds, which is how \cref{rate-and-entropy-finite} is proved.
These examples appear again in the other settings of the paper.
In \cref{sec:design}, we apply the results on finite and countable alphabets to the block problems of a design.

\begin{table}[ht]
\centering
\small
\begin{tabular}{@{}lccccc@{}}
\toprule
Null and alternative & $a_1$ & $\Phi_1^\tau(Q)$ & $d_\star$ & $\Phi_1^{\tau,\mathrm{seq}}(Q)$ & $\KLinf$ \\
\midrule
Two atoms & $\log 2$ & $\log 2$ & $\log 2$ & $\log 2$ & $\log 2$ \\
Two coins & $0$ & $\log\frac54$ & $\log\frac54$ & $\log\frac54$ & $\log\frac54$ \\
Coset null (\cref{rate-and-entropy-coset}) & $0$ & $0$ & $\log\frac1\varepsilon$ & $\log\frac1\varepsilon$ & $\log\frac1\varepsilon$ \\
Finite-support null (\cref{rate-and-entropy-finite-support}) & $0$ & $0$ & $0$ & $\log\frac1\varepsilon$ & $\log\frac1\varepsilon$ \\
Null laws converging to $Q$ & $0$ & $0$ & $0$ & $0$ & $> \frac12$ \\
Gap null on $\N$ (\cref{rate-and-entropy-gap}) & $\le 0.301$ & $\log 2$ & $\log 2$ & $\log 2$ & $\infty$ \\
\bottomrule
\end{tabular}
\caption{The five numbers in the examples. The two coins are the null $\{\Ber(\frac15), \Ber(\frac45)\}$ against the alternative
$\Ber(\frac12)$. The two atoms and the null laws converging to $Q$ are Propositions 5.5 and 5.4 of
\citet{ram2026optimal}, respectively. For the gap
null, $0.301$ is a numerical upper bound. It is the divergence from $Q$ to the best mixture of $\tfrac12 Q$ and of the
$P_j$ with $j \le 40$, which are all members of $\eff(\cP)$.}
\label{tab:value-five-numbers}
\end{table}

\section{Attaining \texorpdfstring{$d_\star$}{d*} without knowing \texorpdfstring{$Q$}{Q}}\label{sec:universal}

The tests of \cref{rate-tests} and the numeraires of \cref{rate-as-numeraire} attain the rate, but they are built from the alternative $Q$.
In this section, we look for one e-process, fixed in advance, that attains $d_\star(Q, \cP)$ under all $Q$ in a class (\cref{universal-attain}).
We derived several results to answer this question, but most of them are also provided by the concurrent work of \citet{ramdas2026complete} (note that he writes $\Gamma(Q)$ for our $d_\star(Q, \cP)$).
The questions in this section are natural continuations of the previous work of Ramdas and collaborators, and it is right to leave the proofs to \citet{ramdas2026complete}.
We hence do not give the proofs here.
The main answer is that a class has an e-process that attains the rate everywhere if and only if countably many block e-variables determine the rate on it, and a class that is separable in total variation has one.
We still list the results in \Cref{sec:universal-classes,sec:universal-dominated}, for two reasons.
First, they are the case of a single stream in the setting of \cref{sec:design}, and the identification algorithms of that section rely on the same countable families of block e-variables (\cref{design-learning,design-experts-iff}).
Second, their Lean statements can be reused for further formalization.
In \cref{sec:universal-undominated}, we recall that without domination, no e-process may attain the rate, even on a standard Borel space.
We then show that the numeraires against a prior attain the rate on the Kullback--Leibler support of the prior (\cref{universal-mixture}).
This settles a conjecture of \citet{ramdas2025hypothesis}, once the constant in that conjecture, the value $a_1$ of one observation, is replaced by the rate $d_\star$.
With $a_1$, the conjecture fails (\cref{universal-target}).
All statements are pointwise in $Q$, unlike the uniform growth over a class of \citet[Section~6]{ram2026optimal}.
We work in the setting of \cref{sec:setting-time,sec:setting-rate}.
The null $\cP$ is fixed, and we write $a_n(Q)$ and $d_\star(Q)$ for $a_n(Q, \cP)$ and $d_\star(Q, \cP)$.
By a class of alternatives, we mean a set $\cQ$ of probability measures on $(\cX, \cA)$.

\begin{definition}[Attaining the rate on a class]\label{universal-attain}
\lean{ProbabilityTheory.AttainsBipolarRate}
An e-process $E$ for the i.i.d.\ null of $\cP$, in the filtration of the observations, \emph{attains the rate
on} $\cQ$ if for all $Q \in \cQ$,
\[
  \frac1n \log E_n \longrightarrow d_\star(Q, \cP) \qquad Q^{\otimes \N}\text{-almost surely}.
\]
\end{definition}

\citet[Section~7]{ram2026power} call the lower bound $\liminf_n \frac1n \log E_n \ge d_\star(Q, \cP)$ pointwise pathwise REGROW.
Our definition is pointwise, in the sense that the time after which $\frac1n \log E_n$ stays close to $d_\star(Q, \cP)$ may depend on $Q$.
We do not require anything of $\inf_{Q \in \cQ} \E_Q[\log E_n]$.

By \cref{rate-as-upper}, an e-process attains the rate on $\cQ$ as soon as $\liminf_n \frac1n \log E_n \ge d_\star(Q)$ almost surely for all $Q \in \cQ$.
If $d_\star(Q) < \infty$, such an e-process satisfies $\liminf_n \frac1n (\log E_n - \log W_n) \ge 0$ almost surely for any e-process $W$.
That is, it is almost surely log-optimal at $Q$ in the sense of \citet[Definition~2.1]{waudbysmith2025instance}.

\subsection{The classes on which the rate is attained}\label{sec:universal-classes}

Finding one e-process that attains the rate on a class is equivalent to finding a countable family of block e-variables that determines the rate on the class.

\begin{proposition}[{The classes on which the rate is attained; see also \citealt[Theorem~3.23]{ramdas2026complete}}]\label{universal-countable}
\lean{ProbabilityTheory.exists_attainsBipolarRate_tfae, ProbabilityTheory.exists_isEProcess_attainsBipolarRate_of_le_iSup, ProbabilityTheory.exists_isEProcess_tendsto_hittingAfter_div_log_of_le_iSup}
Let $\cQ$ be a class of alternatives on a measurable space $(\cX, \cA)$. The following are equivalent:
\begin{enumerate}
  \item Some e-process for the i.i.d.\ null of $\cP$, in the filtration of the observations, attains the rate
  on $\cQ$.
  \item There exist e-variables $M_n$ of $\cP^{\otimes n}$, $n \ge 1$, such that
  $\liminf_n \frac1n \log M_n(X_1, \dots, X_n) \ge d_\star(Q)$ $Q^{\otimes \N}$-almost surely for all $Q \in \cQ$.
  \item There exist integers $m_i \ge 1$ and e-variables $F_i$ of $\cP^{\otimes m_i}$ with bounded logarithm,
  $i \ge 1$, such that $\sup_i \frac{1}{m_i} \E_{Q^{\otimes m_i}}[\log F_i] = d_\star(Q)$ for all $Q \in \cQ$.
\end{enumerate}
Under these conditions, the e-processes of \cref{universal-eprocess,universal-tests} below, built from the family of statement 3, have at all $Q \in \cQ$ the properties that those theorems state for the dominated alternatives.
\end{proposition}

The countable family must determine $d_\star$, and a separating family of events is not enough (\cref{universal-borel}).
The statement is \citet[Theorem~3.23 and Proposition~3.24]{ramdas2026complete}, which also gives the convergence in expectation and a converse for tests.
Statement 2 is its almost sure form, by \cref{rate-as-upper}.
We omit the proof, but we note that the e-process of the Lean proof is the time-mixture of \citet[Section~7.9]{ramdas2025hypothesis}.
Let $\Pi^i_k$ be the product of $F_i$ over the first $k$ blocks of $m_i$ observations.
That e-process is
\[
  E_n = \sum_{j = 1}^n \frac{1}{j (j + 1)} \sum_{i \ge 1} 2^{-i} \, \Pi^i_{\lfloor j / m_i \rfloor} ,
\]
where the sum over $i$ is an e-variable of the first $j$ observations.
Each term enters the sum at time $j$ and then stays in it, so that $E$ is nondecreasing.

\subsection{One e-process for a dominated class}\label{sec:universal-dominated}

If the space is countably generated and the class is dominated, we obtain the family of statement 3 of \cref{universal-countable}.
That family is a countable list of block e-variables, which replaces the block e-variable of \cref{rate-tests} (chosen for one alternative) and works for all the dominated alternatives.

\begin{lemma}[{A countable family that determines the rate; see also \citealt[Proposition~3.25]{ramdas2026complete}}]\label{universal-family}
\lean{ProbabilityTheory.exists_iSup_integral_div_eq_bipolarRate}
Let $(\cX, \cA)$ be countably generated and let $\rho$ be a $\sigma$-finite measure on it. There exist integers
$m_i \ge 1$ and e-variables $F_i$ of $\cP^{\otimes m_i}$ with bounded logarithm, $i \ge 1$, such that for all
probability measures $Q \ll \rho$,
\[
  \sup_{i \ge 1} \frac{1}{m_i} \E_{Q^{\otimes m_i}}[\log F_i] = d_\star(Q).
\]
\end{lemma}

We use domination only in this lemma, and only for the alternatives.
\citet[Proposition~3.25(a)]{ramdas2026complete} obtains the family for any class of alternatives that is separable in total variation, on any measurable space.
We compare the two conditions in the next remark.

\begin{remark}[Domination and separability in total variation]\label{universal-dominated-separable}
\lean{MeasureTheory.IsTVSeparable.exists_isProbabilityMeasure_absolutelyContinuous, MeasureTheory.isTVSeparable_setOf_absolutelyContinuous}
We write $\mathrm{TV}(Q, R) = \sup_A \lvert Q(A) - R(A) \rvert$.
On any measurable space, a class of probability measures that is separable for $\mathrm{TV}$ is dominated by a probability measure, namely $\sum_k 2^{-k} Q_k$ for a dense sequence $(Q_k)$ of the class.
On a countably generated space, the converse holds: the probability measures dominated by a $\sigma$-finite $\rho$ form a separable set.
Indeed, their densities with respect to $\rho$ lie in $L^1(\rho)$, which is separable, and $\mathrm{TV}$ is half the $L^1(\rho)$ distance between the densities.
As a consequence, on a countably generated space, a class is separable for $\mathrm{TV}$ if and only if it is dominated by one $\sigma$-finite measure.
Thus \cref{universal-family} and \citet[Proposition~3.25(a)]{ramdas2026complete} apply to the same classes on such a space.

On other spaces, separability is the stronger condition, and domination alone does not give the conclusion of \cref{universal-eprocess} (\cref{universal-bits}).
\end{remark}

\begin{theorem}[One e-process at the rate for every dominated alternative]\label{universal-eprocess}
\lean{ProbabilityTheory.exists_isEProcess_ae_tendsto_log_div_bipolarRate}
Let $(\cX, \cA)$ be countably generated and let $\rho$ be a $\sigma$-finite measure on it. There exists an e-process $E$
for the i.i.d.\ null of $\cP$, in the filtration of the observations, such that $n \mapsto E_n$ is nondecreasing on
all paths and such that for all probability measures $Q \ll \rho$,
\[
  \frac1n \log E_n \longrightarrow d_\star(Q, \cP) \qquad Q^{\otimes \N}\text{-almost surely},
\]
including when $d_\star(Q, \cP) = \infty$.
That is, $E$ attains the rate on the class of the probability measures dominated by $\rho$.
\end{theorem}

The theorem applies to any countable class $\{Q_1, Q_2, \dots\}$, with $\rho = \sum_j 2^{-j} Q_j$, to the laws that have a density with respect to a given $\sigma$-finite measure, and to all the laws on a countable space.
It does not apply to all the laws on an uncountable space.
We make no assumption on the null.
In particular, the null need not have a dominating measure or be convex or compact, and we do not assume any semicontinuity.
\citet[Theorem~7.2]{ram2026power} proved a similar result under another hypothesis.
On a Polish space, suppose that $R \mapsto \KLinf(R, \cP)$ is weakly lower semicontinuous at each point of a class, which need not be dominated.
Then they build one nondecreasing e-process such that $\liminf_n \frac1n \log E_n \ge \KLinf(Q, \cP)$ almost surely for all $Q$ in the class.
Under that hypothesis, $\KLinf = d_\star$ on the class by \cref{rate-and-entropy-semicontinuity}, hence that e-process attains the rate.
Neither of the two hypotheses implies the other.
Without semicontinuity, the rate can be smaller than $\KLinf$, even for a convex null, and no e-process can then grow at the rate $\KLinf$.
The next counterexample is such a case.

\begin{counterexample}[A convex null with rate zero and infinite relative entropy]\label{universal-convex}
\lean{ProbabilityTheory.klInf_finitelySupported_mixtures, ProbabilityTheory.maxLogGrowth_finitelySupported_mixtures_eq_zero, ProbabilityTheory.bipolarRate_finitelySupported_mixtures_eq_zero, ProbabilityTheory.exists_isEProcess_ae_tendsto_log_div_bipolarRate}
Let $\cP$ be the set of the finitely supported probability measures on $[0, \frac12]$, which is a convex set, and let $Q$ be the uniform law on $[0, \frac12]$.
Then $\KLinf(Q, \cP) = \infty$, since $Q$ is not absolutely continuous with respect to any finitely supported law.
On the other hand, $a_n(Q) = 0$ for all $n$, hence $d_\star(Q) = 0$.
With $\rho$ the Lebesgue measure, the e-process of \cref{universal-eprocess} satisfies $\frac1n \log E_n \to 0$ under $Q$.
\end{counterexample}

With the same family of block e-variables, we also obtain tests for which the expected number of observations is optimal to first order at all dominated alternatives.

\begin{theorem}[{Tests at the rate for every dominated alternative; see also \citealt[Proposition~3.24]{ramdas2026complete}}]\label{universal-tests}
\lean{ProbabilityTheory.exists_iSup_integral_div_eq_bipolarRate, ProbabilityTheory.exists_isEProcess_attainsBipolarRate_of_le_iSup, ProbabilityTheory.exists_isEProcess_tendsto_hittingAfter_div_log, ProbabilityTheory.IsEProcess.isLevelStoppingTime_hittingAfter}
Under the hypotheses of \cref{universal-eprocess}, there exists an e-process $E$ with the properties stated there
and such that:
\begin{enumerate}
\item $E_\infty = \lim_n E_n$ satisfies $\E_P[E_\infty] \le 1$ for all $P \in \cP$, hence
  $\E_P[E_\tau] \le 1$ for any stopping time $\tau$ with values in $\N \cup \{\infty\}$;
\item for all probability measures $Q \ll \rho$, $\frac1n \E_Q[\log E_n] \to d_\star(Q, \cP)$;
\item the stopping times $\tau_\alpha = \inf\{n : E_n \ge 1/\alpha\}$ are sequential tests of level $\alpha$,
  and for all probability measures $Q \ll \rho$ such that $0 < d_\star(Q, \cP) < \infty$, as $\alpha \to 0$,
  \[
    \frac{\tau_\alpha}{\log(1/\alpha)} \to \frac{1}{d_\star(Q, \cP)} \quad Q^{\otimes \N}\text{-almost surely},
    \qquad \frac{\E_Q[\tau_\alpha]}{\log(1/\alpha)} \to \frac{1}{d_\star(Q, \cP)}.
  \]
\end{enumerate}
\end{theorem}

The tests $\tau_\alpha$ do not depend on $Q$, and by \cref{rate-stopping}, they are optimal to first order in expectation at all dominated alternatives.

\subsection{Classes that are not dominated}\label{sec:universal-undominated}

In \cref{universal-eprocess,universal-tests}, we use domination only to obtain the countable family of statement 3 of \cref{universal-countable}.
Any countable class also satisfies statement 3.
Indeed, for one alternative $Q$, e-variables with bounded logarithm approach each $a_n(Q)/n$, by truncation, and a countable union of such families is again such a family.
Without domination, the family may not exist, even on a standard Borel space.
\citet[Example~3.29]{ramdas2026complete} gives a Borel null and a Borel class on a compact Polish space, such that the rate equals the smallest relative entropy at all alternatives, and on which any e-process falls short of the rate by a fixed amount at uncountably many alternatives.
In the version of that example without its Bernoulli coordinate, each alternative can be tested alone, but no test of level $\alpha < 1$ has power one against the class.
As a consequence, a positive rate at all alternatives, which such a test requires \citep[Section~6.3]{ram2026optimal}, is not enough.
With a Borel null, the class can even be compact: we give such a class in \cref{app:borel} (\cref{universal-borel}).

A countable family exists without domination if the smallest relative entropy is lower semicontinuous at each point of the class, for a topology given by countably many test functions.
On a Polish space with the weak topology, this follows by \cref{universal-countable} from the theorem of \citet{ram2026power} quoted above \citep[see also][Proposition~3.25(b)]{ramdas2026complete}.
We prove it in \cref{design-testfunctions} for several arms and any countable set of integrable test functions.

\subsection{Numeraires against a prior}

The second way to proceed without knowing the alternative is to put a prior on it.
Let $\cM$ be the set of the probability measures on $(\cX, \cA)$, with the $\sigma$-algebra generated by the maps $Q' \mapsto Q'(A)$ for $A \in \cA$.

\begin{definition}[Numeraire against a prior]\label{universal-prior-numeraire}
\lean{ProbabilityTheory.numeraire}
Let $\nu$ be a probability measure on $\cM$, which we call the \emph{prior}. For $n \ge 1$, let
\[
  \bar Q_n = \int Q'^{\otimes n} \, \nu(\dd Q')
\]
be the mixture of the i.i.d.\ alternatives.
Let $E^\nu_n$ be the numeraire of $\cP^{\otimes n}$ against $\bar Q_n$ (\cref{defs-numeraire}).
We call it the \emph{numeraire against the prior}.
\end{definition}

The numeraire $E^\nu_n$ is the e-variable of $n$ observations that is log-optimal on average over the prior.
For $\nu = \delta_Q$, it is the numeraire $E^\star_n$ of \cref{rate-as-numeraire}.
For a null with one law $P$, it is the mixture likelihood ratio $\dd \bar Q_n / \dd P^{\otimes n}$ if $\bar Q_n \ll P^{\otimes n}$.
\citet[Section~6.5, paragraph ``Composite alternatives'']{ramdas2025hypothesis} call e-variables $E_n$ of $\cP^{\otimes n}$ \emph{asymptotically log-optimal} at $Q$ if
\[
  \frac1n \E_{Q^{\otimes n}}[\log E_n] \longrightarrow \KL(Q, \mu^\star),
\]
where $\mu^\star$ is the reverse information projection of $Q$ on $\cP$, for one observation.
They describe the constant $\KL(Q, \mu^\star)$ as the growth rate of an oracle that knows $Q$.
They conjecture that the numeraires against a prior are asymptotically log-optimal ``under weak assumptions''.
By the duality stated after \cref{defs-numeraire}, $\KL(Q, \mu^\star) = a_1(Q)$, which is the max--min value of one observation.
However, the oracle grows at the bipolar rate $d_\star(Q) = \lim_n a_n(Q)/n$ (\cref{rate-superadditive}), which can be larger.
We show that with $d_\star(Q)$ in place of $a_1(Q)$, the conjecture holds on the Kullback--Leibler support of the prior (\cref{universal-mixture,universal-mixture-mean}).
With $a_1(Q)$, it fails (\cref{universal-target}).

Let $E^\star_n$ be the numeraire of $\cP^{\otimes n}$ against $Q^{\otimes n}$, so that $a_n(Q) = \E_{Q^{\otimes n}}[\log E^\star_n]$.

\begin{theorem}[The regret of the numeraire against a prior]\label{universal-regret}
\lean{ProbabilityTheory.maxLogGrowth_le_eintegral_log_numeraire_bind_add}
Let $Q$ be a probability measure such that $a_n(Q) < \infty$, and suppose that $Q' \mapsto \KL(Q, Q')$ is measurable.
For any measurable set $B$ of alternatives such that $\nu(B) > 0$, writing $\nu_B = \nu(\, \cdot \mid B)$,
\[
  a_n(Q) - \E_{Q^{\otimes n}}[\log E^\nu_n] \le \log \frac{1}{\nu(B)} + n \int \KL(Q, Q') \, \nu_B(\dd Q').
\]
In particular, if $\nu$ has an atom at $Q$, the regret is at most $\log(1/\nu\{Q\})$ for all $n$.
\end{theorem}

\begin{theorem}[The numeraires against a prior grow at the rate on its Kullback--Leibler support]\label{universal-mixture}
\lean{ProbabilityTheory.ae_tendsto_log_numeraire_bind_div_bipolarRate, ProbabilityTheory.ae_eventually_log_le_log_numeraire_bind_add}
Let $Q$ be a probability measure such that $\nu\{Q' : \KL(Q, Q') \le \varepsilon\} > 0$ for all
$\varepsilon > 0$, where $\nu$ of a set that is not measurable means its outer measure. Then
$Q^{\otimes \N}$-almost surely,
\[
  \frac1n \log E^\nu_n(X_1, \dots, X_n) \longrightarrow d_\star(Q, \cP),
\]
including when $d_\star(Q, \cP) = \infty$.
More precisely, for any sequence of e-variables $G_n$ of $\cP^{\otimes n}$ and any $\varepsilon > 0$, almost surely, $\log G_n \le \log E^\nu_n + n \varepsilon$ for all $n$ large enough.
Nothing is assumed on the measurable space $(\cX, \cA)$.
\end{theorem}

The hypothesis on the prior is the Kullback--Leibler support condition that appears in the posterior consistency theorems of \citet{schwartz1965bayes} and \citet{barron1988exponential}.

\begin{corollary}[Growth in expectation]\label{universal-mixture-mean}
\lean{ProbabilityTheory.tendsto_eintegral_log_numeraire_bind_div_bipolarRate}
In the setting of \cref{universal-regret}, suppose that $\nu\{Q' : \KL(Q, Q') \le \varepsilon\} > 0$ for all
$\varepsilon > 0$ and that $d_\star(Q, \cP) < \infty$. Then $\frac1n \E_{Q^{\otimes n}}[\log E^\nu_n] \to d_\star(Q, \cP)$.
\end{corollary}

The e-variables $E^\nu_n$, one for each $n$, need not form an e-process.
For example, for $\nu = \delta_Q$ they are the numeraires $E^\star_n$, which do not form an e-process for two coins.
The time-mixture $M_n = \sum_{j \le n} E^\nu_j(X_1, \dots, X_j) / (j (j + 1))$ of \citet[Section~7.9]{ramdas2025hypothesis} is an e-process: it is nondecreasing and $\E_P[\sup_n M_n] \le 1$ for $P \in \cP$.
It also satisfies $\log M_n \ge \log E^\nu_n - \log(n (n + 1))$.
By \cref{universal-mixture,rate-as-upper}, $M$ attains the rate on the Kullback--Leibler support of $\nu$.
For a countable class and $\nu = \sum_j 2^{-j} \delta_{Q_j}$, all the $Q_j$ are atoms of the prior, and $M$ attains the rate on the class on any measurable space, countably generated or not.

With the constant $a_1(Q)$ of \citet{ramdas2025hypothesis}, the conjecture already fails on two points, where $a_1(Q) = 0$ and the numeraires against the prior grow at a positive rate (\cref{universal-target}).
We cannot weaken the support condition to the topological one, since there is a prior that charges every weak neighborhood of $Q$ and for which the numeraires miss the rate (\cref{universal-support}).

\section{Bandit identification}\label{sec:design}

In \cref{sec:one-stream}, we proved that the bipolar rate $d_\star$ bounds all the e-processes of one stream of observations, at any stopping time with finite mean.
We now consider a setting in which the statistician has a choice: at each time, an algorithm decides which of $K$ arms to observe, as a function of what it has observed so far.
The lower bounds of bandit theory are written with the entropy constant $v(\mu, \Lambda)$ and the characteristic time $T^\star(\mu)$ of \cref{design-correct}.
Both are built from the following quantity: for each allocation $w$ of the observations, the smallest over the alternatives $\lambda$ of the growth $\sum_a w_a \KL(\mu_a, \lambda_a)$ of the best e-variable for $\lambda$ alone.
This is the min--max side of the game between e-variables and alternatives.
The true constant is $D^\star$ of \cref{design-value}, which is the best growth per observation of an e-variable for all the alternatives at once, on designs that sample the arms in fixed blocks.
It is the max--min side of the game, and each block contributes the bipolar rate $d_\star$ of \cref{sec:one-stream}.
In this section, we prove a Wald inequality at $D^\star$ for all adaptive sampling rules (\cref{design-wald}), and we give algorithms that attain it for testing and for identification (\cref{design-testing,design-learning,design-learning-dominated}).
The algorithms are however only of theoretical interest and do not offer practical implementations.
We describe the classes of instances that one algorithm can serve (\cref{design-experts-iff}).
We prove the equality $D^\star = 1/T^\star(\mu)$ on finite alphabets, for the best arm in exponential families and among all the laws on $[0, 1]$ (\cref{design-countable,design-expfam,design-weak}), and we exhibit two models in which $D^\star < 1/T^\star(\mu)$ (\cref{design-vacuous,design-two-arms}).
We use the setting and the notation of \cref{sec:setting-design}.

\subsection{Designs in blocks}

A \emph{design} is a vector $n \in \N^K$: under that design, arm $a$ is sampled $n_a$ times, whatever is observed.
We define the value of a design as the analogue of the value $a_n$ of \cref{rate-an}, in which the table of size $n$ takes the place of $n$ observations.

\begin{definition}[The value of a design, $D^\star$ and $\bar D$]\label{design-value}
\lean{ProbabilityTheory.designValue, ProbabilityTheory.designRate, ProbabilityTheory.designGrowth}
Let $\mu$ be an instance and $\Lambda$ a nonempty set of instances.
For $n \in \N^K$, let
\[
\begin{aligned}
  a(n) = \sup\bigl\{\E_\mu[\log X] :{}& X \text{ is } \cT_n\text{-measurable with values in } [0, \infty], \\
  & \E_\lambda[X] \le 1 \text{ for every } \lambda \in \Lambda\bigr\}.
\end{aligned}
\]
We then define
\[
  D^\star = \sup_{n \ne 0} \frac{a(n)}{\lvert n \rvert} \in [0, \infty], \qquad
  \bar D(x) = \inf_{\varepsilon > 0}\ \liminf_{m \to \infty}\
  \frac{a\bigl(\lceil m\,(x + \varepsilon\,\ind_{\supp x}) \rceil\bigr)}{m}
  \quad \text{for } x \in [0, \infty)^K,
\]
where $\ind_{\supp x}$ is the indicator of the coordinates at which $x$ is positive, and the ceiling is taken coordinate by coordinate.
In particular, an arm with $x_a = 0$ gets no sample.
\end{definition}

The value $a(n)$ is the best expected logarithm of an e-variable on the table of size $n$.
It depends on $\mu$ and $\Lambda$, but we omit them from the notation.
The letter $a$ also denotes an arm, and we always write the value with its argument.
The constant $D^\star$ is the best growth per observation over all designs, and $\bar D(x)$ is the growth per unit of $m$ of the designs that sample arm $a$ about $m x_a$ times.
Both are max--min values: the e-variable is chosen before the alternative, and it must work against all $\lambda \in \Lambda$ at once.

\begin{proposition}[Designs in blocks, and the link with one stream]\label{design-blocks}
\lean{ProbabilityTheory.designValue_zero, ProbabilityTheory.designValue_mono, ProbabilityTheory.designValue_anti, ProbabilityTheory.maxLogGrowth_designLaw, ProbabilityTheory.designRate_eq_iSup_bipolarRate, ProbabilityTheory.designRate_unique, ProbabilityTheory.designGrowth_le_designRate_mul}
Fix an instance $\mu$ and a nonempty set $\Lambda$ of instances.
\begin{enumerate}
  \item $a(0) = 0$, the function $a$ is nondecreasing for the coordinatewise order of $\N^K$, and $a(n)$ decreases when $\Lambda$ grows.
  \item For $r \in \N^K \setminus \{0\}$, let $\mu^{(r)} = \bigotimes_a \mu_a^{\otimes r_a}$ be the law of a block of $r_a$ observations of each arm, and let $\Lambda^{(r)} = \{\lambda^{(r)} : \lambda \in \Lambda\}$.
  Then for all $m \ge 1$, $a(m r) = a_m(\mu^{(r)}, \Lambda^{(r)})$, which is the value of $m$ blocks (\cref{rate-an}).
  As a consequence,
  \[
    \lim_{m \to \infty} \frac{a(m r)}{m} = \sup_{m \ge 1} \frac{a(m r)}{m} = d_\star\bigl(\mu^{(r)}, \Lambda^{(r)}\bigr),
    \qquad D^\star = \sup_{r \ne 0} \frac{d_\star\bigl(\mu^{(r)}, \Lambda^{(r)}\bigr)}{\lvert r \rvert}.
  \]
  In the case of a single arm, $D^\star = d_\star(\mu_1, \{\lambda_1 : \lambda \in \Lambda\})$.
  \item For all $x \in [0, \infty)^K$, $\bar D(x) \le D^\star \sum_a x_a$, with the convention $\infty \cdot 0 = 0$.
\end{enumerate}
\end{proposition}

In other words, $D^\star$ is the best one-stream rate over the designs in blocks, counted per observation.
By \cref{rate-chain}, $d_\star(\mu^{(r)}, \Lambda^{(r)})$ is at most the smallest relative entropy from $\mu^{(r)}$ to $\Lambda^{(r)}$, and \cref{rate-and-entropy-gap} shows that it can be smaller.

\subsection{Lower bounds}

\begin{theorem}[Wald inequality with a design]\label{design-wald}
\lean{Bandits.ArrayModel.eintegral_log_le_designRate_mul_lintegral, Learning.IsAlgEnvSeq.eintegral_log_le_designRate_mul_lintegral, Bandits.ArrayModel.eintegral_log_le_designGrowth, Learning.IsAlgEnvSeq.eintegral_log_le_designGrowth}
Let $\Lambda$ be a nonempty set of instances and $\mu$ an instance.
Consider an algorithm with a stopping time $\tau$ such that $\E_\mu[\tau] < \infty$, and let $Y$ be an e-variable at $\tau$ for $\Lambda$.
Then
\[
  \E_\mu[\log Y] \le \bar D\bigl(\E_\mu[N(\tau)]\bigr) \le D^\star\,\E_\mu[\tau],
\]
where $\E_\mu[\log Y] = -\infty$ if the negative part of $\log Y$ is not integrable, and with the convention $0 \cdot \infty = 0$.
\end{theorem}

The first bound is the growth of the designs that are proportional to the expected numbers of pulls.
That is, an adaptive rule does not beat the designs that sample each arm as often as the rule does in expectation.
The second bound forgets the proportions.
That theorem contains the two inequalities on which the two halves of this paper rest.
With a single arm, it is the Wald inequality at the rate (\cref{rate-wald}).
If we bound $a(n)$ by relative entropies, we obtain the transportation lemma of bandit theory (\cref{design-entropy,design-transportation}), from which the classical lower bounds for identification and regret follow.
The theorem is the bridge between the one-stream results of \cref{sec:one-stream,sec:value,sec:universal} and the results with several arms of this section.
The idea of the proof is to run the algorithm several times on one table.

\begin{proof}[Proof idea]
We first stop the algorithm at $\tau \wedge T$, so that it reads at most $T$ entries of each row, and we replace $Y$ by the bounded e-variable $V = \min\{(1 - \eta)\,Y\,\ind\{\tau \le T\} + \eta, e^c\}$.
We run that algorithm $m$ times in a row on one table, each run reading the entries that the earlier runs have not read.
Since the entries are independent and the law of an entry depends only on its row, the product of the values of $V$ in the $m$ runs has expectation at most one under all instances of $\Lambda$.
Under $\Prob_\mu$, the runs are independent copies of $(N(\tau \wedge T), V)$.
We keep that product when the $m$ runs fit in the table of size $\lceil m(x + \varepsilon\,\ind_{\supp x}) \rceil$, where $x = \E_\mu[N(\tau \wedge T)]$, and we average it over the seeds of the algorithm.
This gives one of the functions in the definition of $a(n)$.
By Chebyshev's inequality, the runs fit in that table with probability at least $1 - K T^2/(m \varepsilon^2)$, hence the expected logarithm of that function is $m\,\E_\mu[\log V]$ up to a constant.
We divide by $m$ and let $m \to \infty$, and we obtain $\E_\mu[\log V] \le \bar D(x) \le \bar D(\E_\mu[N(\tau)])$.
We then let $T \to \infty$, $\eta \to 0$ and $c \to \infty$.
The second inequality is item 3 of \cref{design-blocks}.
We give a complete proof in \cref{app:proofs}.
\end{proof}

Compared with the proof of \cref{rate-wald}, a restart happens at a vector of numbers of pulls, and the strong Markov property is replaced by the fact that the entries read form a rectangle, whose complement is a shifted copy of the table.
This is the only place where the presence of several arms plays a role.

\begin{remark}[Stopping times of infinite mean]\label{design-infinite-mean}
\lean{Bandits.ArrayModel.eintegral_log_le_designRate_mul_lintegral}
If $\tau < \infty$ $\mu$-almost surely and $\E_\mu[\tau] = \infty$, then the inequality $\E_\mu[\log Y] \le D^\star\,\E_\mu[\tau]$ still holds, with $0 \cdot \infty = 0$.
Indeed, for $\eta \in (0, 1)$ and $T \ge 1$, the variable $Y_T = (1 - \eta)\,Y\,\ind\{\tau \le T\} + \eta$ is an e-variable at the bounded stopping time $\tau \wedge T$.
Hence $\E_\mu[\log Y_T] \le D^\star\,\E_\mu[\tau \wedge T]$ by \cref{design-wald}.
As $T \to \infty$, $Y_T$ tends to $(1 - \eta) Y + \eta$ almost surely.
Since $\log Y_T \ge \log \eta$, we can apply Fatou's lemma, and we obtain $\E_\mu[\log((1 - \eta) Y + \eta)] \le D^\star\,\E_\mu[\tau]$.
We then let $\eta \to 0$.
The bound with $\bar D$, which is defined only on $[0, \infty)^K$, has no counterpart.
\end{remark}

\begin{counterexample}[Nothing holds for an algorithm that may never stop]\label{design-never-stops}
\lean{BanditRate.designRate_mul_lt_eintegral_log_of_stopSet_empty}
Consider a single arm and $\Lambda = \{\mu\}$, so that $D^\star = d_\star(\mu_1, \{\mu_1\}) = 0$.
Let $\tau = \infty$ and $Y = \infty$.
Then $\E_\mu[Y\,\ind\{\tau < \infty\}] = 0$, hence $Y$ is an e-variable at $\tau$ for $\Lambda$.
However, $\E_\mu[\log Y] = \infty$, while $D^\star\,\E_\mu[\tau] = 0$.
The reason is that an e-variable at $\tau$ is not constrained on $\{\tau = \infty\}$.
\end{counterexample}

We now derive from \cref{design-wald} the transportation lemma of bandit theory \citep{kaufmann2016complexity}.
To obtain it, we bound $\bar D$ and $D^\star$ by relative entropies.

\begin{corollary}[The bound with relative entropies]\label{design-entropy}
\lean{ProbabilityTheory.designGrowth_le_weightedKLInf, ProbabilityTheory.designRate_le_iSup_weightedKLInf, Bandits.ArrayModel.eintegral_log_le_iInf_sum_mul_klDiv, Learning.IsAlgEnvSeq.eintegral_log_le_iInf_sum_mul_klDiv}
Let $\mu$ be an instance, let $\Lambda$ be a nonempty set of instances and let $x \in [0, \infty)^K$.
Then, with $0 \cdot \infty = 0$,
\[
  \bar D(x) \le \inf_{\lambda \in \Lambda} \sum_a x_a\,\KL(\mu_a, \lambda_a), \qquad D^\star \le v(\mu, \Lambda),
\]
where $v(\mu, \Lambda) = \sup_{w \in \Delta_K} \inf_{\lambda \in \Lambda} \sum_a w_a\,\KL(\mu_a, \lambda_a)$ is the entropy constant (\cref{design-correct}).
As a consequence, $\E_\mu[\log Y] \le \inf_{\lambda \in \Lambda} \sum_a \E_\mu[N_a(\tau)]\,\KL(\mu_a, \lambda_a)$ for any algorithm, any stopping time $\tau$ with $\E_\mu[\tau] < \infty$ and any e-variable $Y$ at $\tau$ for $\Lambda$.
\end{corollary}

The last inequality is the transportation lemma of bandit theory, combined with the inequality of Donsker and Varadhan ($\E_\mu[\log X] \le \KL(\mu, \lambda)$ when $\E_\lambda[X] \le 1$) and written for e-variables.
In the literature, that lemma is stated for events.

\begin{theorem}[The transportation lemma; \citealt{kaufmann2016complexity}, Lemma~1]\label{design-transportation}
\lean{LMLExplore.Identification.klBer_measureReal_histOutputMeasure_le}
Suppose that $\cX$ is countably generated, and let $\mu$ and $\lambda$ be instances such that $\mu_a$ and $\lambda_a$ are mutually absolutely continuous for all arms $a$.
Consider an algorithm that does not use its seed, let $\cF_t$ be the $\sigma$-algebra generated by $A_1, Z_1, \dots, A_t, Z_t$, and let $\tau$ be an almost surely finite stopping time with respect to $(\cF_t)$.
Then
\[
  \sum_a \E_\mu[N_a(\tau)]\,\KL(\mu_a, \lambda_a) \ge \sup_{\cE \in \cF_\tau}
  \kl\bigl(\Prob_\mu(\cE), \Prob_\lambda(\cE)\bigr).
\]
\end{theorem}

\Cref{design-entropy} implies this lemma for stopping times of finite mean, without absolute continuity and for randomized algorithms.
Indeed, for $\cE \in \cH_\tau$ with $p = \Prob_\mu(\cE)$ and $q = \Prob_\lambda(\cE)$, the variable equal to $p/q$ on $\cE$ and to $(1 - p)/(1 - q)$ elsewhere is an e-variable at $\tau$ for $\{\lambda\}$.
Its expected logarithm under $\mu$ is $\kl(p, q)$, with the conventions of \cref{sec:setting-evariables}.
The lemma also covers stopping times of infinite mean with a finite left-hand side, a situation that occurs when arms with $\KL(\mu_a, \lambda_a) = 0$ are pulled infinitely often in expectation.
That case is not covered by \cref{design-wald}.
The two bounds on $\bar D(x)$ are not comparable.
The bound $D^\star \sum_a x_a$ is larger when $x$ has poor proportions (\cref{design-countable}), and the entropy bound is larger when the rate of a block is below the relative entropy (\cref{design-vacuous}).

\begin{corollary}[The number of observations of a $\delta$-correct algorithm]\label{design-identification}
\lean{LMLExplore.Identification.IdentTask.IsDeltaCorrectOnStop.klBer_div_designRate_le_expectedStoppingTime, LMLExplore.Identification.IdentTask.designRate_le_inv_charTime, LMLExplore.Identification.IdentTask.IsDeltaCorrectOnStop.klBer_le_designGrowth}
Let $0 < \delta \le 1/2$, let $\mu \in \cM$ be such that $\Alt(\mu)$ is nonempty, and let $D^\star$ and $\bar D$ be computed for $\mu$ and $\Lambda = \Alt(\mu)$.
For any $\delta$-correct algorithm with $\Prob_\mu(\tau < \infty) = 1$,
\[
  \E_\mu[\tau] \ge \frac{\kl(\delta, 1 - \delta)}{D^\star}, \qquad \text{and, when } \E_\mu[\tau] < \infty,
  \quad \kl(\delta, 1 - \delta) \le \bar D\bigl(\E_\mu[N(\tau)]\bigr).
\]
Moreover, $D^\star \le 1/T^\star(\mu)$, hence the first bound is at least $T^\star(\mu)\,\kl(\delta, 1 - \delta)$.
\end{corollary}

The second inequality is a constraint on the expected number of pulls of each arm, and not only on their sum.
The corollary fails for $\delta > 1/2$.
Indeed, in a model in which exactly two answers occur, consider the algorithm that stops at $\tau = 0$ and recommends an answer drawn from a fair coin carried by the seed.
It is $\delta$-correct for all $\delta \ge 1/2$, while $\kl(\delta, 1 - \delta)/D^\star > 0 = \E_\mu[\tau]$ when $\delta > 1/2$ and $D^\star < \infty$.
The classical lower bound is the entropy form of the first inequality.

For best-arm identification in a one-parameter exponential family, the classical lower bound of \citet[Theorem~1]{garivier2016optimal} states that a $\delta$-PAC strategy satisfies $\E_\mu[\tau_\delta] \ge T^\star(\mu)\,\kl(\delta, 1 - \delta)$ at all instances with a unique best arm.

Its proof consists in applying \cref{design-transportation} to the event that the recommendation is $i^\star(\mu)$, then replacing the proportions of pulls by the best ones.
For $\delta \le 1/2$, the bound of \cref{design-identification} implies this one, since $D^\star \le 1/T^\star(\mu)$.
Our bound also holds in any model, and for algorithms that need not stop at instances other than $\mu$.
The two bounds are equal on finite alphabets (\cref{design-countable}).
They differ in \cref{design-vacuous}, where $T^\star(\mu) = 0$, and in \cref{design-two-arms}, where both are informative.
If some $\delta$-correct algorithms satisfy $\limsup_{\delta \to 0} \E_\mu[\tau_\delta]/\log(1/\delta) \le c$, then the first bound of \cref{design-identification} gives $D^\star \ge 1/c$, since $\kl(\delta, 1 - \delta) \sim \log(1/\delta)$ as $\delta \to 0$.
As a consequence, at an instance where $D^\star < 1/T^\star(\mu)$, no algorithm attains the entropy bound.

\subsection{Testing and identification at the rate}

We now show that these lower bounds are attained to first order, first for testing and then for identification.

\begin{theorem}[The smallest expected number of observations of a test]\label{design-testing}
\lean{ProbabilityTheory.tendsto_iInf_expectedStoppingTime_div_log, Learning.IdentAlg.IsLevelTest.toENNReal_log_inv_div_designRate_le_expectedStoppingTime, Bandits.ArrayModel.eintegral_log_le_designRate_mul_lintegral}
Fix an instance $\mu$ and a nonempty set $\Lambda$ of instances such that $0 < D^\star < \infty$.
An algorithm with a stopping time $\tau$ is called a \emph{test of level $\delta$} of $\Lambda$ if $\Prob_\lambda(\tau < \infty) \le \delta$ for all $\lambda \in \Lambda$.
Then, as $\delta \to 0$,
\[
  \inf\bigl\{\E_\mu[\tau] : \text{tests of level } \delta \text{ of } \Lambda\bigr\}
  = (1 + o(1))\,\frac{\log(1/\delta)}{D^\star}.
\]
\end{theorem}

The tests of the upper bound sample the arms in blocks of a fixed shape $r$, such that $d_\star(\mu^{(r)}, \Lambda^{(r)})/\lvert r \rvert$ is close to $D^\star$ (\cref{design-blocks}).
The blocks are i.i.d.\ under each instance, and on the sequence of blocks, we use the tests of \cref{rate-tests} for the i.i.d.\ null of $\Lambda^{(r)}$.
These are the products of a single e-variable on $n$ consecutive blocks, stopped when they reach $1/\delta$.
They use about $\lvert r \rvert \log(1/\delta)/d_\star(\mu^{(r)}, \Lambda^{(r)})$ observations in expectation, which is close to $\log(1/\delta)/D^\star$.
Both $r$ and the e-variable depend on $\mu$.
The lower bound does not use the hypothesis on $D^\star$.
In particular, if $D^\star = 0$, then any test of level $\delta < 1$ has $\E_\mu[\tau] = \infty$.

An identification algorithm does not know the instance, while the design that attains $D^\star$ depends on it.
The algorithm that we describe below never estimates the instance.
Instead, it estimates the values of countably many bounded e-variables on blocks, and those estimates concentrate at a speed that depends only on the range of the e-variables.
In the rest of this subsection, $\cX$ is an arbitrary measurable space, and the model has a countable set $\cI$ of answers, at least two of which occur, so that all the sets $\Alt_j$ are nonempty.
A \emph{block} of shape $S \in \N^K \setminus \{0\}$ consists of $S_a$ observations of each arm $a$.
Under $\Prob_\lambda$, fresh entries of the table form a block of law $\lambda^{(S)} = \bigotimes_a \lambda_a^{\otimes S_a}$.

An \emph{expert} is a triple $(j, S, F)$, where $j \in \cI$, $S \in \N^K \setminus \{0\}$, and $F$ is a function on the blocks of shape $S$ that is an e-variable of $\Alt_j^{(S)} = \{\lambda^{(S)} : \lambda \in \Alt_j\}$ with bounded logarithm.
The \emph{value} of that expert at an instance $\mu$ is $\E_{\mu^{(S)}}[\log F] / \lvert S \rvert$.
Let $\mu \in \cM$.
The value of an expert with $j = i^\star(\mu)$ is at most $a(S)/\lvert S \rvert \le D^\star$, both computed for $\mu$ and $\Alt(\mu)$, since $F$ is one of the functions in the definition of $a(S)$.
On the other hand, an expert with $j \ne i^\star(\mu)$ has value at most $0$ by Jensen's inequality, since $\mu \in \Alt_j$.
We denote by $v_e(\mu)$ the values of a sequence of experts $(j_e, S_e, F_e)_{e \ge 1}$.
We say that the sequence \emph{determines $D^\star$ at} $\mu \in \cM$ if the supremum of the values of its experts with $j_e = i^\star(\mu)$ is $D^\star$.

\begin{theorem}[An algorithm that attains $D^\star$ wherever its experts determine it]\label{design-learning}
\lean{LMLExplore.Identification.designLearning, LMLExplore.Identification.IdentTask.isDeltaCorrectOnStop_designLearning, LMLExplore.Identification.IdentTask.stopsAS_designLearning, LMLExplore.Identification.IdentTask.ae_eventually_stoppingTime_designLearning_le, LMLExplore.Identification.IdentTask.tendsto_expectedStoppingTime_designLearning_div_log}
For any sequence of experts, there exist an algorithm and, for all $\delta \in (0, 1)$, a stopping time $\tau_\delta$ of it with a recommendation $\hat\jmath_\delta$ (the sampling rule does not depend on $\delta$), such that:
\begin{enumerate}
  \item for all $\delta \in (0, 1)$, $(\tau_\delta, \hat\jmath_\delta)$ is $\delta$-correct on $\cM$;
  \item for all $\mu \in \cM$ with $D^\star > 0$ at which the sequence determines $D^\star$:
  $\tau_\delta < \infty$ $\mu$-almost surely,
  $\limsup_{\delta \to 0} \tau_\delta/\log(1/\delta) \le 1/D^\star$ $\mu$-almost surely, and
  \[
    \lim_{\delta \to 0} \frac{\E_\mu[\tau_\delta]}{\log(1/\delta)} = \frac{1}{D^\star}, \qquad
    \text{with } 1/\infty = 0.
  \]
\end{enumerate}
\end{theorem}

\begin{proof}[Proof idea]
The algorithm keeps one product $W^j$ for each answer $j$, and it stops the first time some $W^j$ reaches $1/(\delta w_j)$, for weights $w_j > 0$ with $\sum_j w_j \le 1$.
It then recommends $j$.
It proceeds in rounds, which occupy windows of time fixed in advance.
In round $t$, each expert $e$ such that $e + \lvert S_e \rvert + c_e \le \log_2 t$, where $c_e$ is an integer bound on $\lvert \log F_e \rvert$, reads $t^2$ fresh blocks of its shape, and we estimate its value from these blocks only.
The expert with the best estimate then reads about $2^t$ observations, which multiply the product of its answer.
Each block reads fresh entries, hence for $\lambda \in \Alt_j$ the product $W^j$ is a nonnegative supermartingale under $\Prob_\lambda$, and Ville's inequality gives the $\delta$-correctness.
At an instance at which the experts determine $D^\star$, Hoeffding's inequality shows that the selected expert of round $t$ has the correct answer and a value close to $D^\star$, except with a probability that decreases faster than any exponential in $t$.
When all the rounds from half the current round on have that property, the logarithm of the product of the correct answer after $n$ observations is at least $D n$, for a rate $D$ close to $D^\star$.
This gives the growth almost surely and in expectation.
The lower bound follows from \cref{design-identification}.
We give a complete proof in \cref{app:proofs}.
\end{proof}

The algorithm pays in two ways for not knowing the instance.
First, it explores.
Since the exploitation of round $t$ has $2^t$ observations, the algorithm stops in a round $t$ of order $\log\log(1/\delta)$.
Up to that round, the exploration uses a number of observations that is polynomial in $t$, which is negligible compared to $\log(1/\delta)$.
Second, a round with wrong estimates can waste its exploitation, or even decrease the product of the correct answer.
In the proof, we charge such a round $t$ to all the times of the rounds $t$ to $2t + 1$, which are of the order of $4^t$ up to a factor polynomial in $t$.
Hence the probability of wrong estimates at precision $\eta$ must be small compared to $4^{-t}$.
This holds only after a number of rounds of order $\eta^{-2} \log^2(1/\eta)$, and those first rounds contain a number of observations that is exponential in that number.
For $D^\star < \infty$, we obtain in the proof that $\E_\mu[\tau_\delta] \le \log(1/\delta)/(D^\star - 8\eta) + C(\eta)$ for small $\eta > 0$, where $C(\eta)$ depends on $\mu$, on the experts and on $\eta$.
The bound therefore converges very slowly, and the second-order term is open (\cref{rate-second-order}).

That theorem makes no assumption on $\cX$, nor on the model beyond its countably many answers.
The only object that matters is the sequence of experts.
Any set of instances that is separable in total variation provides such a sequence, by the argument that \citet[Proposition~3.25(a)]{ramdas2026complete} gave for one stream.
On a countably generated space, a dominating measure on each arm also provides one.

\begin{lemma}[Experts for a separable set of instances]\label{design-experts-separable}
\lean{LMLExplore.Identification.IdentTask.exists_isExpert_determinesDesignRate_of_forall_exists_etvDist_lt}
Let $\cM' \subseteq \cM$ be separable for the distance $\max_a \mathrm{TV}(\mu_a, \lambda_a)$ between instances, where $\mathrm{TV}(\mu_a, \lambda_a) = \sup_A \lvert \mu_a(A) - \lambda_a(A) \rvert$.
Then there exists a sequence of experts that determines $D^\star$ at all $\mu \in \cM'$.
\end{lemma}

\begin{corollary}[Experts for the dominated instances]\label{design-experts}
\lean{LMLExplore.Identification.IdentTask.exists_isExpert_determinesDesignRate_of_absolutelyContinuous}
Suppose that $\cX$ is countably generated, and let $\nu_a$ be a $\sigma$-finite measure on $\cX$ for each arm $a$.
Then there exists a sequence of experts that determines $D^\star$ at all $\mu \in \cM$ such that $\mu_a \ll \nu_a$ for all arms $a$.
\end{corollary}

\begin{corollary}[An algorithm that attains $D^\star$ at every dominated instance]\label{design-learning-dominated}
\lean{LMLExplore.Identification.IdentTask.exists_isExpert_determinesDesignRate_of_absolutelyContinuous, LMLExplore.Identification.designLearning, LMLExplore.Identification.IdentTask.isDeltaCorrectOnStop_designLearning, LMLExplore.Identification.IdentTask.stopsAS_designLearning, LMLExplore.Identification.IdentTask.ae_eventually_stoppingTime_designLearning_le, LMLExplore.Identification.IdentTask.tendsto_expectedStoppingTime_designLearning_div_log}
Suppose that $\cX$ is countably generated, and let $\nu_a$ be a $\sigma$-finite measure on $\cX$ for each arm $a$.
Then there exist an algorithm and stopping times $\tau_\delta$ with recommendations, as in \cref{design-learning}, that are $\delta$-correct on $\cM$ for all $\delta \in (0, 1)$ and that have the properties of item 2 of \cref{design-learning} at all $\mu \in \cM$ such that $D^\star > 0$ and $\mu_a \ll \nu_a$ for all arms $a$.
\end{corollary}

If we use instead the experts of \cref{design-experts-separable}, we obtain the same conclusion on any measurable spaces, at all instances with $D^\star > 0$ of a set of instances that is separable in total variation.
Since we do not give an explicit construction of the experts, the algorithm is not explicit either, and only serves to show that the lower bound is attained.

The limit also holds when $D^\star = 0$, with $1/0 = \infty$.
Indeed, for $\delta < 1/2$, any $\delta$-correct algorithm then has $\E_\mu[\tau] = \infty$.
This follows from \cref{design-identification} if the algorithm stops almost surely under $\mu$, and it is trivial otherwise.
As a consequence, $D^\star$ is the complexity of identification at any dominated instance.
We do not use any regularity of the model, of $D^\star$ or of the best designs.
With the counting measures, all instances on countable alphabets are dominated.
We come back to the instances that are not dominated in \cref{sec:design-settings}.

\subsection{The constant in several settings}\label{sec:design-settings}

\paragraph{Countable alphabets.}
On countable alphabets, the constant has a closed form, which involves the divergence $\KL(\mu_a, \lambda_a)$ to a measure of mass at most one (\cref{defs-divergence}).

\begin{proposition}[Countable alphabets]\label{design-countable}
\lean{ProbabilityTheory.designRate_eq_iSup_iInf_sum_mul_klIntegral_of_countable, BanditRate.exists_isMinOn_sum_mul_klIntegral_instancePointwiseClosure, ProbabilityTheory.designRate_eq_iSup_weightedKLInf_of_finite, LMLExplore.Identification.IdentTask.designRate_eq_inv_charTime_of_finite, ProbabilityTheory.designGrowth_eq_weightedKLInf_of_finite}
Suppose that $\cX$ is countable, with the $\sigma$-algebra of all its subsets.
Let $\mu$ be an instance and let $\Lambda$ be a nonempty set of instances.
Let $\Lambda^v$ be the closure of $\Lambda$ in $([0, 1]^{\cX})^K$ for the pointwise convergence of the tuples $(\lambda_a)_a$.
Its members are tuples of measures of mass at most one.
Then, with $0 \cdot \infty = 0$,
\[
  D^\star = \sup_{w \in \Delta_K}\ \min_{\lambda \in \Lambda^v}\ \sum_a w_a\,\KL(\mu_a, \lambda_a).
\]
If $\cX$ is finite, then $D^\star = v(\mu, \Lambda)$, which is $1/T^\star(\mu)$ for $\Lambda = \Alt(\mu)$, and
\[
  \bar D(x) = \inf_{\lambda \in \Lambda} \sum_a x_a\,\KL(\mu_a, \lambda_a) \qquad \text{for all } x \in [0, \infty)^K.
\]
\end{proposition}

As a consequence, on countable alphabets, the bound of \cref{design-identification} is the formula of \citet{garivier2016optimal} for the closed set of alternatives, in which the limits that have lost mass count as alternatives.
If no mass can escape along $\Lambda$ (for example under a tightness condition), then $D^\star$ is the entropy constant of the closed set.
On a finite alphabet, no mass can escape and the relative entropies are continuous, with values in $[0, \infty]$, hence the formula gives $D^\star = v(\mu, \Lambda)$.
In that case, nothing is gained: \cref{design-wald} becomes the inequality of \cref{design-entropy}, and \cref{design-identification} is the bound of \citet{garivier2016optimal} for general instances.
Beyond finite alphabets, we have $D^\star = v(\mu, \Lambda)$ as soon as $d_\star(\mu^{(r)}, \Lambda^{(r)}) = \inf_\lambda \sum_a r_a \KL(\mu_a, \lambda_a)$ for all shapes $r$.
This is the case under the lower semicontinuity of \cref{rate-and-entropy-semicontinuity} for each block problem.
For the best arm in exponential families, we prove the equality $D^\star = 1/T^\star(\mu)$ in \cref{design-expfam}.

\paragraph{Two examples with a smaller constant.}
We now give two models in which $D^\star$ is smaller than the entropy constant.

\begin{example}[A vacuous entropy bound]\label{design-vacuous}
\lean{ProbabilityTheory.klInf_cond_dirac_mixtures, LMLExplore.Identification.IdentTask.charTime_eq_zero_of_cond_dirac_mixtures, ProbabilityTheory.designRate_cond_dirac_mixtures, LMLExplore.Identification.IdentTask.IsDeltaCorrectOnStop.klBer_div_designRate_le_expectedStoppingTime, ProbabilityTheory.tendsto_iInf_expectedStoppingTime_div_log}
We consider one arm with observations in $\N$, and we take $Q\{x\} = 2^{-(x+1)}$ and $P_j = \tfrac12\,Q(\,\cdot \mid \N \setminus \{j\}) + \tfrac12\,\delta_{j+1}$ for $j \ge 1$, as in \cref{rate-and-entropy-gap}.
The model is $\cM = \{Q\} \cup \{P_j : j \ge 1\}$, and the question is whether the law is $Q$, so that $\Alt(Q) = \{P_j : j \ge 1\}$.
Since $P_j\{j\} = 0 < Q\{j\}$, we have $\KL(Q, P_j) = \infty$ for all $j$.
As a consequence, $1/T^\star(Q) = \infty$ and the entropy bound $T^\star(Q)\,\kl(\delta, 1 - \delta)$ is zero.
By \cref{design-blocks,rate-and-entropy-gap}, $D^\star = d_\star(Q, \{P_j\}) = \log 2$.
By \cref{design-identification}, any $\delta$-correct algorithm that stops almost surely under $Q$ satisfies $\E_Q[\tau] \ge \kl(\delta, 1 - \delta)/\log 2$.
Numerically, that lower bound is about $3.82$ for $\delta = 0.05$ and $6.50$ for $\delta = 0.01$.
By \cref{design-testing}, the smallest expected number of observations of a test of level $\delta$ of $\{P_j\}$ is $(1 + o(1))\log(1/\delta)/\log 2$.
Adding arms whose law is the same in all the instances does not change anything, since $a(n)$ then depends only on $n_1$.
\end{example}

In that example, a single arm carries all the information, and the bound already follows from \cref{rate-wald}.
In the next example, both arms are informative.

\begin{example}[Two informative arms]\label{design-two-arms}
\lean{ProbabilityTheory.closedNullTwoSources, ProbabilityTheory.not_absolutelyContinuous_cond_dirac_mixture, ProbabilityTheory.iSup_weightedKLInf_closedNullTwoSources_bernoulli, ProbabilityTheory.designValue_anti, ProbabilityTheory.designValue_le_mul_bipolarRate_of_forall_ne, ProbabilityTheory.designValue_le_sum_mul_klDiv, ProbabilityTheory.designRate_closedNullTwoSources_bernoulli, LMLExplore.Identification.IdentTask.IsDeltaCorrectOnStop.klBer_div_designRate_le_expectedStoppingTime, ProbabilityTheory.instancePointwiseClosure_closedNullTwoSources, ProbabilityTheory.bipolarRate_cond_dirac_mixtures_eq_klIntegral, ProbabilityTheory.designRate_eq_iSup_iInf_sum_mul_klIntegral_of_countable}
Let $\cX = \N$, let arm 1 be as in \cref{design-vacuous}, and let arm 2 have Bernoulli laws, which are carried by $\{0, 1\}$, with
\[
  \mu = (Q, \Ber(1/2)), \qquad \Lambda = \{(P_j, \Ber(1/2)) : j \ge 1\} \cup \{(Q, \Ber(1/5))\}.
\]
For a probability vector $w$, the infimum $\inf_{\lambda \in \Lambda} \sum_a w_a \KL(\mu_a, \lambda_a)$ is equal to $w_2\,\kl(1/2, 1/5)$ if $w_1 > 0$, and to $0$ if $w_1 = 0$.
The entropy constant is thus $v(\mu, \Lambda) = \kl(1/2, 1/5) = \log(5/4) \approx 0.223$, and that supremum is approached as $w_1 \to 0$.
The value $a(n)$ decreases when the null grows.
Against the instances $(P_j, \Ber(1/2))$ alone, arm 2 carries no information, and the value is at most $n_1 \log 2$ by \cref{design-vacuous}.
Against $(Q, \Ber(1/5))$ alone, the value is at most $n_2 \log(5/4)$ by \cref{design-entropy}.
Hence $a(n) \le \min(n_1 \log 2,\ n_2 \log(5/4))$ and
\[
  D^\star \le \max_{w \in \Delta_2} \min\bigl(w_1 \log 2,\ w_2 \log(5/4)\bigr)
  = \Bigl(\frac{1}{\log 2} + \frac{1}{\log(5/4)}\Bigr)^{-1} \approx 0.169.
\]
By \cref{design-countable}, this bound is an equality.
Indeed, the closure $\Lambda^v$ adds to $\Lambda$ a single tuple, the limit $(\tfrac12 Q, \Ber(1/2))$ of the instances $(P_j, \Ber(1/2))$, and $\KL(Q, \tfrac12 Q) = \log 2$.
The minimum over $\Lambda^v$ in \cref{design-countable} is then $\min(w_1 \log 2,\ w_2 \log(5/4))$.
Its maximum is attained at $w_1 = \log(5/4)/(\log 2 + \log(5/4)) \approx 0.244$, hence the best designs sample arm 1 about a quarter of the time.
On the model $\{\mu\} \cup \Lambda$, with the question whether the instance is $\mu$, an algorithm that is $\delta$-correct and stops almost surely under $\mu$ needs at least $\kl(\delta, 1 - \delta)/D^\star \approx 5.92\,\kl(\delta, 1 - \delta)$ observations in expectation under $\mu$.
For comparison, the entropy bound is $T^\star(\mu)\,\kl(\delta, 1 - \delta) \approx 4.48\,\kl(\delta, 1 - \delta)$.
For $\delta = 0.05$, the two bounds are about $15.7$ and $11.9$.
\end{example}

\paragraph{Instances that are not dominated.}

\Cref{design-learning} requires nothing but a sequence of experts, and in \cref{design-learning-dominated}, domination serves only to produce one.
We now show that a sequence of experts is also necessary (\cref{design-experts-iff}).
We then show that such a sequence exists without domination under a lower semicontinuity condition for countably many test functions.
That condition holds for all the laws on $[0, 1]$, and it gives a direct proof of $D^\star = 1/T^\star$ in exponential families (\cref{design-testfunctions,design-weak,design-expfam}).
Finally, we explain why no such sequence exists in general (\cref{design-no-uniform}).
As in \cref{design-learning}, $\cX$ is an arbitrary measurable space, and the model has a countable set of answers, at least two of which occur.

\begin{theorem}[The classes of instances on which $D^\star$ is attained]\label{design-experts-iff}
\lean{LMLExplore.Identification.IdentTask.exists_isExpert_determinesDesignRate_iff_exists_identAlg, LMLExplore.Identification.IdentTask.exists_isExpert_determinesDesignRate_of_isDeltaCorrectOnStop}
Let $\cM' \subseteq \cM$.
The following are equivalent:
\begin{enumerate}
  \item there is a sequence of experts that determines $D^\star$ at each $\mu \in \cM'$;
  \item for each $\delta \in (0, \frac12)$, there is an algorithm that is $\delta$-correct on $\cM$, with a stopping time $\tau_\delta$ and a recommendation, and these algorithms satisfy
  $\limsup_{\delta \to 0} \E_\mu[\tau_\delta]/\log(1/\delta) \le 1/D^\star$ for all $\mu \in \cM'$ with
  $D^\star > 0$, where $1/\infty = 0$.
\end{enumerate}
\end{theorem}

\begin{proof}[Proof idea]
Item 1 implies item 2 by \cref{design-learning}.
For the converse, fix $\delta$, the algorithm of item 2, an answer $j$ and a time $T$.
The variable $V$ equal to $(1 - \delta)/\delta$ when the algorithm has stopped by time $T$ and recommends $j$, and to $\delta/(1 - \delta)$ otherwise, is an e-variable at $\tau_\delta \wedge T$ for $\Alt_j$.
At the instances $\mu$ of answer $j$ under which the algorithm stops almost surely, its expected logarithm is at least $\kl(\delta, 1 - \delta) - 2\,\Prob_\mu(\tau_\delta > T) \log((1 - \delta)/\delta)$.
As in the proof of \cref{design-wald}, we run the algorithm, stopped at $\tau_\delta \wedge T$, $m$ times on disjoint parts of the table of size $n$, we multiply the values of $V$, and we average over the seeds.
After a mixture with the constant one, this gives a function of the table with bounded logarithm, which is an expert for the answer $j$ and does not depend on the instance.
These experts, for $\delta = 1/(r + 3)$ with $r \in \N$, all the answers, $T \ge 1$, $m \ge 1$ and $n \in \N^K \setminus \{0\}$, form a countable family, to which we add the constant experts.
At $\mu \in \cM'$, the proof of \cref{design-wald} shows that their values approach $\kl(\delta, 1 - \delta)/\E_\mu[\tau_\delta]$ as $T$ and $m$ grow, and item 2 makes this at least $D^\star$ in the limit $\delta \to 0$.
We give a complete proof in \cref{app:proofs}.
\end{proof}

For a single instance $\mu$, there always exists a sequence of experts that determines $D^\star$.
Indeed, $D^\star$ is the supremum of the values $a(n)/\lvert n \rvert$, and e-variables with bounded logarithm suffice in the definition of $a(n)$, since $(1 - \delta)\min(E, K) + \delta$ is an e-variable for any e-variable $E$, $\delta \in (0, 1)$ and $K \ge 1$.
The union of countably many sequences of experts is again a sequence of experts.
As a consequence, in any model with countably many answers, at least two of which occur, $D^\star$ is the complexity of identification at each instance, and a single algorithm attains it at all the instances of any countable set.
Separability in total variation (and in particular domination, on a countably generated space) gives more: a single algorithm for an uncountable class (\cref{design-experts-separable}).

In the next proposition, we build experts from test functions.
For each arm $a$, let $\cG_a$ be a set of measurable real functions on $\cX$, bounded or not.
A \emph{box} is a nonempty set of instances of the form
\[
  V = \Bigl\{\kappa : g \text{ is } \kappa_a\text{-integrable and }
  \Bigl\lvert \int g\,\dd\kappa_a - q_{a,g} \Bigr\rvert \le \varepsilon
  \text{ for every arm } a \text{ and every } g \in F_a\Bigr\},
\]
where $F_a$ is a finite subset of $\cG_a$, possibly empty, $q_{a,g} \in \R$ and $\varepsilon > 0$.
Such a description is said to be \emph{rational} if the $q_{a,g}$ and $\varepsilon$ are rational.
The box is said to be \emph{around} $\mu$ if it contains $\mu$ and the inequalities are strict at $\kappa = \mu$.
Here an instance is any family of $K$ probability measures on $\cX$, in the model or not.
For an instance $\mu$, a nonempty set $\Lambda$ of instances and $x \in [0, \infty)^K$, we define, with
$0 \cdot \infty = 0$,
\[
  \Psi_x(\kappa) = \inf_{\lambda \in \Lambda} \sum_a x_a\,\KL(\kappa_a, \lambda_a), \qquad
  \Psi^{\cG}_x(\mu) = \sup_{V \text{ around } \mu}\ \inf_{\kappa \in V} \Psi_x(\kappa) \le \Psi_x(\mu).
\]
The equality $\Psi^{\cG}_x(\mu) = \Psi_x(\mu)$ is a lower semicontinuity of $\Psi_x$ at $\mu$ in the neighborhood sense, as in \cref{rate-and-entropy-envelopes}, for the test functions of $\cG$ on each arm.

\begin{proposition}[Experts from countably many test functions]\label{design-testfunctions}
\lean{ProbabilityTheory.testEnvelope_le_designGrowth, ProbabilityTheory.designGrowth_le_weightedKLInf, ProbabilityTheory.iSup_testEnvelope_le_designRate, ProbabilityTheory.designRate_le_iSup_weightedKLInf, ProbabilityTheory.designGrowth_eq_weightedKLInf_of_testEnvelope_eq, ProbabilityTheory.designRate_eq_iSup_weightedKLInf_of_testEnvelope_eq, LMLExplore.Identification.IdentTask.exists_isExpert_determinesDesignRate_of_testEnvelope_eq, LMLExplore.Identification.IdentTask.designRate_eq_inv_charTime_of_testEnvelope_eq}
\leavevmode
\begin{enumerate}
  \item Let $\mu$ be an instance and $\Lambda$ a nonempty set of instances such that, for all arms $a$, the
  functions of $\cG_a$ are integrable under $\mu_a$ and under $\lambda_a$ for all $\lambda \in \Lambda$.
  Then for all $x \in [0, \infty)^K$,
  \[
    \Psi^{\cG}_x(\mu) \le \bar D(x) \le \Psi_x(\mu), \qquad\text{and so}\qquad
    \sup_{w \in \Delta_K} \Psi^{\cG}_w(\mu) \le D^\star \le v(\mu, \Lambda).
  \]
  If $\Psi^{\cG}_x(\mu) = \Psi_x(\mu)$ for all $x$, then
  $\bar D(x) = \inf_{\lambda \in \Lambda} \sum_a x_a \KL(\mu_a, \lambda_a)$ for all $x$, and
  $D^\star = v(\mu, \Lambda)$.
  \item Suppose that each $\cG_a$ is countable and that its functions are integrable under $\lambda_a$ for all
  $\lambda \in \cM$.
  Then there is a sequence of experts, which depends only on the model and on the sets $\cG_a$, that determines $D^\star$ at each $\mu \in \cM$ such that
  $\Psi^{\cG}_w(\mu) = \Psi_w(\mu)$ for all $w \in \Delta_K$ with rational coordinates, where $\Psi$ is
  computed for $\Lambda = \Alt(\mu)$.
  At these instances, $D^\star = 1/T^\star(\mu)$.
\end{enumerate}
\end{proposition}

Consider one arm, a Polish space and a countable set of bounded continuous test functions that generates the weak topology.
In that case, item 2 is the analogue for identification of \citet[Proposition~3.25(b)]{ramdas2026complete}, which gives a single e-process for a class of alternatives at each member of which $\KLinf$ is weakly lower semicontinuous.
We also obtain from the experts of item 2, through \cref{universal-countable}, an e-process with the growth properties of the e-process of \citet[Theorem 7.2]{ram2026power}.
We extend that result to several arms, to any countable sets of integrable test functions, and to the growth $\bar D$ of the designs.

\begin{corollary}[Alternatives with a weakly compact closure, and bounded observations]\label{design-weak}
\lean{LMLExplore.Identification.IdentTask.exists_isExpert_determinesDesignRate_of_isCompact, LMLExplore.Identification.IdentTask.designRate_eq_inv_charTime_of_isCompact, ProbabilityTheory.designGrowth_eq_weightedKLInf_of_isCompact, LMLExplore.Identification.designRate_baiTask_unitIntervalLaws_pos, LMLExplore.Identification.designRate_baiTask_unitIntervalLaws_eq_inv_charTime, LMLExplore.Identification.designRate_baiTask_unitIntervalLaws_le_log_two, LMLExplore.Identification.exists_isExpert_determinesDesignRate_baiTask_unitIntervalLaws, LMLExplore.Identification.exists_identAlg_isDeltaPAC_attainsCharTime_baiTask_unitIntervalLaws}
Suppose that $\cX$ is a separable metrizable space with its Borel $\sigma$-algebra.
Then there is a sequence of experts that determines $D^\star$ at each $\mu \in \cM$ with the following property: $\Alt(\mu)$ is contained in a set $\bar\Lambda$ of instances that is compact for the product of the weak topologies, and
\[
  \inf_{\lambda \in \bar\Lambda} \sum_a w_a\,\KL(\mu_a, \lambda_a)
  = \inf_{\lambda \in \Alt(\mu)} \sum_a w_a\,\KL(\mu_a, \lambda_a) \qquad \text{for every } w \in \Delta_K.
\]
At these instances, $D^\star = 1/T^\star(\mu)$ and
$\bar D(x) = \inf_{\lambda \in \Alt(\mu)} \sum_a x_a \KL(\mu_a, \lambda_a)$ for all $x \in [0, \infty)^K$.

In particular, let $K \ge 2$, let $\cX = [0, 1]$, and let $\cM$ be the set of all the instances with a unique arm of largest mean, that arm being the correct answer.
Then $0 < D^\star = 1/T^\star(\mu) < \infty$ at each $\mu \in \cM$.
Furthermore, the algorithm of \cref{design-learning}, run with these experts, is $\delta$-correct on $\cM$ for all $\delta \in (0, 1)$, and it satisfies $\E_\mu[\tau_\delta]/\log(1/\delta) \to T^\star(\mu)$ at each $\mu \in \cM$.
\end{corollary}

For the best arm among the laws on $[0, 1]$, the Top Two algorithms of \citet{jourdan2022top} are explicit, and they attain $T^\star_\beta(\mu)$, the characteristic time when a fraction $\beta$ of the observations goes to the best arm.
For the laws $R$ on $\R$ with $\int f(\lvert y \rvert)\,R(\dd y) \le c$, where $f$ is convex, continuous and nondecreasing with $f(y)/y \to \infty$, \citet{agrawal2020optimal} gave an explicit algorithm that attains the lower bound with $T^\star$.
That set of laws is weakly compact and the mean is continuous on it.
As a consequence, the model of the instances with a unique arm of largest mean also satisfies the hypothesis of \cref{design-weak}, by the same mixtures with the point masses at $\pm y_0$, for any $y_0 > 0$ with $f(y_0) \le c$.
In contrast, the algorithm of \cref{design-weak} is not explicit: its experts are indexed by the boxes on which a bound holds.

With the mean as a test function, we obtain from \cref{design-testfunctions} a direct proof of the equality of the two constants in exponential families, as well as the growth of each design.
We consider the model of \citet{garivier2016optimal}.

\begin{definition}[Best-arm identification in an exponential family, and the closed alternative]\label{identification-family}
\lean{LMLExplore.Identification.baiTask}
Let $\{p_m : m \in \Theta\}$ be a regular one-parameter exponential family indexed by its mean $m$ in an open interval $\Theta \subseteq \R$.
That is, $p_m(x) = \exp(\theta(m)\,x - \psi(\theta(m)))$ is a probability density with mean $m$ with respect to a reference measure on $\R$, and $\theta$ is smooth and increasing.
There are $K \ge 2$ arms, and $\cX = \R$.
We identify a point $\lambda \in \Theta^K$ with the instance $(p_{\lambda_a})_a$, so that
\[
  \KL(m, m') = \KL(p_m, p_{m'}) = \psi(\theta(m')) - \psi(\theta(m)) - (\theta(m') - \theta(m))\,m.
\]
The model $\cM$ is the set of the points of $\Theta^K$ with a unique largest coordinate, the answers are the arms, and $i^\star(\lambda)$ is the best arm.
The \emph{closed alternative} to the arm $i$, and its cost at the proportions $w \in \Delta_K$ and the means $m \in \Theta^K$, are
\[
  C_i = \{\lambda \in \Theta^K : \lambda_a \ge \lambda_i \text{ for some } a \ne i\}, \qquad
  F_i(w, m) = \inf_{\lambda \in C_i} \sum_a w_a\,\KL(m_a, \lambda_a).
\]
\end{definition}

In addition to $\Alt_i$, the set $C_i$ contains the points with ties, which are not in the model.

\begin{table}[ht]
\centering\small
\caption{The constant of identification in several settings.}\label{tab:design-settings}
\begin{tabular}{@{}p{0.34\linewidth}p{0.36\linewidth}p{0.22\linewidth}@{}}
\toprule
Setting & $D^\star$ & An algorithm at the rate \\
\midrule
Finite alphabets, any model with countably many answers & $1/T^\star(\mu)$ (\cref{design-countable}) & \cref{design-learning-dominated} \\
Best arm, one-parameter exponential family & $1/T^\star(\mu)$ (\cref{design-expfam}) & Track-and-Stop, \cref{design-learning-dominated} \\
Countable alphabets & entropy constant of the pointwise closure (\cref{design-countable}) & \cref{design-learning-dominated} \\
\Cref{design-vacuous}: one arm, countable alphabet & $\log 2$, while $1/T^\star(\mu) = \infty$ & \cref{design-learning-dominated} \\
\Cref{design-two-arms}: two arms, countable and binary & about $0.169$, while $1/T^\star(\mu) \approx 0.223$ & \cref{design-learning-dominated} \\
Best arm, all the laws on $[0, 1]$ & $1/T^\star(\mu)$ (\cref{design-weak}) & \cref{design-learning} with the experts of \cref{design-weak} \\
A class on which countably many experts determine $D^\star$ & as defined & \cref{design-learning}, and none on another class (\cref{design-experts-iff}) \\
\Cref{design-no-uniform}: one arm, a Borel model & $1/T^\star(\mu)$ & one for each instance, none for all \\
\bottomrule
\end{tabular}
\end{table}

\begin{corollary}[Exponential families]\label{design-expfam}
\lean{LMLExplore.Identification.designGrowth_baiTask_restrict_eq_iInf_sum_mul_expFamilyDiv, LMLExplore.Identification.designRate_baiTask_restrict_eq_inv_charTime, LMLExplore.Identification.exists_isExpert_determinesDesignRate_baiTask_restrict}
In the model of \cref{identification-family}, let $\mu \in \cM$.
Then
\[
  \bar D(x) = \inf_{\lambda \in \Alt(\mu)} \sum_a x_a\,\KL(\mu_a, \lambda_a)
  \quad\text{for every } x \in [0, \infty)^K, \qquad\text{and}\qquad D^\star = \frac{1}{T^\star(\mu)}.
\]
Moreover, the experts of item 2 of \cref{design-testfunctions}, with the identity of $\R$ as the only test function of each arm, determine $D^\star$ at all the instances of the model.
\end{corollary}

The equality $D^\star = 1/T^\star(\mu)$ also follows from the analysis of Track-and-Stop.
With a threshold that depends on $\alpha > 1$, Track-and-Stop is $\delta$-correct, stops almost surely and satisfies $\limsup_{\delta \to 0} \E_\mu[\tau_\delta]/\log(1/\delta) \le \alpha\,T^\star(\mu)$ \citep[Propositions~12, 13 and Theorem~14]{garivier2016optimal}.
By \cref{design-identification}, we obtain $D^\star \ge 1/(\alpha\,T^\star(\mu))$ for all $\alpha > 1$.
The proof of \cref{design-expfam} uses only the closed form of the cost $F_i$ of the alternative, with the fact that $C_i$ is the closure of $\Alt_i$, and it also gives $\bar D$.
Its experts are explicit.
An expert is the average of the constant one and of the indicator of a box of empirical means, scaled by $e^c$ with $c$ at most the cost $c_n(V)$ of the box.
For a box that keeps the mean of each arm in a cube $U$ inside $\Theta^K$, the cost is
$c_n(V) = \inf_{y \in U} \inf_{\lambda \in \Alt_j} \sum_a n_a \KL(y_a, \lambda_a)$, a quantity that involves only the family.

\begin{remark}[A Borel model with no common algorithm]
Some condition on the class is needed, even when the two constants are equal and positive at each instance.
In \cref{app:borel}, we build a model with one arm, made of two disjoint Borel sets of laws on a compact metrizable space, in which $D^\star = 1/T^\star(\mu) > 0$ and each instance has its own algorithms at the rate, but no algorithm attains $D^\star$ at every instance (\cref{design-no-uniform}).
The model rests on an analytic set that is not Borel.
\end{remark}

\section{Open questions}\label{sec:open}

The results of the paper are first-order results, and the results about the algorithms that attain the rates are existential.
We list below a few questions that the paper leaves open in each of its settings.

\begin{question}[Second order]\label{rate-second-order}
The smallest expected number of observations of a test of level $\alpha$ is $(1 + o(1)) \log(1/\alpha)/d_\star$ (\cref{rate-stopping,rate-tests}).
For a composite null, the next term is not known.
No central limit theorem is known for $\log E^\star_n - n d_\star$ either, and the order of $n d_\star - a_n$ is also open.
That difference is always $o(n)$, and it is zero when the numeraires are products.
The same question is open with a design, in the form of a bound on $\E_\mu[\tau_\delta] - \log(1/\delta)/D^\star$ for the algorithm of \cref{design-learning}.
\end{question}

\begin{question}[A formula for the rate]\label{rate-and-entropy-open-single-letter}
On a countable alphabet, the rate is the smallest divergence from $Q$ to a closure of the null (\cref{rate-and-entropy-countable}).
On a general space, only the block formula of \cref{rate-and-entropy-general} is known.
It is an open question whether the single-letter formula $d_\star(Q, \cP) = \inf_{S \in \bar\cS} \KL(Q, S)$, with the saturation $\bar\cS$ of \cref{rate-and-entropy-saturation}, holds on all measurable spaces, and no counterexample is known.
The inequality $\le$ always holds, by the inequality of Donsker and Varadhan, since $\E_{S^{\otimes n}}[E] \le 1$ for all $S \in \bar\cS$ and all e-variables $E$ of $\cP^{\otimes n}$.
A condition for $d_\star = \KLinf$ that is both necessary and sufficient is not known either.
Lower semicontinuity in the neighborhood sense is sufficient (\cref{rate-and-entropy-semicontinuity}), lower semicontinuity in the sequential sense is necessary, and neither is both (\cref{rate-and-entropy-no-envelope}).
With a design, we have a formula for $\bar D$ only on finite alphabets and under the lower semicontinuity of \cref{design-testfunctions}, which covers the exponential families and the laws on $[0, 1]$ (\cref{design-countable,design-expfam,design-weak}).
\end{question}

\begin{question}[Explicit algorithms]\label{design-open-explicit}
The e-process of \cref{universal-eprocess} and the identification algorithm of \cref{design-learning-dominated} are built from countable families of e-variables, which are given by a separability argument.
For a general dominated class, an e-process that attains the rate and can be computed is not known, and neither is an explicit identification algorithm that attains $D^\star$.
In exponential families, the experts of \cref{design-expfam} are explicit, and so is the algorithm of \cref{design-learning} that uses them.
For classes that are not dominated, a single e-process or a single algorithm attains the rate at all the members of the class exactly when a countable family of block e-variables determines the rate there (\cref{universal-countable,design-experts-iff}, and also \citealt[Theorem~3.23]{ramdas2026complete} for one stream).
That condition fails for a Borel null and a compact class (\cref{universal-borel}).
Separability of the class in total variation is sufficient \citep[Proposition~3.25]{ramdas2026complete}.
However, a condition on the null and the class that can be checked, and that is necessary as well as sufficient, is not known.
\end{question}

\begin{question}[Beyond the models of the paper]\label{design-open-answers}
The lower bounds with $D^\star$ assume that there is a single correct answer at each instance (\cref{design-identification}), and no version is known for several correct answers.
For observations that are not independent, such as Markov or ergodic nulls, even the rate itself is not known.
Finally, for a null defined by infinitely many constraints, such as the one-sided sub-$\psi$ null, it is an open question whether the dual formula of \cref{betting-dual} holds without compactness or domination.
\end{question}

\appendix
\crefalias{section}{appendix}
\crefalias{subsection}{subappendix}
\section{Counterexamples}\label{app:counterexamples}

\subsection{A dominated class}\label{app:dominated}

The class of the following counterexample is dominated by a probability measure, but it is not separable in total variation.
It complements \cref{universal-dominated-separable}.

\begin{counterexample}[A dominated class on which no e-process attains the rate]\label{universal-bits}
\lean{BanditRate.bitLaw_eq_withDensity, ProbabilityTheory.bipolarRate_singleton, BanditRate.tvDist_bitLaw, BanditRate.not_isTVSeparable_range_bitLaw, BanditRate.not_exists_isEProcess_attainsBipolarRate_bitLaw, BanditRate.not_exists_isLevelStoppingTime_forall_bitLaw}
Let $I$ be an uncountable set and let $\cX = \{0, 1\}^I$ with the product $\sigma$-algebra.
Let $\rho$ be the law of independent fair bits, let $\cP = \{\rho\}$, and for $i \in I$, let $Q_i$ be the law with density $2 \, \ind\{x_i = 1\}$ with respect to $\rho$.
Then $d_\star(Q_i, \cP) = \KL(Q_i, \rho) = \log 2$ by \cref{rate-chain}, and $\mathrm{TV}(Q_i, Q_{i'}) = \frac12$ for $i \ne i'$, with the notation of \cref{universal-dominated-separable}.
A measurable function of finitely many observations depends on only countably many coordinates, and for any other coordinate $i$, its law is the same under $Q_i$ and under $\rho$.
If that function is an e-variable of $\cP$, its expected logarithm under $Q_i$ is then at most zero, by Jensen's inequality.
Thus a countable family of block e-variables determines the rate at $Q_i$ only for countably many $i$.
By \cref{universal-countable}, no e-process attains the rate on $\{Q_i : i \in I\}$, which is a class dominated by $\rho$.
In the same way, no countable family of events separates all the $Q_i$ from $\rho$, and by \citet[Theorem~3.1]{ramdas2026complete}, no test of level $\alpha < 1$ has power one against all of them.
\end{counterexample}

\citet[Example~3.21]{ramdas2026complete} gives a class of point masses against which no test has power one, on a space with the countable--cocountable $\sigma$-algebra.
That class is not dominated by a $\sigma$-finite measure.

\subsection{Numeraires against a prior}\label{app:prior}

The counterexamples of this subsection complement \cref{universal-mixture,universal-mixture-mean}.
The first one is about the conjecture of \citet{ramdas2025hypothesis} that we recalled after \cref{universal-prior-numeraire}.

\begin{counterexample}[The numeraires against a prior grow faster than the constant of the conjecture]\label{universal-target}
\lean{ProbabilityTheory.convexHull_subset_effectiveSet, ProbabilityTheory.maxEPower_eq_zero_of_mem_effectiveSet, ProbabilityTheory.maxLogGrowth_one, ProbabilityTheory.bipolarRate_eq_klInf_of_finite, LMLExplore.klDiv_bernoulliMeasure, ProbabilityTheory.ae_tendsto_log_numeraire_bind_div_bipolarRate, ProbabilityTheory.tendsto_eintegral_log_numeraire_bind_div_bipolarRate}
Let $\cX = \{0, 1\}$, $\cP = \{\Ber(1/4), \Ber(3/4)\}$, $Q = \Ber(1/2)$, and let $\nu$ have an atom at $Q$.
The law $Q$ is the midpoint of the two null laws, hence it belongs to the effective null.
As a consequence, its numeraire is the constant one, $\mu^\star = Q$, and the constant of the conjecture is $\KL(Q, \mu^\star) = a_1(Q) = 0$.
On the other hand,
\[
  d_\star(Q, \cP) = \KLinf(Q, \cP) = \tfrac12 \log \tfrac43 \approx 0.1438 .
\]
By \cref{universal-mixture,universal-mixture-mean}, $\frac1n \log E^\nu_n$ tends to $\tfrac12 \log \tfrac43$, almost surely and in expectation.
Thus the numeraires against the prior are not asymptotically log-optimal in the sense of \citet{ramdas2025hypothesis}, because they grow faster than $a_1(Q) = 0$.
Numerically, the values of $a_n(Q)/n$ are approximately $0$, $0.0161$, $0.0382$, $0.0563$, $0.0940$, $0.1161$ for $n = 1, 2, 5, 10, 50, 200$.
\end{counterexample}

The laws are those of Proposition~5.6 of \citet{ram2026optimal}.
The equality $d_\star = \KLinf$ follows from their Theorem~4.1, since a finite null is weakly compact, and it is also a case of \cref{rate-and-entropy-finite}.
The values of $a_n$ are $\KL(Q^{\otimes n}, \frac12 \Ber(1/4)^{\otimes n} + \frac12 \Ber(3/4)^{\otimes n})$.
The two constants agree when $a_n = n \, a_1$ for all $n$.
By \cref{rate-superadditive,rate-chain}, this holds when $a_1(Q) = \KLinf(Q, \cP)$.

The second counterexample shows that we cannot weaken the support condition of \cref{universal-mixture} to the topological one.

\begin{counterexample}[A prior that charges every weak neighborhood of the alternative and misses the rate]\label{universal-support}
\lean{BanditRate.tendsto_digitLaw_fairCoins, BanditRate.klDiv_fairCoins_digitLaw, BanditRate.limsup_eintegral_log_numeraire_digitPrior_div_le}
Let $\cX = \{0, 1\}^{\N}$, with the product topology, let $Q$ be the law of independent fair bits $x_0, x_1, \dots$, and let $\cP = \{P\}$, where $P$ is a probability measure such that $\KL(Q, P) < \infty$.
For $k \ge 0$, let $Q_k$ be the law with density $2 \, \ind\{x_k = 1\}$ with respect to $Q$, and let $\nu = \sum_{k \ge 0} w_k \delta_{Q_k}$ with $w_k = 6/(\pi^2 (k + 1)^2)$.
Then $Q_k \to Q$ weakly, hence $\nu$ charges every weak neighborhood of $Q$.
However, $\KL(Q, Q_k) = \infty$ for all $k$.
Here, $d_\star(Q, \cP) = \KL(Q, P)$ and
\[
  \limsup_{n \to \infty} \frac1n \E_{Q^{\otimes n}}[\log E^\nu_n] \le \KL(Q, P) - \log 2 .
\]
\end{counterexample}

\subsection{Two models built on an analytic set}\label{app:borel}

The two counterexamples of this subsection rest on an analytic subset of $[0, 1]$ that is not Borel.
Such sets exist, and the analytic subsets of $[0, 1]$ are exactly the projections of the Borel subsets of $[0, 1]^2$ \citep[Section~14]{kechris1995classical}.
The first one is a Borel null and a compact class of alternatives on which no e-process attains the rate, which complements \cref{sec:universal-undominated}.
The second one is its version for identification, which complements the paragraph on the instances that are not dominated in \cref{sec:design-settings}.
Unlike the statements of the main text, these two counterexamples are not proved in Lean, hence we give their full proofs.

\begin{counterexample}[A Borel null and a compact class on which no e-process attains the rate]\label{universal-borel}
Let $B \subseteq [0, 1]$ be an analytic set that is not Borel, and let $C \subseteq [0, 1]^2$ be a Borel set whose projection on the first coordinate is $B$.
Let $\cX = [0, 1]^2 \times \{0, 1\}$, let $\ell$ be the Lebesgue measure on $[0, 1]$, and let
\[
  P_{x, y, j} = \delta_x \otimes \bigl((1 - \tfrac1j)\,\ell + \tfrac1j\,\delta_y\bigr) \otimes \Ber(\tfrac12),
  \qquad N_x = \delta_x \otimes \ell \otimes \Ber(\tfrac18),
  \qquad Q_x = \delta_x \otimes \ell \otimes \Ber(\tfrac34).
\]
Let $\cP$ be the set of the laws $P_{x, y, j}$ with $(x, y) \in C$ and $j \ge 2$ and of the laws $N_x$ with $x \in [0, 1]$, and let $\cQ = \{Q_x : x \in [0, 1]\}$.
\begin{enumerate}
  \item $\cP$ is a Borel subset of the space of the probability measures on $\cX$ with the weak topology (which is a
  compact metrizable space), and $\cQ$ is a compact subset of that space.
  \item $d_\star(Q_x, \cP) = \KLinf(Q_x, \cP) = \kl(\frac34, \frac12)$ for $x \in B$, and
  $d_\star(Q_x, \cP) = \KLinf(Q_x, \cP) = \kl(\frac34, \frac18)$, a larger value, for $x \notin B$.
  \item No e-process for the i.i.d.\ null of $\cP$ attains the rate on $\cQ$.
\end{enumerate}
\end{counterexample}

\begin{proof}
\emph{1.} Since $\cX$ is compact and metrizable, the space of the probability measures on $\cX$ with the weak topology is compact and metrizable.
Let $f$ be a continuous function on $\cX$.
By dominated convergence, the integrals of $f$ under $Q_x$ and $N_x$ are continuous in $x$, and for each $j$, its integral under $P_{x, y, j}$ is continuous in $(x, y)$.
The maps $x \mapsto Q_x$, $x \mapsto N_x$ and $(x, y) \mapsto P_{x, y, j}$ are thus continuous.
In particular, $\cQ$ and the set of the laws $N_x$ are compact, since they are continuous images of $[0, 1]$.
Let $j \ge 2$.
The map $(x, y) \mapsto P_{x, y, j}$ is injective on $[0, 1]^2$.
Indeed, the first marginal of $P_{x, y, j}$ is $\delta_x$, and $y$ is the only atom of its second marginal.
Since $[0, 1]^2$ is compact, that map is a homeomorphism onto its image, which is compact, hence the image of the Borel set $C$ is Borel.
We obtain that $\cP$ is a countable union of Borel sets.

\emph{2.} Let $F : \cX \to [0, \infty]$ be the likelihood ratio of $\Ber(\frac34)$ to $\Ber(\frac12)$ at the third coordinate, which is equal to $\frac32$ at $1$ and to $\frac12$ at $0$.
Its integral is $1$ under all the laws $P_{x, y, j}$ and $\frac18 \cdot \frac32 + \frac78 \cdot \frac12 = \frac58$ under all the laws $N_x$.
It is thus an e-variable of $\cP$, and $\E_{Q_x}[\log F] = \kl(\frac34, \frac12)$ for all $x \in [0, 1]$.
By \cref{rate-chain}, for all $x \in [0, 1]$,
\[
  \kl(\tfrac34, \tfrac12) \le a_1(Q_x, \cP) \le d_\star(Q_x, \cP) \le \KLinf(Q_x, \cP).
\]

Suppose first that $x \in B$, and let $y$ be such that $(x, y) \in C$.
For $j \ge 2$, since $\ell(\{y\}) = 0$, the measure $\ell$ has density $\frac{j}{j - 1} \ind_{[0, 1] \setminus \{y\}}$ with respect to $(1 - \frac1j)\,\ell + \frac1j\,\delta_y$.
We add the relative entropies of the three marginals and obtain $\KL(Q_x, P_{x, y, j}) = \log\frac{j}{j - 1} + \kl(\frac34, \frac12)$.
Letting $j$ tend to infinity, we get $\KLinf(Q_x, \cP) \le \kl(\frac34, \frac12)$, hence the inequalities above are equalities.

Suppose now that $x \notin B$, and let $S_x = \{x\} \times [0, 1] \times \{0, 1\}$.
For $(x', y) \in C$, we have $x' \in B$ and thus $x' \ne x$.
As a consequence, $N_x$ is the only member of $\cP$ that gives a positive probability to $S_x$.
Let $F_x$ be the function equal to the likelihood ratio of $\Ber(\frac34)$ to $\Ber(\frac18)$ at the third coordinate on $S_x$, and to $1$ elsewhere.
Its integral is $1$ under $N_x$, since the likelihood ratio has integral $1$ under $\Ber(\frac18)$, and it is $1$ under the other members of $\cP$, for which $F_x = 1$ almost surely.
It is thus an e-variable of $\cP$, and $\E_{Q_x}[\log F_x] = \kl(\frac34, \frac18) = \KL(Q_x, N_x)$.
By \cref{rate-chain}, we have
\[
  \kl(\tfrac34, \tfrac18) \le a_1(Q_x, \cP) \le d_\star(Q_x, \cP) \le \KLinf(Q_x, \cP) \le \KL(Q_x, N_x) = \kl(\tfrac34, \tfrac18).
\]
Finally, $\kl(\frac34, \frac18) > \kl(\frac34, \frac12)$ because $q \mapsto \kl(\frac34, q)$ is decreasing on $(0, \frac34]$.

\emph{3.} We first show that for any measurable set $G \subseteq \cX^{\N}$, the map $x \mapsto Q_x^{\otimes \N}(G)$ is Borel.
For a measurable set $A \subseteq \cX$, the map $x \mapsto Q_x(A)$ is Borel by Fubini's theorem.
The claim hence holds for the sets $G = \{X_1 \in A_1, \dots, X_n \in A_n\}$, since then $Q_x^{\otimes \N}(G) = \prod_{i = 1}^n Q_x(A_i)$.
These sets generate the $\sigma$-algebra of $\cX^{\N}$ and are stable under finite intersections, and the sets $G$ for which the claim holds are stable under complements and countable disjoint unions.
By the monotone class theorem, the claim holds for all measurable sets.

Let $E$ be an e-process for the i.i.d.\ null of $\cP$, in the filtration of the observations, and let $G = \{\liminf_n \frac1n \log E_n > \kl(\frac34, \frac12)\}$.
For $x \in B$, we have $d_\star(Q_x, \cP) = \kl(\frac34, \frac12)$, hence $Q_x^{\otimes \N}(G) = 0$ by \cref{rate-as-upper}.
Suppose that $E$ attains the rate on $\cQ$.
Then for $x \notin B$, $\frac1n \log E_n$ tends to $\kl(\frac34, \frac18) > \kl(\frac34, \frac12)$ $Q_x^{\otimes \N}$-almost surely, hence $Q_x^{\otimes \N}(G) = 1$.
We obtain that $B = \{x \in [0, 1] : Q_x^{\otimes \N}(G) = 0\}$, which is a Borel set.
This contradicts the choice of $B$.
\end{proof}

Each $Q_x$ alone has an e-process at its rate (\cref{universal-eprocess} with $\rho = Q_x$).
Moreover, the products of the likelihood ratio $F$ of item 2 of the proof are tests of power one against the whole class.
What fails is the passage to one e-process that attains the rate on the whole class.
Indeed, by \cref{universal-countable}, no countable family of block e-variables determines the rate on $\cQ$.

\begin{counterexample}[A Borel model in which no algorithm attains $D^\star$ at every instance]\label{design-no-uniform}
We consider one arm and the model $\cM = \cP \cup \cQ$, with $\cP$ and $\cQ$ as in \cref{universal-borel}.
These are two disjoint Borel sets of probability measures on $[0, 1]^2 \times \{0, 1\}$.
There are two answers, one for the members of $\cP$ and one for those of $\cQ$.
\begin{enumerate}
  \item At each instance, $D^\star = 1/T^\star(\mu) > 0$.
  At $Q_x$, it is $\kl(\frac34, \frac12)$ for $x \in B$ and $\kl(\frac34, \frac18)$ for $x \notin B$.
  It is $\kl(\frac18, \frac34)$ at $N_x$, and it is infinite at $P_{x, y, j}$.
  \item For each instance $\mu$, there are algorithms that are $\delta$-correct on $\cM$ for all $\delta$, such that $\E_\mu[\tau_\delta]/\log(1/\delta)$ tends to $1/D^\star$.
  \item No sequence of experts determines $D^\star$ at every $Q_x$ with $x \notin B$.
  For any algorithms that are $\delta$-correct on $\cM$, with stopping times $\tau_\delta$, $\delta \in (0, \frac12)$, there exists $x \notin B$ such that
  \[
    \limsup_{\delta \to 0} \frac{\E_{Q_x}[\tau_\delta]}{\log(1/\delta)} > \frac{1}{\kl(\frac34, \frac18)}
    = \frac{1}{D^\star}.
  \]
\end{enumerate}
\end{counterexample}

\begin{proof}
The third marginal of a member of $\cP$ is $\Ber(\frac12)$ or $\Ber(\frac18)$, hence $\cP$ and $\cQ$ are disjoint.

\emph{1.} With one arm, $D^\star$ is the bipolar rate $d_\star(\mu, \Alt(\mu))$ by \cref{design-blocks}, $1/T^\star(\mu)$ is $\KLinf(\mu, \Alt(\mu))$, and $D^\star \le 1/T^\star(\mu)$.
At $Q_x$, the alternatives are the members of $\cP$, and the values are those of \cref{universal-borel}.
At the members of $\cP$, the alternatives are the members of $\cQ$.
For $N_x$, we have $\KL(N_x, Q_x) = \kl(\frac18, \frac34)$.
Consider the function equal on $\{x\} \times [0, 1] \times \{0, 1\}$ to the likelihood ratio of $\Ber(\frac18)$ to $\Ber(\frac34)$ at the third coordinate, and to $1$ elsewhere.
It is an e-variable of $\cQ$ with expected logarithm $\kl(\frac18, \frac34)$ under $N_x$.
For $P_{x, y, j}$, the set of the points with second coordinate $y$ is null for all the members of $\cQ$, and it has positive probability, which gives $a_1 = \infty$.

\emph{2.} By the remark that follows \cref{design-experts-iff}, there is a sequence of experts that determines $D^\star$ at $\mu$.
We apply \cref{design-learning}.

\emph{3.} Suppose that $\limsup_{\delta \to 0} \E_{Q_x}[\tau_\delta]/\log(1/\delta) \le 1/\kl(\frac34, \frac18)$ for all $x \notin B$.
We first show that for each $\delta \in (0, \frac12)$, the function $x \mapsto \E_{Q_x}[\tau_\delta]$ is Borel.
With one arm, the event $\{\tau_\delta > n\}$ is determined by the seed $U_1$ and by the first $n$ observations.
Under $\Prob_{Q_x}$, the joint law of these variables is the product of the law of $U_1$, which does not depend on $x$, and of $Q_x^{\otimes n}$.
By the argument of the proof of item 3 of \cref{universal-borel}, the function $x \mapsto \Prob_{Q_x}(\tau_\delta > n)$ is Borel for all $n$, hence so is $\E_{Q_x}[\tau_\delta] = \sum_{n \ge 0} \Prob_{Q_x}(\tau_\delta > n)$.

By \cref{design-identification}, for $x \in B$ we have $\E_{Q_x}[\tau_\delta] \ge \kl(\delta, 1 - \delta)/\kl(\frac34, \frac12)$, also when the algorithm does not stop almost surely under $Q_x$.
Let $\delta_k = 2^{-k}$ for $k \ge 2$.
Since $\kl(\delta, 1 - \delta) \sim \log(1/\delta)$ as $\delta \to 0$, the limsup of $\E_{Q_x}[\tau_{\delta_k}]/\log(1/\delta_k)$ as $k \to \infty$ is at least $1/\kl(\frac34, \frac12)$ for $x \in B$.
For $x \notin B$, it is at most $1/\kl(\frac34, \frac18) < 1/\kl(\frac34, \frac12)$.
As a consequence, the complement of $B$ is
\[
  \Bigl\{x : \limsup_{k \to \infty} \frac{\E_{Q_x}[\tau_{\delta_k}]}{\log(1/\delta_k)}
  < \frac{1}{\kl(\frac34, \frac12)}\Bigr\},
\]
which is a Borel set.
This contradicts the choice of $B$.
Finally, the statement on the experts follows from \cref{design-experts-iff}.
\end{proof}

\section{Proofs}\label{app:proofs}

In this appendix, we give complete proofs of the theorems that have a proof idea in the main text.
All these theorems are also proved in Lean (\cref{app:lean}), and the proofs below have the same structure as the Lean proofs.

\subsection{One stream of observations}

We use the notation of \cref{sec:setting-time,sec:setting-rate}, and we write $d_\star$ for $d_\star(Q, \cP)$.
For $P \in \cP \cup \{Q\}$, we write $\E_P$ for the expectation under $P^{\otimes \N}$, and, unless stated otherwise, ``almost surely'' means $Q^{\otimes \N}$-almost surely.
We denote by $\theta$ the shift of $\cX^{\N}$, that is, $\theta(x_1, x_2, \dots) = (x_2, x_3, \dots)$, and by $\theta^t$ its $t$-th iterate.
Under $P^{\otimes \N}$ and for $t \ge 0$, the sequence $\theta^t X$ is independent of $(X_1, \dots, X_t)$ and has law $P^{\otimes \N}$.
In particular, the shift preserves $Q^{\otimes \N}$.
We use several times that $a_N \le N d_\star$ for all $N \ge 1$, by the definition of $d_\star$ as a supremum (\cref{rate-d}).

To prove the Wald inequality, we stop the e-process at a bounded time, and we restart that round on the observations that it has not read.
We then compare the result with the e-variables of a fixed number of observations.

\begin{proof}[Proof of \cref{rate-wald}]
Let $B = d_\star \, \E_Q[\tau]$, with the convention $0 \cdot \infty = 0$.
If $B = \infty$, there is nothing to prove, and we assume that $B < \infty$.
Since $\E_Q[\tau] < \infty$, the time $\tau$ is finite almost surely.
In Steps 1 to 4, we bound the expected logarithm of an e-variable at the bounded stopping time $\tau \wedge k$, and in Step 5 we let $k \to \infty$.

\emph{Step 1: a bounded round.}
We fix $k \ge 1$, $\delta \in (0, 1)$ and $c \in \R$, and we let
\[
  \sigma = \tau \wedge k, \qquad V = (1 - \delta) \, W_\tau \ind\{\tau \le k\} + \delta.
\]
The variable $V$ is $\cF_\sigma$-measurable, that is, $V \ind\{\sigma = t\}$ is a function of $X_1, \dots, X_t$ for all $t \le k$.
Since $W_\tau \ind\{\tau \le k\} \le W_\sigma$ and $\sigma$ is a bounded stopping time, we have $\E_P[V] \le (1 - \delta) \E_P[W_\sigma] + \delta \le 1$ for all $P \in \cP$.
Furthermore, $V \ge \delta$, hence $(\log V) \wedge c$ takes values in $[-C, C]$, where $C = \max(\lvert \log \delta \rvert, \lvert c \rvert)$.
We write $x = \E_Q[\sigma]$, which is at most $\E_Q[\tau]$, and $\ell = \E_Q[(\log V) \wedge c]$.
We show in Steps 2 to 4 that $\ell \le d_\star x$.

\emph{Step 2: restarted rounds.}
We restart the round on the observations that the earlier rounds have not read.
Let $T_0 = 0$ and, for $j \ge 0$,
\[
  \sigma_j = \sigma(\theta^{T_j} X), \qquad V_j = V(\theta^{T_j} X), \qquad T_{j+1} = T_j + \sigma_j.
\]
By induction on $j$, the time $T_j$ is a stopping time such that $T_j \le j k$, and the variables $\sigma_i$ and $V_i$ for $i < j$ are $\cF_{T_j}$-measurable.
We use the strong Markov property of the i.i.d.\ sequence in the following form.
Let $T$ be a bounded stopping time, let $A \ge 0$ be an $\cF_T$-measurable variable, and let $g \ge 0$ be a measurable function on $\cX^{\N}$.
For $P \in \cP \cup \{Q\}$ and for all $t$, the variable $A \ind\{T = t\}$ is a function of $X_1, \dots, X_t$, hence it is independent of $\theta^t X$ under $P^{\otimes \N}$, and
\[
  \E_P\bigl[A \, g(\theta^T X)\bigr]
  = \sum_{t} \E_P\bigl[A \ind\{T = t\} \, g(\theta^t X)\bigr]
  = \E_P[A] \, \E_P[g(X)].
\]
We apply that identity with $T = T_j$, $A = \prod_{i < j} V_i$ and $g = V$.
By induction on $m$, we obtain $\E_P\bigl[\prod_{i < m} V_i\bigr] \le 1$ for all $P \in \cP$ and all $m \ge 0$.
Under $Q$, we apply it with $A$ a bounded nonnegative function of $(\sigma_i, V_i)_{i < j}$ and $g$ a bounded nonnegative function of $(\sigma, V)$.
We obtain that the pairs $(\sigma_j, V_j)$ for $j \ge 0$ are independent, and that they all have the law of $(\sigma, V)$ under $Q^{\otimes \N}$.

\emph{Step 3: an e-variable of $N$ observations.}
For $m \ge 1$ and $N \ge 0$, let
\[
  Z = \frac12 + \frac12 \ind\{T_m \le N\} \prod_{i < m} V_i.
\]
Since the product is $\cF_{T_m}$-measurable, the variable $Z$ is $\cF_N$-measurable.
Hence $Z = Z_N(X_1, \dots, X_N)$ for a measurable function $Z_N$ on $\cX^N$.
By Step 2, $\E_{P^{\otimes N}}[Z_N] = \E_P[Z] \le 1$ for all $P \in \cP$.
Hence $Z_N$ is an e-variable of $\cP^{\otimes N}$, and $\E_Q[\log Z] \le a_N$.
On the other hand, we have $Z \ge \frac12 \prod_{i < m} V_i$ on the event $\{T_m \le N\}$, and $Z = \frac12$ elsewhere.
Since $(\log V_i) \wedge c$ is at most $\log V_i$ and at most $C$, we obtain
\[
  \log Z \ge -\log 2 + \sum_{i < m} (\log V_i) \wedge c - m C \ind\{T_m > N\}.
\]
We take expectations under $Q$, and Step 2 gives
\[
  a_N \ge m \ell - \log 2 - m C \, Q^{\otimes \N}(T_m > N).
\]

\emph{Step 4: Chebyshev's inequality.}
We fix $\varepsilon > 0$.
If $x = 0$, then $\sigma = 0$ almost surely, and we let $N_m = 0$.
Otherwise, we let $N_m = \lceil m (x + \varepsilon) \rceil$.
The time $T_m$ is the sum of the $m$ independent copies $\sigma_0, \dots, \sigma_{m-1}$ of $\sigma$, which takes values in $[0, k]$.
Hence $\E_Q[T_m] = m x$ and $\Var_Q(T_m) = m \Var_Q(\sigma) \le m k^2$.
If $x > 0$, Chebyshev's inequality gives
\[
  Q^{\otimes \N}(T_m > N_m) \le Q^{\otimes \N}(T_m - m x > m \varepsilon) \le \frac{k^2}{m \varepsilon^2}.
\]
If $x = 0$, then $T_m = 0$ almost surely, and $Q^{\otimes \N}(T_m > N_m) = 0$.
With Step 3, we obtain in both cases that $m \ell - \log 2 - C k^2 / \varepsilon^2 \le a_{N_m}$.
If $x = 0$, then $a_{N_m} = a_0 = 0$, since the e-variables of $\cP^{\otimes 0}$ are the constants at most $1$.
If $x > 0$, then $a_{N_m} \le N_m d_\star \le (m (x + \varepsilon) + 1) d_\star$.
We divide by $m$ and let $m \to \infty$.
We obtain $\ell \le 0$ if $x = 0$, and $\ell \le (x + \varepsilon) d_\star$ if $x > 0$.
Letting $\varepsilon \to 0$, we obtain $\ell \le d_\star x$ in both cases, and thus $\ell \le B$.

\emph{Step 5: the limits in $k$, $\delta$ and $c$.}
We now write $V^{(k)}$ for the variable $V$ of Step 1, and we have shown that $\E_Q[(\log V^{(k)}) \wedge c] \le B$ for all $k \ge 1$.
Since $\tau$ is finite almost surely, we have $V^{(k)} = (1 - \delta) W_\tau + \delta$ for all $k \ge \tau$.
The variables $(\log V^{(k)}) \wedge c$ take values in $[-C, C]$, and the dominated convergence theorem gives
\[
  \E_Q\bigl[(\log((1 - \delta) W_\tau + \delta)) \wedge c\bigr] \le B.
\]
Since $(1 - \delta) W_\tau + \delta \ge (1 - \delta) W_\tau$ and $\log(1 - \delta) < 0$, we have
\[
  (\log W_\tau) \wedge c \le \bigl(\log((1 - \delta) W_\tau + \delta)\bigr) \wedge c - \log(1 - \delta).
\]
The variable $(\log W_\tau) \wedge c$ is at most $c$, hence its expectation is defined in $[-\infty, c]$, and we obtain $\E_Q[(\log W_\tau) \wedge c] \le B - \log(1 - \delta)$.
We let $\delta \to 0$, and we obtain $\E_Q[(\log W_\tau) \wedge c] \le B$ for all $c \in \R$.
If the negative part of $\log W_\tau$ is not integrable, then $\E_Q[\log W_\tau] = -\infty$ and the inequality holds.
Otherwise, as $c \to \infty$, the variables $(\log W_\tau) \wedge c$ increase to $\log W_\tau$, and they are bounded from below by $-(\log W_\tau)^-$ for $c \ge 0$.
By monotone convergence, $\E_Q[\log W_\tau] \le B = d_\star \, \E_Q[\tau]$.
The argument uses the hypothesis $\E_Q[\tau] < \infty$ only through the fact that $\tau$ is finite almost surely.
\end{proof}

We first prove \cref{rate-as-upper}, with a covering argument and the ergodicity of the shift.
We then deduce \cref{rate-as-numeraire} from it, and we compare the numeraires with products over blocks for the lower bound.

\begin{proof}[Proof of \cref{rate-as-upper}]
If $d_\star = \infty$, there is nothing to prove, and we assume that $d_\star < \infty$.

\emph{Step 1: the covering argument.}
We first prove the following claim.
For all $n \ge 1$, let $G_n$ be an e-variable of $\cP^{\otimes n}$, and let $L'$ be a real number such that, almost surely, $G_n(X_1, \dots, X_n) \ge e^{n L'}$ for infinitely many $n$.
Then $L' \le d_\star$.

Since $d_\star \ge 0$, we can assume that $L' > 0$.
We fix $\varepsilon \in (0, L']$ and an integer $k_0 \ge 1$ such that $\log(k(k+1)) \le \varepsilon k$ for all $k \ge k_0$.
For $k \ge 1$, let $w_k = 1/(k(k+1))$, which satisfy $\sum_{k \ge 1} w_k = 1$.
We define functions $V_N$ on $\cX^N$ by $V_0 = 1$ and, for $N \ge 1$,
\[
  V_N(x_1, \dots, x_N) = \frac12 V_{N-1}(x_2, \dots, x_N) + \frac12 \sum_{k=1}^{N} w_k \, G_k(x_1, \dots, x_k) \, V_{N-k}(x_{k+1}, \dots, x_N).
\]
At the first position, $V_N$ mixes skipping one observation and taking a block of length $k$, and it continues on the remaining observations.
By induction on $N$, $V_N$ is an e-variable of $\cP^{\otimes N}$.
Indeed, under $P^{\otimes N}$, the first $k$ observations are independent of the others, and the induction hypothesis gives $\E_{P^{\otimes N}}[V_N] \le \frac12 + \frac12 \sum_{k \ge 1} w_k = 1$.
As a consequence, $\E_{Q^{\otimes N}}[\log V_N] \le a_N \le N d_\star$ for all $N \ge 1$.
Since $V_N \ge \frac12 V_{N-1}(x_2, \dots, x_N)$, we also have $V_N \ge 2^{-N}$ by induction.

We now bound $V_N$ from below along the sample.
For $K \ge k_0$, let $\Gamma_K$ be the set of the sequences $x \in \cX^{\N}$ such that $G_k(x_1, \dots, x_k) \ge e^{k L'}$ for some $k$ with $k_0 \le k \le K$.
For $x \in \cX^{\N}$, let $S_N(x)$ be the number of $s < N$ such that $\theta^s x \notin \Gamma_K$.
We show by induction on $N$ that, for all $x \in \cX^{\N}$,
\[
  \log V_N(x_1, \dots, x_N) \ge (L' - \varepsilon)\bigl(N - K - S_N(x)\bigr) - \Bigl(\frac{N}{k_0} + K + S_N(x)\Bigr) \log 2.
\]
If $N \le K$, the right-hand side is at most $-K \log 2 \le -N \log 2$, and the bound follows from $V_N \ge 2^{-N}$.
Let $N > K$.
If $x \in \Gamma_K$, we take $k$ as in the definition of $\Gamma_K$, and we note that $k \le K < N$.
Since $\log w_k \ge -\varepsilon k$ and $G_k(x_1, \dots, x_k) \ge e^{k L'}$, the term of the block of length $k$ in the definition of $V_N$ gives
\[
  \log V_N(x_1, \dots, x_N) \ge -\log 2 + k (L' - \varepsilon) + \log V_{N-k}(x_{k+1}, \dots, x_N).
\]
The bound then follows from the induction hypothesis at $\theta^k x$, since $S_{N-k}(\theta^k x) \le S_N(x)$, $L' - \varepsilon \ge 0$ and $k / k_0 \ge 1$.
If $x \notin \Gamma_K$, the first term in the definition of $V_N$ gives $\log V_N(x_1, \dots, x_N) \ge -\log 2 + \log V_{N-1}(x_2, \dots, x_N)$.
The bound then follows from the induction hypothesis at $\theta x$, since $S_N(x) = S_{N-1}(\theta x) + 1$.

We now take expectations.
Since the shift preserves $Q^{\otimes \N}$, we have $\E_Q[S_N(X)] = N q_K$, where $q_K = Q^{\otimes \N}(X \notin \Gamma_K)$.
We integrate the last bound under $Q$, and we use $\E_{Q^{\otimes N}}[\log V_N] \le N d_\star$.
We obtain
\[
  N d_\star \ge (L' - \varepsilon)(N - K - N q_K) - \Bigl(\frac{N}{k_0} + K + N q_K\Bigr) \log 2.
\]
We divide by $N$ and let $N \to \infty$, which gives $d_\star \ge (L' - \varepsilon)(1 - q_K) - (1/k_0 + q_K) \log 2$.
As $K \to \infty$, the events $\{X \notin \Gamma_K\}$ decrease to the event that $G_k(X_1, \dots, X_k) < e^{k L'}$ for all $k \ge k_0$.
That event has probability zero by assumption, hence $q_K \to 0$, and $d_\star \ge L' - \varepsilon - (\log 2)/k_0$.
Since $k_0$ can be taken arbitrarily large and then $\varepsilon$ arbitrarily small, we obtain $L' \le d_\star$, which proves the claim.

\emph{Step 2: the zero-one law.}
Let $L > d_\star$ be real.
Let $B$ be the event that $M_n(X_1, \dots, X_n) \ge e^{n L}$ for infinitely many $n$.
We show that $Q^{\otimes \N}(B) = 0$.
Let $U = \bigcup_{s \ge 0} \theta^{-s}(B)$ be the event that $\theta^s X \in B$ for some $s \ge 0$.
Then $\theta^{-1}(U) \subseteq U$, and the two events have the same probability since the shift preserves $Q^{\otimes \N}$.
Hence they are equal up to a null set.
The shift is ergodic under the i.i.d.\ law $Q^{\otimes \N}$, hence $Q^{\otimes \N}(U) \in \{0, 1\}$.
If $Q^{\otimes \N}(U) = 0$, then $Q^{\otimes \N}(B) = 0$ since $B \subseteq U$.
We suppose that $Q^{\otimes \N}(U) = 1$, and we derive a contradiction.
Let $L' = (d_\star + L)/2$, and for $n \ge 1$, let
\[
  G_n(x_1, \dots, x_n) = \sum_{s < n} 2^{-(s+1)} M_{n-s}(x_{s+1}, \dots, x_n)
\]
be the mixture over $s$ of the e-variables $M_{n-s}$ read on the observations after the first $s$.
Since $\sum_{s \ge 0} 2^{-(s+1)} = 1$, the function $G_n$ is an e-variable of $\cP^{\otimes n}$.
Let $s \ge 0$.
On the event $\theta^{-s}(B)$, we have $M_m(X_{s+1}, \dots, X_{s+m}) \ge e^{m L}$ for infinitely many $m$, and for such $m$,
\[
  G_{s+m}(X_1, \dots, X_{s+m}) \ge 2^{-(s+1)} e^{m L}.
\]
Since $L > L'$, the right-hand side is at least $e^{(s+m) L'}$ for all large $m$.
Hence, almost surely, $G_n(X_1, \dots, X_n) \ge e^{n L'}$ for infinitely many $n$, and Step 1 gives $L' \le d_\star$.
This contradicts $L' > d_\star$, and we obtain $Q^{\otimes \N}(B) = 0$.
As a consequence, almost surely, $\frac1n \log M_n(X_1, \dots, X_n) < L$ for all large $n$.
Taking $L$ in a sequence that decreases to $d_\star$, we obtain the theorem.

\emph{Step 3: e-processes.}
For an e-process $W$ for the i.i.d.\ null, $W_n$ is $\cF_n$-measurable, hence $W_n = M_n(X_1, \dots, X_n)$ for a measurable function $M_n$ on $\cX^n$.
Since $\E_{P^{\otimes n}}[M_n] = \E_P[W_n] \le 1$ for all $P \in \cP$, the function $M_n$ is an e-variable of $\cP^{\otimes n}$.
\end{proof}

\begin{proof}[Proof of \cref{rate-as-numeraire}]
For $n \ge 1$, let $\Lambda_n = \log E^\star_n(X_1, \dots, X_n)$.
Since $E^\star_n$ is an e-variable of $\cP^{\otimes n}$, \cref{rate-as-upper} gives $\limsup_n \Lambda_n / n \le d_\star$ almost surely.
It remains to show that $\liminf_n \Lambda_n / n \ge d_\star$ almost surely.

\emph{Step 1: comparison with the numeraire.}
For all $n \ge 1$, let $G_n$ be an e-variable of $\cP^{\otimes n}$, and let $\varepsilon > 0$.
We show that, almost surely, $\log G_n(X_1, \dots, X_n) \le \Lambda_n + n \varepsilon$ for all large $n$.
By the definition of the numeraire (\cref{defs-numeraire}), $\E_{Q^{\otimes n}}[G_n / E^\star_n] \le 1$.
By Markov's inequality, $Q^{\otimes n}(G_n / E^\star_n \ge e^{n \varepsilon}) \le e^{-n \varepsilon}$, which is summable in $n$.
By the Borel--Cantelli lemma, almost surely, $G_n / E^\star_n < e^{n \varepsilon}$ at $(X_1, \dots, X_n)$ for all large $n$.
At such an $n$, the claimed inequality is clear if $E^\star_n = \infty$, and it follows from $G_n < e^{n \varepsilon} E^\star_n$ if $0 < E^\star_n < \infty$.
If $E^\star_n = 0$, then $G_n = 0$ by the convention $x / 0 = \infty$ for $x > 0$, and $\log G_n = -\infty$.
This is the argument of \citet[Theorem~5]{algoet1988asymptotic}.

\emph{Step 2: products over blocks.}
Let $L' < d_\star$ be real.
By the definition of $d_\star$, there exists $m \ge 1$ such that $a_m > m L'$.
The numeraire $E^\star_m$ attains the supremum in the definition of $a_m$, by the results quoted after \cref{defs-numeraire}, hence $\E_{Q^{\otimes m}}[\log E^\star_m] > m L'$.
In particular, the negative part of $\log E^\star_m$ is $Q^{\otimes m}$-integrable, and $E^\star_m > 0$ holds $Q^{\otimes m}$-almost surely.
By monotone convergence, there exists $c \in \R$ such that $\E_{Q^{\otimes m}}[(\log E^\star_m) \wedge c] > m L'$.
Let $G_n(x_1, \dots, x_n) = \prod_{j < \lfloor n/m \rfloor} E^\star_m(x_{jm+1}, \dots, x_{jm+m})$ be the product of $E^\star_m$ over the complete blocks of length $m$.
The blocks are independent under $P^{\otimes n}$, hence $G_n$ is an e-variable of $\cP^{\otimes n}$.
Under $Q^{\otimes \N}$, the variables $Y_j = (\log E^\star_m(X_{jm+1}, \dots, X_{jm+m})) \wedge c$ for $j \ge 0$ are independent and integrable, with the law of $(\log E^\star_m) \wedge c$ under $Q^{\otimes m}$.
Almost surely, all the factors of $G_n$ are positive, hence $\log G_n(X_1, \dots, X_n) \ge \sum_{j < \lfloor n/m \rfloor} Y_j$.
By the strong law of large numbers, $\frac1n \sum_{j < \lfloor n/m \rfloor} Y_j$ tends almost surely to $\frac1m \E_{Q^{\otimes m}}[(\log E^\star_m) \wedge c] > L'$.
As a consequence, almost surely, $\log G_n(X_1, \dots, X_n) \ge n L'$ for all large $n$.

\emph{Step 3: conclusion.}
Let $L < L' < d_\star$ be real numbers, and let $G_n$ be the e-variables of Step 2 for $L'$.
By Step 1 with $\varepsilon = L' - L$, almost surely, $\Lambda_n \ge \log G_n(X_1, \dots, X_n) - n (L' - L) \ge n L$ for all large $n$.
Hence $\liminf_n \Lambda_n / n \ge L$ almost surely.
Taking $L$ in a sequence that increases to $d_\star$, we obtain $\liminf_n \Lambda_n / n \ge d_\star$ almost surely, also when $d_\star = \infty$.
Together with the upper bound, this proves that $\Lambda_n / n \to d_\star$ almost surely.
\end{proof}

We deduce Stein's lemma from the two almost sure statements, which we apply to the numeraires and to the indicators of tests.

\begin{proof}[Proof of \cref{rate-stein}]
We fix $\beta \in (0, 1)$, and we write $\alpha^\star_n = \alpha^\star_n(\beta)$.

\emph{Achievability.}
Let $r < d_\star$ be real, and let $C_n = \{E^\star_n \ge e^{nr}\} \subseteq \cX^n$.
For all $P \in \cP$, Markov's inequality gives $P^{\otimes n}(C_n) \le e^{-nr} \E_{P^{\otimes n}}[E^\star_n] \le e^{-nr}$.
Since $r < d_\star$, \cref{rate-as-numeraire} shows that, almost surely, $(X_1, \dots, X_n) \in C_n$ for all large $n$, hence $Q^{\otimes n}(C_n) \to 1$ by dominated convergence.
Since $\beta < 1$, we have $Q^{\otimes n}(C_n) \ge \beta$ for all large $n$, and then $\alpha^\star_n \le e^{-nr}$, that is, $-\frac1n \log \alpha^\star_n \ge r$.
Hence $\liminf_n -\frac1n \log \alpha^\star_n \ge r$ for all real $r < d_\star$, and this liminf is at least $d_\star$.
This proves the theorem when $d_\star = \infty$.

\emph{The strong converse.}
We assume $d_\star < \infty$, and we let $r > d_\star$ be real.
For all $n \ge 1$, if there exists a measurable set $C \subseteq \cX^n$ such that $Q^{\otimes n}(C) \ge \beta$ and $\sup_{P \in \cP} P^{\otimes n}(C) \le e^{-nr}$, we let $C_n$ be such a set, and otherwise we let $C_n = \emptyset$.
In both cases, $M_n = e^{nr} \ind_{C_n}$ is an e-variable of $\cP^{\otimes n}$.
On the event $\{(X_1, \dots, X_n) \in C_n\}$, we have $\frac1n \log M_n(X_1, \dots, X_n) = r > d_\star$.
By \cref{rate-as-upper}, almost surely, this event occurs only for finitely many $n$, hence $Q^{\otimes n}(C_n) \to 0$ by dominated convergence.
Since $\beta > 0$, we have $Q^{\otimes n}(C_n) < \beta$ for all large $n$, and then no set of power at least $\beta$ has size at most $e^{-nr}$.
For those $n$, we obtain $\alpha^\star_n \ge e^{-nr}$, that is, $-\frac1n \log \alpha^\star_n \le r$.
Hence $\limsup_n -\frac1n \log \alpha^\star_n \le r$ for all real $r > d_\star$, which concludes the proof.
This part of the proof uses only $\beta > 0$, and the first part only $\beta < 1$.
\end{proof}

\subsection{When the game has a value}

The proof of the variational formula is a Sanov-type argument for one observation, which we then apply to blocks of observations.
We use the formula of Donsker and Varadhan in the following form.
For a probability measure $S$ and a finite measure $M$ on a measurable space $\cY$,
\[
  \KL(S, M) = \sup_f \Bigl\{\int f\,\dd S - \log \int e^f\,\dd M\Bigr\} = \sup_f \Bigl\{\int f\,\dd S - \int e^f\,\dd M + 1\Bigr\},
\]
where the suprema are over the bounded measurable functions $f$, and the equalities hold also when $\KL(S, M) = \infty$.
For a probability measure $M$, the first equality is the formula of Donsker and Varadhan.
For a finite measure $M \ne 0$, both sides of the first equality increase by $\log M(\cY)$ when we replace $M$ by $M / M(\cY)$, and for $M = 0$, all the expressions are infinite.
The second equality holds since, for a bounded measurable $f$, the supremum over $c \in \R$ of $\int (f + c)\,\dd S - \int e^{f + c}\,\dd M + 1$ is $\int f\,\dd S - \log \int e^f\,\dd M$.
We also use the inequality of Donsker and Varadhan, $\E_S[\log E] \le \KL(S, M)$ for a measurable $E \ge 0$ such that $\int E\,\dd M \le 1$.
It follows from the first form applied to the truncations of $\log E$ to $[-N, N]$, by monotone convergence as $N \to \infty$.

\begin{proof}[Proof of \cref{rate-and-entropy-variational}]
We first deduce two properties of the relative entropy from the formula of Donsker and Varadhan.
First, $\KL(\,\cdot\,, M)$ is convex, as a supremum of affine functions.
Second, the relative entropy to a product law is superadditive over the coordinates.
That is, if $R$ is a law on $\cY^m$ with marginals $R_1, \dots, R_m$ and $M$ is a law on $\cY$, then $\KL(R, M^{\otimes m}) \ge \sum_{j \le m} \KL(R_j, M)$.
Indeed, for bounded measurable functions $f_1, \dots, f_m$ on $\cY$, we apply the formula to $F(y) = \sum_{j} f_j(y_j)$, for which $\log \int e^F\,\dd M^{\otimes m} = \sum_{j} \log \int e^{f_j}\,\dd M$.
We then take the supremum over each $f_j$ separately.

We prove the first two inequalities of item 3 for any null and any alternative, and we then apply them to blocks of $n$ observations.

\emph{The inequality $a_1 \le \Phi_1^\tau(Q)$.}
For $X \in \cB_1$, let $c(X) = \sup_{P \in \cP} \E_P[X] \in (0, \infty)$.
Then $X / c(X)$ is an e-variable of $\cP$ with values in a compact subinterval of $(0, \infty)$.
Its expected logarithm under $Q$ is $\inf_{P \in \cP} v_1(X, P)$.
By the first equality of \cref{rate-and-entropy-game}, $a_1$ is thus the supremum of $\E_Q[\log E]$ over the e-variables $E$ of $\cP$ with values in a compact subinterval of $(0, \infty)$.
Let $E$ be such an e-variable and let $\varepsilon > 0$.
The function $f = \log E$ is bounded and measurable, hence $U = \{R : \lvert \int f\,\dd R - \E_Q[f] \rvert \le \varepsilon\}$ is a basic neighborhood of $Q$.
For $R \in U$ and $P \in \cP$, the formula of Donsker and Varadhan gives
\[
  \E_Q[\log E] - \varepsilon \le \int f\,\dd R \le \KL(R, P) + \log \int E\,\dd P \le \KL(R, P),
\]
since $\int E\,\dd P \le 1$.
We take the infimum over $P \in \cP$ and $R \in U$, which gives $\Phi_1^\tau(Q) \ge \inf_{R \in U} \Phi_1(R) \ge \E_Q[\log E] - \varepsilon$.
We conclude by letting $\varepsilon \to 0$ and by taking the supremum over $E$.

\emph{The inequality $\Phi_1^\tau(Q) \le d_\star$.}
Since any neighborhood of $Q$ contains a basic neighborhood, it suffices to show that $r \le d_\star$, where $r = \inf_{R \in U} \KLinf(R, \cP)$ and $U$ is any basic neighborhood of $Q$.
Let $f_1, \dots, f_k$ and $\varepsilon > 0$ be the bounded measurable functions and the tolerance that define $U$.
Since $d_\star \ge 0$, we may assume that $r > 0$.
Let $c$ be a real number such that $0 < c < r$, and let $m \ge 1$.
We consider the event that the empirical law of $m$ observations lies in $U$,
\[
  A = \Bigl\{x \in \cX^m : \Bigl\lvert \frac1m \sum_{j \le m} f_i(x_j) - \int f_i\,\dd Q \Bigr\rvert \le \varepsilon \text{ for } i = 1, \dots, k\Bigr\}.
\]
Let $P \in \cP$.
We first show that $p = P^{\otimes m}(A) \le e^{-mc}$, and we may assume that $p > 0$.
Let $\tilde P$ be the law $P^{\otimes m}$ conditioned on $A$, let $\tilde P_j$ be its marginal on the coordinate $j$, and let $\bar R = \frac1m \sum_{j \le m} \tilde P_j$.
For all $i$, we have $\int f_i\,\dd\bar R = \int \frac1m \sum_{j} f_i(x_j)\,\tilde P(\dd x)$.
The integrand is within $\varepsilon$ of $\int f_i\,\dd Q$ on $A$, which carries $\tilde P$, hence $\bar R \in U$ and $\KL(\bar R, P) \ge \KLinf(\bar R, \cP) \ge r > c$.
The density of $\tilde P$ with respect to $P^{\otimes m}$ is $\ind_A / p$.
By superadditivity and then convexity, we obtain
\[
  \log\frac1p = \KL(\tilde P, P^{\otimes m}) \ge \sum_{j \le m} \KL(\tilde P_j, P) \ge m\,\KL(\bar R, P) \ge m\,c.
\]
That bound holds for all $P \in \cP$, hence $E = \frac12 + \frac12 e^{mc}\,\ind_A$ is an e-variable of $\cP^{\otimes m}$.
Its logarithm is at least $mc - \log 2$ on $A$ and at least $-\log 2$ elsewhere, hence $a_m \ge \E_{Q^{\otimes m}}[\log E] \ge mc\,Q^{\otimes m}(A) - \log 2$.
We now bound $Q^{\otimes m}(A)$ from below.
Under $Q^{\otimes m}$, the average $\frac1m \sum_{j} f_i(x_j)$ has mean $\int f_i\,\dd Q$ and variance $\Var_Q(f_i)/m$, where $\Var_Q(f_i)$ is the variance of $f_i$ under $Q$.
By Chebyshev's inequality and a union bound over $i$, we obtain $Q^{\otimes m}(\cX^m \setminus A) \le D/m$, with $D = \sum_{i \le k} \Var_Q(f_i)/\varepsilon^2$.
Since $d_\star \ge a_m/m$ by definition, we obtain
\[
  d_\star \ge \frac{a_m}{m} \ge c\,\Bigl(1 - \frac{D}{m}\Bigr) - \frac{\log 2}{m}.
\]
We let $m \to \infty$, which gives $c \le d_\star$.
Taking the supremum over the real numbers $c$ such that $0 < c < r$, we obtain $r \le d_\star$, also when $r = \infty$.

\emph{Item 1, by blocks.}
Let $n \ge 1$.
We apply the two previous inequalities to the observations in $\cX^n$, with the null $\cP^{\otimes n}$ and the alternative $Q^{\otimes n}$.
By definition, $a_1(Q^{\otimes n}, \cP^{\otimes n}) = a_n$.
The neighborhood envelope of that problem at $Q^{\otimes n}$ is $\Phi_n^\tau(Q^{\otimes n})$, since $\KLinf(S, \cP^{\otimes n}) = \Phi_n(S)$ for all laws $S$ on $\cX^n$.
We obtain $a_n \le \Phi_n^\tau(Q^{\otimes n}) \le d_\star(Q^{\otimes n}, \cP^{\otimes n})$.
For $m \ge 1$, we identify $(\cX^n)^m$ with $\cX^{nm}$, so that $(P^{\otimes n})^{\otimes m} = P^{\otimes nm}$ for all $P$ and $(Q^{\otimes n})^{\otimes m} = Q^{\otimes nm}$.
Hence $a_m(Q^{\otimes n}, \cP^{\otimes n}) = a_{nm}(Q, \cP) \le nm\,d_\star$ for all $m \ge 1$, and $d_\star(Q^{\otimes n}, \cP^{\otimes n}) \le n\,d_\star$.
This proves item 1.

\emph{Items 2 and 3.}
By item 1, $a_n / n \le \Phi_n^\tau(Q^{\otimes n}) / n \le d_\star$ for all $n \ge 1$.
Since $a_n / n$ converges to $d_\star = \sup_{n \ge 1} a_n / n$ (\cref{rate-superadditive}), the sequence $\Phi_n^\tau(Q^{\otimes n}) / n$ converges to $d_\star$, and its supremum is $d_\star$.
This is item 2.
The first two inequalities of item 3 are those of the first two steps, and the last one is part of \cref{rate-chain}.
\end{proof}

On a finite alphabet, we check the hypothesis of \cref{rate-and-entropy-semicontinuity}.
In the proof, $h(\delta) = -\delta\log\delta - (1 - \delta)\log(1 - \delta)$ is the binary entropy, for $\delta \in (0, 1)$.

\begin{proof}[Proof of \cref{rate-and-entropy-finite}]
\emph{A domination inequality.}
Let $Q$, $R$ and $P$ be probability measures on any measurable space and let $\delta \in (0, 1)$ be such that $(1 - \delta)\,Q(A) \le R(A)$ for all measurable $A$.
We show that
\[
  \KL(R, P) \ge (1 - \delta)\,\KL(Q, P) - h(\delta).
\]
We use the second form of the formula of Donsker and Varadhan.
Let $f$ be a bounded measurable function, and let $g = \log(\delta + (1 - \delta)\,e^f)$, which is also bounded and measurable.
Since $e^g - 1 = (1 - \delta)(e^f - 1)$ and $P$ has mass one, we have $\int e^g\,\dd P - 1 = (1 - \delta)\bigl(\int e^f\,\dd P - 1\bigr)$.
Furthermore, $g \ge \log\delta$ and $g \ge \log(1 - \delta) + f$ pointwise.
The function $g - \log\delta$ is nonnegative and $(1 - \delta)\,Q \le R$, hence
\[
  \int (g - \log\delta)\,\dd R \ge (1 - \delta) \int (g - \log\delta)\,\dd Q \ge (1 - \delta) \Bigl(\log\frac{1 - \delta}{\delta} + \int f\,\dd Q\Bigr).
\]
Rearranging, we obtain $\int g\,\dd R \ge (1 - \delta) \int f\,\dd Q - h(\delta)$.
We test the formula for $\KL(R, P)$ at $g$, which gives
\[
  \KL(R, P) \ge \int g\,\dd R - \int e^g\,\dd P + 1 \ge (1 - \delta) \Bigl(\int f\,\dd Q - \int e^f\,\dd P + 1\Bigr) - h(\delta).
\]
We take the supremum over $f$, and the formula for $\KL(Q, P)$ gives the inequality, also when $\KL(Q, P) = \infty$.

\emph{The hypothesis of \cref{rate-and-entropy-semicontinuity}.}
Let $c < \KLinf(Q, \cP)$ be a real number.
If $c \le 0$, the hypothesis holds with any test functions and any tolerance, since $\KLinf(R, \cP) \ge 0$ for all probability measures $R$.
Otherwise, let $b$ be real with $c < b < \KLinf(Q, \cP)$.
Since $h(\delta) \to 0$ as $\delta \to 0$, there exists $\delta \in (0, 1)$ such that $(1 - \delta)\,b - h(\delta) > c$.
We take as test functions the functions $\ind_A / Q(A)$ for the finitely many $A \in \cA$ such that $Q(A) > 0$, and we take $\varepsilon = \delta$.
Let $R$ be a probability measure such that $\lvert R(A) - Q(A) \rvert \le \delta\,Q(A)$ for all $A \in \cA$ with $Q(A) > 0$.
For these sets, $R(A) \ge (1 - \delta)\,Q(A)$, and that inequality is trivial when $Q(A) = 0$.
By the domination inequality, for all $P \in \cP$,
\[
  \KL(R, P) \ge (1 - \delta)\,\KL(Q, P) - h(\delta) \ge (1 - \delta)\,b - h(\delta) > c,
\]
also when $\KL(Q, P) = \infty$.
Taking the infimum over $P \in \cP$, we obtain $\KLinf(R, \cP) \ge c$.
This is the hypothesis of \cref{rate-and-entropy-semicontinuity}, and that theorem gives $d_\star(Q, \cP) = \KLinf(Q, \cP)$.
\end{proof}

We first build the set $Y$, and we prove a theorem of the alternative for functions that admit no arbitrage on it.
We then build members of $\cP_g$ whose relative entropy from $Q$ is close to $a_1$, and we finally show that the supremum is finite and attained.

\begin{proof}[Proof of \cref{betting-dual}]
We write $g(x) = (g_1(x), \dots, g_d(x)) \in \R^d$, and $e_1, \dots, e_d$ for the standard basis of $\R^d$.
Let $h = \sum_i \log(1 + |g_i|)$, which satisfies $\E_Q[h] < \infty$ by the hypothesis, because $\log(1 + |y|) \le \log 2 + \log^+|y|$ for all $y \in \R$.

\emph{Step 1: an integrable bound.}
For $c, y, y_1, \dots, y_d \ge 0$, we have $\log(1 + c y) \le \log(1 + c) + \log(1 + y)$ and $\log(1 + \sum_i y_i) \le \sum_i \log(1 + y_i)$, as we see by expanding the products $(1 + c)(1 + y)$ and $\prod_i (1 + y_i)$.
For $\pi \in \R_+^d$, we have $E_\pi \le 1 + (\sum_i \pi_i) \sum_j |g_j|$, and these two inequalities give $(\log E_\pi)^+ \le \log(1 + \sum_i \pi_i) + h$.
As a consequence, $(\log E_\pi)^+$ is $Q$-integrable, and $\E_Q[\log E_\pi] < \infty$ for all $\pi \in \R_+^d$.

\emph{Step 2: the case $Q \not\ll \cP_g$.}
In that case, \cref{betting-bets-suffice} shows that the supremum and $\KLinf(Q, \cP_g)$ are both equal to $+\infty$.
By Step 1, no $\pi \in \Pi$ satisfies $\E_Q[\log E_\pi] = +\infty$, hence the supremum is not attained.
In the rest of the proof, we assume that $Q \ll \cP_g$.

\emph{Step 3: a set that carries the null and $Q$.}
We construct a measurable set $Y$ such that $\mu(\cX \setminus Y) = 0$ for all $\mu \in \cP_g$, $Q(\cX \setminus Y) = 0$, and $g_1, \dots, g_d$ admit no arbitrage on $Y$.
We start from $Y = \cX$, which has the first two properties.
Suppose that $Y$ has the first two properties, and that some $\lambda \in \R_+^d$ satisfies $\lambda \cdot g \ge 0$ on $Y$ and $\lambda \cdot g(x_0) > 0$ for some $x_0 \in Y$.
We consider the measurable set $D = Y \cap \{\lambda \cdot g > 0\}$.
For $\mu \in \cP_g$, the function $\lambda \cdot g$ is $\mu$-integrable and $\mu$-almost surely nonnegative, with $\int \lambda \cdot g \,\dd\mu \le 0$, hence $\mu(D) = 0$.
The set $D$ is thus polar, and $Q(D) = 0$ since $Q \ll \cP_g$.
We replace $Y$ by $Y \setminus D$, which still has the first two properties.
The linear span of the vectors $g(x)$ for $x \in Y \setminus D$ lies in the hyperplane orthogonal to $\lambda$, which does not contain $g(x_0)$.
Its dimension is thus smaller than the dimension of the span of the vectors $g(x)$ for $x \in Y$.
As a consequence, the procedure stops after at most $d$ steps, at a set $Y$ with the three properties, which is nonempty because $Q(Y) = 1$.

\emph{Step 4: a theorem of the alternative.}
In this step, $u_1, \dots, u_d$ are real functions on $\cX$ that admit no arbitrage on the set $Y$ of Step 3, and we write $u = (u_1, \dots, u_d)$.
We say that $\pi \in \R_+^d$ is \emph{non-redundant} if the only $\lambda \in \R_+^d$ such that $\supp(\lambda) \subseteq \supp(\pi)$ and $\lambda \cdot u = 0$ on $Y$ is $\lambda = 0$, and that $\pi$ is \emph{redundant} otherwise.
This is the notion of \citet{larsson2026testing}, with ``on $Y$'' in place of ``quasi-surely''.
We denote by $N$ the set of the non-redundant weights, and we prove three facts.

\emph{(a)} For all $\pi \in \R_+^d$, there exists $\pi' \in N$ such that $\pi' \cdot u = \pi \cdot u$ on $Y$, as in \citet[Lemma 3.2]{larsson2026testing}.
Indeed, let $\pi$ be redundant, and let $\lambda \ne 0$ be as in the definition.
With $t = \min\{\pi_i / \lambda_i : \lambda_i > 0\}$, the weights $\pi - t\lambda$ belong to $\R_+^d$, their support is strictly smaller than that of $\pi$, and $(\pi - t\lambda) \cdot u = \pi \cdot u$ on $Y$.
We conclude by induction on the size of the support.

\emph{(b)} There exist a finite set $F_0 \subseteq Y$ and $\eta > 0$ such that $\eta \sum_i \pi_i \le c$ for all $\pi \in N$ and $c \ge 0$ with $\pi \cdot u \ge -c$ on $F_0$, as in the proof of \citet[Lemma 7.2]{larsson2026testing}.
Indeed, $N$ is a cone.
It is closed, since $\pi \in \R_+^d$ belongs to $N$ if and only if, for all nonzero $\lambda \in \R_+^d$ such that $\lambda \cdot u = 0$ on $Y$, some $i$ with $\lambda_i > 0$ satisfies $\pi_i = 0$.
The set $S$ of the $\theta \in N$ such that $\sum_i \theta_i = 1$ is thus compact.
If $S$ is empty, then $N = \{0\}$, and any $F_0$ and $\eta$ are suitable.
Otherwise, let $\theta \in S$.
If $\theta \cdot u \ge 0$ on $Y$, then the absence of arbitrage gives $\theta \cdot u = 0$ on $Y$, and the definition of $N$ with $\lambda = \theta$ gives $\theta = 0$, which is absurd.
Hence the open sets $\{\theta \in \R^d : \theta \cdot u(x) < 0\}$, for $x \in Y$, cover $S$.
By compactness, there exists a finite set $F_0 \subseteq Y$ such that the sets with $x \in F_0$ cover $S$.
The continuous function $\theta \mapsto \min_{x \in F_0} \theta \cdot u(x)$ is then negative on the compact set $S$, and it is at most $-\eta$ on $S$ for some $\eta > 0$.
Let now $\pi \in N \setminus \{0\}$ and $c \ge 0$ be such that $\pi \cdot u \ge -c$ on $F_0$.
Since $\pi / \sum_i \pi_i$ belongs to $S$, some $x \in F_0$ satisfies $-c \le \pi \cdot u(x) \le -\eta \sum_i \pi_i$.

\emph{(c)} For all $x_0 \in Y$, there exist $x_1, \dots, x_n \in Y$ and $w_0, \dots, w_n \ge 0$ such that $w_0 > 0$, $\sum_k w_k = 1$ and $\sum_k w_k u_i(x_k) \le 0$ for all $i$.
That is, some finitely supported law on $Y$ charges $x_0$, and the functions $u_1, \dots, u_d$ have nonpositive means under it.
Let $x_1, \dots, x_n$ be the points of $F_0$, and let $C$ be the convex cone generated by the vectors $u(x_0), \dots, u(x_n)$ and $e_1, \dots, e_d$.
That cone is finitely generated, hence it is closed.
If $-u(x_0) \in C$, then there exist $v_0, \dots, v_n \ge 0$ and $z \in \R_+^d$ such that $u(x_0) + \sum_k v_k u(x_k) = -z$.
In that case, with $s = 1 + \sum_k v_k$, the weights $w_0 = (1 + v_0)/s$ and $w_k = v_k / s$ for $k \ge 1$ are suitable.
Suppose by contradiction that $-u(x_0) \notin C$.
Since $C$ is closed and convex, the separating hyperplane theorem gives $\pi \in \R^d$ and $t \in \R$ such that $-\pi \cdot u(x_0) < t \le \pi \cdot y$ for all $y \in C$.
Since $C$ is a cone that contains $0$, we have $t \le 0$ and $\pi \cdot y \ge 0$ for all $y \in C$, as otherwise $\pi \cdot (r y)$ would tend to $-\infty$ as $r \to \infty$.
The choices $y = e_i$ and $y = u(x_k)$ give $\pi \in \R_+^d$ and $\pi \cdot u \ge 0$ on $F_0$, and we have $\pi \cdot u(x_0) > -t \ge 0$.
Let $\pi' \in N$ be given by (a).
Then $\pi' \cdot u = \pi \cdot u \ge 0$ on $F_0$, and (b) with $c = 0$ gives $\pi' = 0$.
Hence $\pi \cdot u(x_0) = \pi' \cdot u(x_0) = 0$, which is a contradiction.

We now apply (c) to $u = g$, which admits no arbitrage on $Y$ by Step 3.
For $x_0 \in Y$, the law $\nu = \sum_k w_k \delta_{x_k}$ given by (c) integrates the constraints, with $\int g_i \,\dd\nu \le 0$ for all $i$, hence $\nu \in \cP_g$.
A measurable set that contains $x_0$ has $\nu$-measure at least $w_0 > 0$, hence it is not polar.
As a consequence, no polar set meets $Y$.
Since $\cX \setminus Y$ is polar, a measurable property thus holds quasi-surely if and only if it holds on $Y$.
In particular, $\Pi$ is the set of the $\pi \in \R_+^d$ such that $1 + \pi \cdot g \ge 0$ on $Y$.

\emph{Step 5: the damped and scaled projection.}
We now prove that $\KLinf(Q, \cP_g) \le a_1$, where $a_1 = a_1(Q, \cP_g)$.
If $a_1 = +\infty$, there is nothing to prove, and we thus assume that $a_1$ is finite in Steps 5 to 7.
Let $E^\star$ be a numeraire of $\cP_g$ against $Q$, which satisfies $\E_Q[\log E^\star] = a_1$ by the results quoted after \cref{defs-numeraire}.
Since the constant $1$ is an e-variable, we have $a_1 \ge 0$.
The value $a_1$ is finite, hence the conventions of \cref{sec:setting-evariables} imply that $\log E^\star$ is $Q$-integrable, and $0 < E^\star < \infty$ holds $Q$-almost surely.
The definition of the numeraire then gives $\int (F / E^\star)\,\dd Q \le 1$ for all $F \in \cE(\cP_g)$.
Let $\delta, \varepsilon \in (0, 1)$, and let $\mu$ be the measure with density $f = (1 - \varepsilon)/(E^\star(1 + \delta \sum_i |g_i|))$ with respect to $Q$.
It has the following four properties.
First, for all $F \in \cE(\cP_g)$, we have $\int F \,\dd\mu \le (1 - \varepsilon) \int (F / E^\star)\,\dd Q \le 1 - \varepsilon$.
In particular, since the constant $1$ is an e-variable, $\mu(\cX) \le 1 - \varepsilon$ and $\int (1/E^\star)\,\dd Q \le 1$.
Second, since $\delta |g_i| \le 1 + \delta \sum_j |g_j|$, we have $|g_i| f \le 1/(\delta E^\star)$, and thus $\int |g_i| \,\dd\mu \le 1/\delta$ for all $i$.
Third, $\mu(\cX \setminus Y) = 0$, since $\mu \ll Q$.
Fourth, $f$ is positive and finite $Q$-almost surely, hence $Q \ll \mu$ with $\dd Q/\dd\mu = 1/f$, and
\[
  \KL(Q, \mu) = \E_Q\Bigl[\log \frac{1}{f}\Bigr] = a_1 + \E_Q\Bigl[\log\Bigl(1 + \delta \sum_i |g_i|\Bigr)\Bigr] + \log\frac{1}{1 - \varepsilon}.
\]
The middle term is finite, since $0 \le \log(1 + \delta \sum_i |g_i|) \le h$.

\emph{Step 6: the shifted constraints admit no arbitrage on $Y$.}
Let $m = 1 - \mu(\cX) \ge \varepsilon$, let $b_i = \int g_i \,\dd\mu$ and $\tilde g_i = g_i + b_i / m$.
Let $\pi \in \R_+^d$ with $\pi \cdot \tilde g \ge 0$ on $Y$, and let $\sigma = \pi \cdot b / m$.
Suppose first that $\sigma > 0$.
Then $1 + (\pi / \sigma) \cdot g = (\pi \cdot \tilde g) / \sigma \ge 0$ on $Y$.
By Step 4, the weights $\pi / \sigma = m \pi / (\pi \cdot b)$ thus belong to $\Pi$, and $E_{\pi / \sigma}$ is an e-variable of $\cP_g$.
Since $E_{\pi/\sigma} = 1 + (\pi/\sigma) \cdot g$ on $Y$ and $\mu(\cX \setminus Y) = 0$, we obtain
\[
  \int E_{\pi/\sigma} \,\dd\mu = \mu(\cX) + \frac{\pi \cdot b}{\sigma} = \mu(\cX) + m = 1,
\]
which contradicts the first property of $\mu$.
Hence $\sigma \le 0$, and $\pi \cdot g \ge -\sigma \ge 0$ on $Y$.
The absence of arbitrage for $g_1, \dots, g_d$ on $Y$ then gives $\pi \cdot g = 0$ on $Y$.
We deduce that $\pi \cdot b = \int \pi \cdot g \,\dd\mu = 0$, hence $\sigma = 0$ and $\pi \cdot \tilde g = 0$ on $Y$.

\emph{Step 7: completion into a member of the null.}
By Step 6, we can apply (c) of Step 4 to $u = \tilde g$, at any point of $Y$.
We obtain $x_0, \dots, x_n \in Y$ and $w_0, \dots, w_n \ge 0$ with $\sum_k w_k = 1$ such that $\sum_k w_k \tilde g_i(x_k) \le 0$ for all $i$.
Let $\rho = \sum_k w_k \delta_{x_k}$, a finitely supported law on $Y$, and let $P = \mu + m \rho$.
The measure $P$ has mass $\mu(\cX) + m = 1$, and it integrates the constraints by the second property of $\mu$.
For all $i$, we have
\[
  \int g_i \,\dd P = b_i + m \sum_k w_k g_i(x_k) = m \sum_k w_k \tilde g_i(x_k) \le 0,
\]
hence $P \in \cP_g$.
Since $Q \ll \mu \le P$, the chain rule gives $\dd Q/\dd P = (\dd Q/\dd\mu)(\dd\mu/\dd P)$, with $\dd\mu/\dd P \le 1$.
Hence $\dd Q/\dd P \le \dd Q/\dd\mu$ holds $Q$-almost surely, and
\[
  \KLinf(Q, \cP_g) \le \KL(Q, P) \le \KL(Q, \mu) = a_1 + \E_Q\Bigl[\log\Bigl(1 + \delta \sum_i |g_i|\Bigr)\Bigr] + \log\frac{1}{1 - \varepsilon}.
\]
As $\delta \to 0$, the integrand of the middle term tends to $0$ pointwise, and it is dominated by the integrable function $h$, hence the middle term tends to $0$ by dominated convergence.
Letting then $\varepsilon \to 0$, we obtain $\KLinf(Q, \cP_g) \le a_1$.
By \cref{betting-bets-suffice} and \cref{rate-chain}, the supremum over $\Pi$ is equal to $a_1$, and $a_1 \le \KLinf(Q, \cP_g)$.
We obtain the equality of the statement, also when $a_1 = +\infty$.

\emph{Step 8: the supremum is finite and attained.}
Let $N$, $F_0$ and $\eta$ be given by Step 4 for $u = g$, and let $K = N \cap \Pi$.
By Step 4, $\Pi$ is the set of the $\pi \in \R_+^d$ such that $1 + \pi \cdot g \ge 0$ on $Y$, which is closed.
For $\pi \in K$, we have $\pi \cdot g \ge -1$ on $F_0 \subseteq Y$, and (b) with $c = 1$ gives $\sum_i \pi_i \le 1/\eta$.
The set $K$ is thus closed and bounded, hence compact, and it contains $0$.
For $\pi \in \Pi$, (a) gives $\pi' \in N$ such that $\pi' \cdot g = \pi \cdot g$ on $Y$.
Then $\pi' \in K$, and $E_{\pi'} = E_\pi$ on $Y$, hence $Q$-almost surely.
The supremum over $\Pi$ is thus the supremum over $K$.
Let $(\pi^{(j)})_{j \ge 1}$ be a sequence in $K$ such that $\E_Q[\log E_{\pi^{(j)}}]$ tends to that supremum.
By compactness, we may assume that $\pi^{(j)}$ converges to some $\pi^\star \in K$.
The function $t \mapsto \log t^+$ is continuous from $\R$ to $[-\infty, \infty)$, hence $\log E_{\pi^{(j)}} \to \log E_{\pi^\star}$ pointwise.
Since $\sum_i \pi^{(j)}_i \le 1/\eta$, Step 1 shows that the functions $\log(1 + 1/\eta) + h - \log E_{\pi^{(j)}}$ are nonnegative.
Fatou's lemma, applied to these functions, gives $\lim_j \E_Q[\log E_{\pi^{(j)}}] \le \E_Q[\log E_{\pi^\star}]$, since $\E_Q[h] < \infty$.
Hence $\pi^\star \in \Pi$ attains the supremum, which is finite by Step 1, and at least $\E_Q[\log E_0] = 0$.
With Step 7, this proves that both sides are finite and that the supremum is attained when $Q \ll \cP_g$.
\end{proof}

On a countable alphabet, we obtain the upper bound on the rate from the inequality of Donsker and Varadhan on the saturation, and the lower bound by merging all but finitely many points.
The first step of the proof is also used in the proof of \cref{rate-and-entropy-general}.

\begin{proof}[Proof of \cref{rate-and-entropy-countable}]
\emph{Images of the observations.}
Let $T : \cX \to \cY$ be a measurable map, and let $T\cP = \{P \circ T^{-1} : P \in \cP\}$.
For $n \ge 1$, we write $T^{\otimes n}$ for the map that applies $T$ to each coordinate.
If $E$ is an e-variable of $(T\cP)^{\otimes n}$, then $E \circ T^{\otimes n}$ is an e-variable of $\cP^{\otimes n}$, and its expected logarithm under $Q^{\otimes n}$ is that of $E$ under $(Q \circ T^{-1})^{\otimes n}$.
Hence $a_n(Q \circ T^{-1}, T\cP) \le a_n(Q, \cP)$ for all $n$, and $d_\star(Q \circ T^{-1}, T\cP) \le d_\star(Q, \cP)$.

\emph{The pointwise closure is contained in the saturation.}
Let $S \in \cP^{v}$ and $n \ge 1$.
Since $\cX$ is countable, $[0, 1]^{\cX}$ is metrizable, and there exist $P_k \in \cP$ such that $P_k\{x\} \to S\{x\}$ for all $x \in \cX$.
Then $P_k^{\otimes n}\{y\} \to S^{\otimes n}\{y\}$ for all $y \in \cX^n$.
Let $E$ be an e-variable of $\cP^{\otimes n}$.
If $E(y) = \infty$, then $P_k^{\otimes n}\{y\} = 0$ for all $k$, hence $S^{\otimes n}\{y\} = 0$.
Fatou's lemma for sums thus gives $\sum_y E(y)\,S^{\otimes n}\{y\} \le \liminf_k \sum_y E(y)\,P_k^{\otimes n}\{y\} \le 1$.
As a consequence, $S^{\otimes n} \in \eff(\cP^{\otimes n})$ for all $n$, that is, $S \in \bar\cS$.

\emph{The upper bound.}
Let $S \in \bar\cS$ and $n \ge 1$.
Since $S^{\otimes n} \in \eff(\cP^{\otimes n})$, all e-variables $E$ of $\cP^{\otimes n}$ satisfy $\int E\,\dd S^{\otimes n} \le 1$.
By the inequality of Donsker and Varadhan, $\E_{Q^{\otimes n}}[\log E] \le \KL(Q^{\otimes n}, S^{\otimes n}) = n\,\KL(Q, S)$, hence $a_n \le n\,\KL(Q, S)$.
The last equality holds for any finite measure $S$, since $Q^{\otimes n} \ll S^{\otimes n}$ if and only if $Q \ll S$, and the density is then a product.
We divide by $n$ and take the supremum over $n$, and with the previous step we obtain $d_\star \le \inf_{S \in \bar\cS} \KL(Q, S) \le \inf_{S \in \cP^{v}} \KL(Q, S)$.

\emph{The lower bound.}
We show that some $R \in \cP^{v}$ satisfies $\KL(Q, R) \le d_\star$.
If $d_\star = \infty$, any member of $\cP$ is suitable, and we assume from now on that $d_\star < \infty$.
For a finite set $F \subseteq \cX$, let $T_F : \cX \to F \cup \{\ast\}$ be the map that is the identity on $F$ and that sends the complement of $F$ to a new point $\ast$.
For $h : F \to \R$, $s \in \R$ and a measure $S$ on $\cX$ of mass at most one, let
\[
  V_{F,h,s}(S) = s + \sum_{x \in F} Q\{x\}\,(h(x) - s) - e^s - \sum_{x \in F} S\{x\}\,(e^{h(x)} - e^s) + 1.
\]
That number is a continuous function of the finitely many masses $S\{x\}$ for $x \in F$.
For $P \in \cP$, let $g$ be the function on $F \cup \{\ast\}$ equal to $h$ on $F$ and to $s$ at $\ast$.
Since $P$ has mass one, $V_{F,h,s}(P) = \int g\,\dd(Q \circ T_F^{-1}) - \int e^g\,\dd(P \circ T_F^{-1}) + 1$.
By the formula of Donsker and Varadhan, we obtain $V_{F,h,s}(P) \le \KL(Q \circ T_F^{-1}, P \circ T_F^{-1})$.

For a finite set $F \subseteq \cX$ and $\eta > 0$, let $K(F, \eta)$ be the set of the $S \in \cP^{v}$ such that $V_{F,h,s}(S) \le d_\star + \eta$ for all $h : F \to \R$ and $s \in \R$.
That set is closed in $\cP^{v}$, as an intersection of closed sets.
It is also nonempty.
Indeed, by the first step and by \cref{rate-and-entropy-finite} on the finite alphabet $F \cup \{\ast\}$, we have
\[
  \inf_{P \in \cP} \KL(Q \circ T_F^{-1}, P \circ T_F^{-1}) = d_\star(Q \circ T_F^{-1}, T_F\cP) \le d_\star.
\]
Some $P \in \cP$ thus satisfies $\KL(Q \circ T_F^{-1}, P \circ T_F^{-1}) < d_\star + \eta$, and that $P$ belongs to $K(F, \eta)$.
Next, if $F \subseteq G$ and $\eta' \le \eta$, then $K(G, \eta') \subseteq K(F, \eta)$.
Indeed, $V_{F,h,s} = V_{G,h',s}$, where $h'$ is equal to $h$ on $F$ and to $s$ on $G \setminus F$.
As a consequence, any finitely many of the sets $K(F, \eta)$ contain $K(G, \eta')$, where $G$ is the union of their finite sets and $\eta'$ is the smallest of their tolerances, hence they have a common point.
By compactness of $\cP^{v}$, some $R \in \cP^{v}$ belongs to all the sets $K(F, \eta)$, hence $V_{F,h,s}(R) \le d_\star$ for all $F$, $h$ and $s$.

Let $f$ be a bounded function on $\cX$, let $s \in \R$, and let $(F_m)$ be finite sets that increase to $\cX$.
Since $Q$ and $R$ have mass at most one, the series $\sum_{x} Q\{x\}\,(f(x) - s)$ and $\sum_{x} R\{x\}\,(e^{f(x)} - e^s)$ converge absolutely.
With $h$ the restriction of $f$ to $F_m$, the number $V_{F_m,h,s}(R)$ thus converges, as $m \to \infty$, to
\[
  \int f\,\dd Q - \int e^f\,\dd R - e^s\,(1 - R(\cX)) + 1.
\]
That limit is at most $d_\star$ for all $s \in \R$, since $V_{F_m,h,s}(R) \le d_\star$ for all $m$.
We let $s \to -\infty$, which gives $\int f\,\dd Q - \int e^f\,\dd R + 1 \le d_\star$.
We take the supremum over $f$, and the formula of Donsker and Varadhan gives $\KL(Q, R) \le d_\star$.
With the upper bound, we have
\[
  d_\star \le \inf_{S \in \bar\cS} \KL(Q, S) \le \inf_{S \in \cP^{v}} \KL(Q, S) \le \KL(Q, R) \le d_\star.
\]
All these numbers are thus equal, and the minimum over $\cP^{v}$ is attained at $R$.

\emph{The effective null.}
Let $n \ge 1$.
For a probability measure $\nu$ on the Borel sets of the compact metrizable space $\cP^{v}$, let $M_\nu = \int S^{\otimes n}\,\nu(\dd S)$, the measure on $\cX^n$ with $M_\nu\{y\} = \int \prod_{i \le n} S\{y_i\}\,\nu(\dd S)$.
Let $K$ be the set of the measures $\mu$ on $\cX^n$ such that $\mu \le M_\nu$ for some $\nu$.
If $\mu \le M_\nu$ and $E$ is an e-variable of $\cP^{\otimes n}$, then $\int E\,\dd\mu \le \int \bigl(\sum_y E(y)\,S^{\otimes n}\{y\}\bigr)\,\nu(\dd S) \le 1$, by Tonelli's theorem and the second step.
Hence $K \subseteq \eff(\cP^{\otimes n})$.
For the converse inclusion, let $\lambda$ be a probability measure on $\cX^n$ that charges all points.
All measures on $\cX^n$ are absolutely continuous with respect to $\lambda$.
Furthermore, for sequences, the convergence in $\lambda$-probability of their densities with respect to $\lambda$ is the pointwise convergence of the masses of the points.
We then use \citet[Lemma~4.5]{larsson2025numeraire}, which rests on the bipolar theorem of \citet{brannath1999bipolar}.
It shows that $\eff(\cP^{\otimes n})$ is the smallest set of measures on $\cX^n$ that contains $\cP^{\otimes n}$, that is convex and solid, and that is closed under pointwise convergence of the masses of the points.
Here, solid means that the set contains all the measures that are below one of its members.
It thus suffices to show that $K$ has these properties.
It contains $P^{\otimes n}$ for all $P \in \cP$, with $\nu$ the Dirac mass at $P$.
It is solid by definition, and it is convex since $\nu \mapsto M_\nu$ is affine.
Let $\mu_j \in K$ and $\nu_j$ such that $\mu_j \le M_{\nu_j}$ for all $j$, and suppose that $\mu_j\{y\} \to \mu\{y\}$ for all $y \in \cX^n$.
By Prokhorov's theorem, the probability measures on the compact metrizable space $\cP^{v}$ form a compact metrizable space for the weak topology.
A subsequence of $(\nu_j)$ thus converges weakly to a probability measure $\nu$.
For all $y \in \cX^n$, the function $S \mapsto \prod_{i \le n} S\{y_i\}$ is continuous and bounded on $\cP^{v}$, hence $M_{\nu_j}\{y\} \to M_\nu\{y\}$ along that subsequence.
We obtain $\mu\{y\} \le M_\nu\{y\}$ for all $y$, hence $\mu \le M_\nu$, since both are measures on a countable set.
This proves that $K$ is closed, and that $\eff(\cP^{\otimes n}) = K$.
\end{proof}

On a general space, we first express the rate through finite partitions of blocks, and we then obtain a generalized null law at the rate by compactness, as for the pointwise closure.
A member $\nu$ of $\cC$ is the limit of a net $(P_\alpha^{\otimes k})_{k \ge 1}$ with $P_\alpha \in \cP$, in the sense that $P_\alpha^{\otimes k}(A) \to \nu_k(A)$ for all $k$ and all measurable $A \subseteq \cX^k$.

\begin{proof}[Proof of \cref{rate-and-entropy-general}]
Let $L$ be the last expression of the statement.
We use two properties of $\KL_\pi(R, \nu)$, for a probability measure $R$ and a finitely additive probability $\nu$ on $\cX^k$.
First, if a partition $\pi'$ refines $\pi$, then $\KL_\pi(R, \nu) \le \KL_{\pi'}(R, \nu)$, by the log-sum inequality.
Second, $\KL_\pi$ is additive on products.
That is, let $R'$ and $\nu'$ be of the same kind on $\cX^j$, let $\pi'$ be a partition of $\cX^j$, and let $\nu''$ be a finitely additive probability on $\cX^{k+j}$ such that $\nu''(A \times B) = \nu(A)\,\nu'(B)$ for all $A \in \pi$ and $B \in \pi'$.
Then $\KL_{\pi \times \pi'}(R \otimes R', \nu'') = \KL_\pi(R, \nu) + \KL_{\pi'}(R', \nu')$, where $\pi \times \pi'$ is the partition into the products of cells.

\emph{The partition formula $d_\star = L$.}
We first show that $d_\star \le L$.
Let $k \ge 1$.
As in the proof of \cref{rate-and-entropy-variational}, the first equality of \cref{rate-and-entropy-game} shows that $a_k$ is the supremum of $\E_{Q^{\otimes k}}[\log E]$ over the e-variables $E$ of $\cP^{\otimes k}$ with values in a compact subinterval of $(0, \infty)$.
Let $E$ be such an e-variable and let $\eta > 0$.
We cut the bounded range of $\log E$ into finitely many intervals of length at most $\eta$.
Their preimages form a finite measurable partition $\pi$ of $\cX^k$, and there exist real numbers $h_A$, for $A \in \pi$, such that $\log E - \eta \le h_A \le \log E$ on $A$.
For all $P \in \cP$, we have $\sum_{A \in \pi} e^{h_A}\,P^{\otimes k}(A) \le \int E\,\dd P^{\otimes k} \le 1$.
The inequality of Donsker and Varadhan on the finite set $\pi$, for the images of $Q^{\otimes k}$ and $P^{\otimes k}$, then gives $\sum_{A \in \pi} Q^{\otimes k}(A)\,h_A \le \KL_\pi(Q^{\otimes k}, P^{\otimes k})$.
As a consequence, $\E_{Q^{\otimes k}}[\log E] - \eta \le \inf_{P \in \cP} \KL_\pi(Q^{\otimes k}, P^{\otimes k}) \le k\,L$.
We let $\eta \to 0$ and take the supremum over $E$, which gives $a_k \le k\,L$.
Dividing by $k$ and taking the supremum over $k$, we obtain $d_\star \le L$.

We now show that $L \le d_\star$.
Let $k \ge 1$ and let $\pi$ be a finite measurable partition of $\cX^k$.
We take the blocks of $k$ observations as observations, and we have $d_\star(Q^{\otimes k}, \cP^{\otimes k}) \le k\,d_\star$, as in the proof of item 1 of \cref{rate-and-entropy-variational}.
Let $T_\pi : \cX^k \to \pi$ map a point to its cell.
We apply the first step of the proof of \cref{rate-and-entropy-countable} to $T_\pi$, and \cref{rate-and-entropy-finite} on the finite alphabet $\pi$.
We obtain
\[
  \inf_{P \in \cP} \KL_\pi(Q^{\otimes k}, P^{\otimes k}) = d_\star\bigl(Q^{\otimes k} \circ T_\pi^{-1}, T_\pi(\cP^{\otimes k})\bigr) \le d_\star(Q^{\otimes k}, \cP^{\otimes k}) \le k\,d_\star.
\]
We divide by $k$ and take the supremum over $k$ and $\pi$.

\emph{The rate is at most the divergence rate to a generalized null law.}
Let $\nu \in \cC$ and $k \ge 1$, and let $(P_\alpha)$ be a net as above.
We first show that $(\nu_k)_c \in \eff(\cP^{\otimes k})$.
Let $E$ be an e-variable of $\cP^{\otimes k}$, and let $\varphi = \sum_{j \le J} c_j \ind_{A_j}$ be a simple function such that $\varphi \le E$, with $c_j \ge 0$ and disjoint measurable sets $A_j$.
Since $(\nu_k)_c \le \nu_k$, we have
\[
  \int \varphi\,\dd(\nu_k)_c \le \sum_{j \le J} c_j\,\nu_k(A_j) = \lim_\alpha \sum_{j \le J} c_j\,P_\alpha^{\otimes k}(A_j) = \lim_\alpha \int \varphi\,\dd P_\alpha^{\otimes k} \le 1.
\]
The supremum of these integrals over the simple functions $\varphi \le E$ is $\int E\,\dd(\nu_k)_c$, which is thus at most one.
Hence $(\nu_k)_c \in \eff(\cP^{\otimes k})$, and the duality quoted after \cref{defs-numeraire} gives $a_k \le \KL(Q^{\otimes k}, (\nu_k)_c) = \KL(Q^{\otimes k}, \nu_k)$.
We divide by $k$ and take the supremum over $k$, which gives $d_\star \le \sup_k \frac1k\,\KL(Q^{\otimes k}, \nu_k)$.
This bound is also a consequence of the duality of \citet[Corollary 3.6]{ram2026strong}.

\emph{A generalized null law at the rate.}
We show that some $\nu' \in \cC$ satisfies $\KL(Q^{\otimes k}, \nu'_k) \le k\,d_\star$ for all $k$.
By Tychonoff's theorem, $\cC$ is compact, as a closed subset of the product of copies of $[0, 1]$ indexed by the pairs $(k, A)$ with $A \subseteq \cX^k$ measurable.
Indeed, finite additivity passes to limits.
If $d_\star = \infty$, any member of $\cC$ is suitable.
Otherwise, for $k \ge 1$, a finite measurable partition $\pi$ of $\cX^k$ and $\varepsilon > 0$, let
\[
  \cC_{k, \pi, \varepsilon} = \bigl\{\nu \in \cC : \KL_\pi(Q^{\otimes k}, \nu_k) \le k\,(d_\star + \varepsilon)\bigr\}.
\]
That set is closed, since $\KL_\pi(Q^{\otimes k}, \nu_k)$ is a lower semicontinuous function, with values in $[0, \infty]$, of the finitely many masses $\nu_k(A)$ for $A \in \pi$.
We show that finitely many of these sets, indexed by $(k_i, \pi_i, \varepsilon_i)$ for $i \le N$, have a common point.
Let $K$ be a common multiple of the $k_i$, let $\pi$ be a common refinement of the partitions $\pi_i^{\otimes K/k_i}$ of $\cX^K$, and let $\varepsilon = \min_i \varepsilon_i$.
By the partition formula, $\inf_{P \in \cP} \KL_\pi(Q^{\otimes K}, P^{\otimes K}) \le K\,d_\star$, hence some $P \in \cP$ satisfies $\KL_\pi(Q^{\otimes K}, P^{\otimes K}) \le K\,(d_\star + \varepsilon)$.
By the two properties of $\KL_\pi$ above, for all $i$,
\[
  \frac{K}{k_i}\,\KL_{\pi_i}(Q^{\otimes k_i}, P^{\otimes k_i}) = \KL_{\pi_i^{\otimes K/k_i}}(Q^{\otimes K}, P^{\otimes K}) \le \KL_\pi(Q^{\otimes K}, P^{\otimes K}) \le K\,(d_\star + \varepsilon_i).
\]
Hence the sequence $(P^{\otimes k})_{k \ge 1}$ belongs to all the sets $\cC_{k_i, \pi_i, \varepsilon_i}$.
By compactness of $\cC$, some $\nu'$ belongs to all the sets $\cC_{k, \pi, \varepsilon}$.
Then $\KL(Q^{\otimes k}, \nu'_k) = \sup_\pi \KL_\pi(Q^{\otimes k}, \nu'_k) \le k\,d_\star$ for all $k$.

\emph{Conclusion.}
By the last two steps, $\sup_k \frac1k\,\KL(Q^{\otimes k}, \nu_k) \ge d_\star$ for all $\nu \in \cC$, with equality at $\nu'$.
The minimum over $\cC$ is thus $d_\star$, it is attained at $\nu'$, and it is equal to $L$ by the partition formula.

\emph{Superadditivity.}
Let $\nu \in \cC$ and $k, j \ge 1$.
We have $\nu_{k+j}(A \times B) = \nu_k(A)\,\nu_j(B)$ for all measurable $A \subseteq \cX^k$ and $B \subseteq \cX^j$, since this holds for the laws $P^{\otimes(k+j)}$ and passes to the limit.
For partitions $\pi$ of $\cX^k$ and $\pi'$ of $\cX^j$, the additivity on products gives
\[
  \KL(Q^{\otimes(k+j)}, \nu_{k+j}) \ge \KL_{\pi \times \pi'}(Q^{\otimes(k+j)}, \nu_{k+j}) = \KL_\pi(Q^{\otimes k}, \nu_k) + \KL_{\pi'}(Q^{\otimes j}, \nu_j).
\]
Taking the supremum over $\pi$ and $\pi'$, we see that the sequence $\KL(Q^{\otimes k}, \nu_k)$, with values in $[0, \infty]$, is superadditive.
By Fekete's lemma, $\frac1k\,\KL(Q^{\otimes k}, \nu_k)$ converges to its supremum over $k$.
\end{proof}

\subsection{Bandit identification}

We use the setting and the notation of \cref{sec:setting-design,sec:design}.
The proofs of \cref{design-wald,design-experts-iff} rest on the same construction, in which we run an algorithm several times on disjoint parts of one table.
In both proofs, we first stop the algorithm at a bounded time, so that each run reads a bounded number of entries of the table.

\begin{proof}[Proof of \cref{design-wald}]
Let $x = \E_\mu[N(\tau)] \in [0, \infty)^K$.
Since $\tau < \infty$ $\mu$-almost surely, we have $\sum_a x_a = \E_\mu[\tau]$, and the second inequality is item 3 of \cref{design-blocks}.
We prove the first inequality.
We denote by $\rho$ the common law of the seeds.
We first prove a bound for a run that stops before a fixed time and has a bounded payoff, and we remove these restrictions in the last step.

\emph{Step 1: a bounded run and a bounded payoff.}
We fix $T \ge 1$, $\eta \in (0, 1)$ and $c \ge 0$, and we let $\sigma = \tau \wedge T$ and
\[
  V = \min\bigl\{(1 - \eta)\,Y\,\ind\{\tau \le T\} + \eta,\ e^c\bigr\}.
\]
Then $\sigma$ is a stopping time and $V$ is $\cH_\sigma$-measurable, since $Y\,\ind\{\tau \le T\}$ is.
The variable $V$ takes values in $[b, B]$, where $b = \eta$ and $B = e^c$.
For $\lambda \in \Lambda$, we have $\E_\lambda[V] \le (1 - \eta)\,\E_\lambda[Y\,\ind\{\tau < \infty\}] + \eta \le 1$.
Moreover, $N_a(\sigma) \le T$ for all arms $a$.
Let $x^T = \E_\mu[N(\sigma)]$, which satisfies $x^T \le x$ coordinatewise since $\sigma \le \tau$.
In Steps 2 to 5, we use only these properties of $\sigma$ and $V$, and we prove that $\E_\mu[\log V] \le \bar D(x^T)$.

\emph{Step 2: a run reads a table.}
For a seed $u \in \cU$ and a table $\xi = (\xi_{a,i})_{a \le K,\, i \ge 1}$, the \emph{run} with the seed $u$ on the table $\xi$ is the algorithm with $U_1 = u$ and $X = \xi$.
For a function $f$ of the seed and of the history, such as $N(\sigma)$ or $V$, we write $f(u, \xi)$ for its value along that run.
The history up to time $t$ involves only the entries of the table of size $N(t)$.
Since $\{\sigma = t\} \in \cH_t$ and $V\,\ind\{\sigma = t\}$ is $\cH_t$-measurable, we obtain the following property.
If the run on $\xi$ satisfies $N(\sigma) = s$, then the run on any table that agrees with $\xi$ on the table of size $s$ has the same values of $\sigma$, $N(\sigma)$ and $V$.
As a consequence, for all $s \in \N^K$, the event $\{N(\sigma) = s\}$ and the value of $V$ on that event are measurable functions of $U_1$ and of the table of size $s$.

\emph{Step 3: runs on disjoint parts of the table.}
For $s \in \N^K$, let $\theta_s X = (X_{a, s_a + i})_{a \le K,\, i \ge 1}$ be the part of the table beyond the size $s$.
Let $S^{(0)} = 0$.
For $j \ge 0$, run $j + 1$ is the run with the seed $U_{j+1}$ on the table $\theta_{S^{(j)}} X$, which consists of the entries that the first $j$ runs have not read.
We denote by $N^{(j+1)}$ and $V^{(j+1)}$ the values of $N(\sigma)$ and $V$ in run $j + 1$, and we let $S^{(j+1)} = S^{(j)} + N^{(j+1)}$.
All the runs end, since $\sigma \le T$.
By induction on $j$ and by Step 2, for all $s \in \N^K$, the event $\{S^{(j)} = s\}$ and the values of the pairs $(N^{(l)}, V^{(l)})$ for $l \le j$ on that event are measurable functions of $U_1, \dots, U_j$ and of the table of size $s$.
Under any $\Prob_\lambda$, the pair $(U_{j+1}, \theta_s X)$ is independent of these variables and has the law of $(U_1, X)$.
Indeed, the entries of the table are independent, the law of an entry depends only on its row, and the seeds are i.i.d.\ and independent of the table.
Let $f \ge 0$ be a measurable function of the pairs $(N^{(l)}, V^{(l)})$ for $l \le j$, and let $g \ge 0$ be a measurable function on $\N^K \times [b, B]$.
Summing over the values of $S^{(j)}$, we obtain for all instances $\lambda$ that
\[
\begin{aligned}
  \E_\lambda\bigl[f\,g(N^{(j+1)}, V^{(j+1)})\bigr]
  &= \sum_{s \in \N^K} \E_\lambda\Bigl[f\,\ind\{S^{(j)} = s\}\,
    g\bigl(N(\sigma), V\bigr)(U_{j+1}, \theta_s X)\Bigr] \\
  &= \E_\lambda[f]\,\E_\lambda\bigl[g(N(\sigma), V)\bigr].
\end{aligned}
\]
We draw two consequences.
First, let $W_j = V^{(1)} \cdots V^{(j)}$.
With $f = W_j$ and $g(s, v) = v$, we obtain by induction on $j$ that $\E_\lambda[W_j] \le 1$ for all $\lambda \in \Lambda$ and $j \ge 0$.
Second, under $\Prob_\mu$, the pairs $(N^{(j)}, V^{(j)})$ for $j \ge 1$ are independent copies of $(N(\sigma), V)$.

\emph{Step 4: an e-variable on a table of fixed size.}
We fix $n \in \N^K$ and $m \ge 1$, and we let
\[
  Z = \tfrac12 + \tfrac12\,W_m\,\ind\{S^{(m)} \le n\}.
\]
The variable $Z$ keeps the product of the payoffs of the first $m$ runs when these runs fit in the table of size $n$.
It takes values in $[\frac12, \frac12(1 + B^m)]$, and $\E_\lambda[Z] \le 1$ for all $\lambda \in \Lambda$ by Step 3.
By Step 3 again, $Z$ is a measurable function of $U_1, \dots, U_m$ and of the table of size $n$.
Let $\tilde Z$ be the integral of $Z$ with respect to $\rho^{\otimes m}$ in the variables $U_1, \dots, U_m$, the table being fixed.
Since the seeds are independent of the table and have the same law under all instances, $\tilde Z$ is $\cT_n$-measurable and equal to $\E_\lambda[Z \mid \cT_n]$ under $\Prob_\lambda$, for all instances $\lambda$ including $\mu$.
In particular, $\tilde Z$ takes values in $[\frac12, \frac12(1 + B^m)]$, and $\E_\lambda[\tilde Z] = \E_\lambda[Z] \le 1$ for $\lambda \in \Lambda$.
Hence $\tilde Z$ is one of the functions in the definition of $a(n)$.
For each table, Jensen's inequality for the integral over the seeds gives $\log \tilde Z \ge \int \log Z \,\dd\rho^{\otimes m}$, and we obtain $\E_\mu[\log \tilde Z] \ge \E_\mu[\log Z]$.
Let $C = \max\{\log(1/b), \log B\}$, so that $\lvert \log V \rvert \le C$.
On the event $\{S^{(m)} \le n\}$, we have $\log Z \ge -\log 2 + \sum_{j \le m} \log V^{(j)}$.
Elsewhere, $\log Z = -\log 2$, which is at least $-\log 2 + \sum_{j \le m} \log V^{(j)} - mC$.
We take expectations under $\Prob_\mu$, and Step 3 gives
\begin{equation*}
  a(n) \ge \E_\mu[\log \tilde Z] \ge m\,\E_\mu[\log V] - \log 2 - m\,C\,\Prob_\mu\bigl(S^{(m)} \not\le n\bigr). \tag{$\dagger$}
\end{equation*}

\emph{Step 5: Chebyshev's inequality.}
Let $\varepsilon > 0$, and let $n \in \N^K$ be such that $n_a \ge m(x^T_a + \varepsilon)$ for all arms $a$ with $x^T_a > 0$.
If $x^T_a = 0$, then $N_a(\sigma) = 0$ $\mu$-almost surely, hence $S^{(m)}_a = 0 \le n_a$ $\mu$-almost surely.
If $x^T_a > 0$, then $S^{(m)}_a$ is a sum of $m$ independent copies of $N_a(\sigma)$, which takes values in $[0, T]$ and has mean $x^T_a$.
The variance of $S^{(m)}_a$ is thus at most $m T^2$, and Chebyshev's inequality gives $\Prob_\mu(S^{(m)}_a > n_a) \le \Prob_\mu(S^{(m)}_a - m x^T_a \ge m\varepsilon) \le T^2/(m \varepsilon^2)$.
Summing over the arms, we obtain
\begin{equation*}
  \Prob_\mu\bigl(S^{(m)} \not\le n\bigr) \le \frac{K T^2}{m\,\varepsilon^2}. \tag{$\ddagger$}
\end{equation*}
For $n^{(m)} = \lceil m(x^T + \varepsilon\,\ind_{\supp x^T}) \rceil$, the bounds ($\dagger$) and ($\ddagger$) give $a(n^{(m)}) \ge m\,\E_\mu[\log V] - \log 2 - C K T^2/\varepsilon^2$ for all $m \ge 1$.
We divide by $m$ and let $m \to \infty$, and we obtain $\liminf_m a(n^{(m)})/m \ge \E_\mu[\log V]$.
Since this holds for all $\varepsilon > 0$, we obtain $\E_\mu[\log V] \le \bar D(x^T)$.

\emph{Step 6: the limits.}
If $y \le x$ coordinatewise, then $\supp y \subseteq \supp x$ and $\lceil m(y + \varepsilon\,\ind_{\supp y}) \rceil \le \lceil m(x + \varepsilon\,\ind_{\supp x}) \rceil$.
Since $a$ is nondecreasing by item 1 of \cref{design-blocks}, the function $\bar D$ is nondecreasing, and Step 5 gives $\E_\mu[\log V] \le \bar D(x^T) \le \bar D(x)$.
We now let $T \to \infty$.
Since $\tau < \infty$ $\mu$-almost surely, $V$ is eventually equal to $\min\{(1 - \eta) Y + \eta, e^c\}$, $\mu$-almost surely.
Since $\log V$ takes values in $[\log \eta, c]$, the dominated convergence theorem gives $\E_\mu[\min\{\log((1 - \eta) Y + \eta), c\}] \le \bar D(x)$.
We have $\min\{\log Y, c\} + \log(1 - \eta) \le \min\{\log((1 - \eta) Y + \eta), c\}$, hence $\E_\mu[\min\{\log Y, c\}] \le \bar D(x) - \log(1 - \eta)$, and we let $\eta \to 0$.
If the negative part of $\log Y$ is not $\mu$-integrable, then $\E_\mu[\log Y] = -\infty$ and there is nothing to prove.
Otherwise, $\min\{\log Y, c\}$ increases to $\log Y$ as $c \to \infty$, and it is bounded from below by $-(\log Y)^-$.
By monotone convergence, we obtain $\E_\mu[\log Y] \le \bar D(x)$, which is the first inequality.
\end{proof}

We now describe the algorithm of \cref{design-learning}.
The rounds of the algorithm occupy windows of time fixed in advance, and the estimate of an expert uses only the blocks that it reads in the current round.

\begin{proof}[Proof of \cref{design-learning}]
\emph{The algorithm.}
Let $(j_e, S_e, F_e)_{e \ge 1}$ be the sequence of experts, and let $g_e = \log F_e$.
For each $e$, let $c_e \ge 0$ be an integer such that $\lvert g_e \rvert \le c_e$.
We fix weights $w_j > 0$ on the answers such that $\sum_j w_j \le 1$, which exist since $\cI$ is countable, and we fix an arm $a_0$.
To \emph{read a block} of shape $S$ is to pull each arm $a$ exactly $S_a$ times, in the order of the arms.
For $t \ge 1$, let $b_t = \lfloor \log_2 t \rfloor$, and let $b_0 = 0$.
The expert $e$ is \emph{admitted} in round $t$ if $e + \lvert S_e \rvert + c_e \le b_t$.
An admitted expert satisfies $e \le b_t$, $\lvert S_e \rvert \le b_t$ and $\lvert g_e \rvert \le b_t$, and at most $b_t$ experts are admitted in round $t$.
The algorithm does not use its seed, and it keeps a product $W^j$, initially equal to $1$, for each answer $j$.
It proceeds in rounds $t = 0, 1, 2, \dots$, which occupy windows of time fixed in advance.
Round $t$ consists of an exploration of length $\ell_t = t^2 b_t^2$, followed by an exploitation of length $2^t$.
It contains the observations number $T_t + 1$ to $T_{t+1}$, where $T_t = \sum_{u < t} (\ell_u + 2^u)$, and its exploration ends at the \emph{decision time} $D_t = T_t + \ell_t$.
\begin{enumerate}
  \item \emph{Exploration.} The observations $T_t + 1$ to $D_t$ form $b_t$ slots of length $t^2 b_t$, one for each $e \le b_t$.
  In its slot, an admitted expert $e$ reads $t^2$ blocks of shape $S_e$, which takes $t^2 \lvert S_e \rvert \le t^2 b_t$ observations.
  The rest of the slots pulls the arm $a_0$.
  \item \emph{Decision.} The estimate $\hat v_e(t)$ of an admitted expert $e$ is the mean of the values of $g_e$ on its $t^2$ blocks of round $t$, divided by $\lvert S_e \rvert$.
  The selected expert $\hat e_t$ is the admitted expert with the largest estimate, with the smallest index among ties.
  \item \emph{Exploitation.} The selected expert reads $k_t = \lfloor 2^t / \lvert S_{\hat e_t} \rvert \rfloor$ blocks of shape $S_{\hat e_t}$, and at the end of each block, the algorithm multiplies $W^{j_{\hat e_t}}$ by the value of $F_{\hat e_t}$ on that block.
  The rest of the exploitation pulls the arm $a_0$.
  If no expert is admitted, the whole exploitation pulls $a_0$.
\end{enumerate}
We denote by $W^j_n$ the value of $W^j$ after $n$ observations.
For $\delta \in (0, 1)$, the stopping time $\tau_\delta$ is the first $n$ such that $W^j_n \ge 1/(\delta w_j)$ for some answer $j$, and $\hat\jmath_\delta$ is that answer.
That answer is unique, since at most one product changes at each time and $W^j_0 = 1 < 1/(\delta w_j)$.
The sampling rule does not depend on $\delta$, and we analyze the run that never stops, of which all the $\tau_\delta$ are stopping times.
We say that a time $n \ge 0$ is \emph{in round} $t$ if $T_t \le n < T_{t+1}$.
Since $\ell_u \le u^4$, we have $2^t - 1 \le T_t \le (t + 1)^5\,2^t$ for all $t$.

\emph{Fresh blocks.}
Let $\lambda$ be an instance and $n \ge 0$.
Under $\Prob_\lambda$, conditionally on $\cH_n$, the observation $Z_{n+1}$ has law $\lambda_{A_{n+1}}$.
Indeed, on the event $\{N(n) = s,\ A_{n+1} = a\}$, we have $Z_{n+1} = X_{a, s_a + 1}$.
That entry is independent of $U_1$ and of the table of size $s$, which determine the history up to time $n$ on that event, as in Step 2 of the proof of \cref{design-wald}.
We apply that fact to the observations of consecutive blocks, one at a time from the last one, and we conclude with the monotone class theorem.
We obtain the following property.
Let $T' \ge 0$, let $\phi \ge 0$ be an $\cH_{T'}$-measurable variable, and let $S$ be a shape and $k \ge 1$ such that, on the event $\{\phi \ne 0\}$, the observations $T' + 1$ to $T' + k \lvert S \rvert$ read $k$ consecutive blocks $X^{(1)}, \dots, X^{(k)}$ of shape $S$.
Then for all measurable functions $G \ge 0$ of $k$ blocks,
\begin{equation*}
  \E_\lambda\bigl[\phi\,G(X^{(1)}, \dots, X^{(k)})\bigr] = \E_\lambda[\phi] \int G \,\dd\bigl(\lambda^{(S)}\bigr)^{\otimes k}. \tag{F}
\end{equation*}
In particular, with $\phi = 1$, the $t^2$ blocks that an admitted expert $e$ reads in round $t$ are i.i.d.\ with law $\lambda^{(S_e)}$, since their positions are deterministic.
Moreover, $\{\hat e_t = e\} \in \cH_{D_t}$, and with $\phi = \ind\{\hat e_t = e\}$, (F) shows that the exploitation blocks of round $t$ are i.i.d.\ with law $\lambda^{(S_e)}$ conditionally on $\{\hat e_t = e\}$.

\emph{Validity.}
Let $\lambda \in \cM$ and $j \ne i^\star(\lambda)$, so that $\lambda \in \Alt_j$.
Since $F_e$ is an e-variable of $\Alt_j^{(S_e)}$ when $j_e = j$, we have $\int F_e \, \dd\lambda^{(S_e)} \le 1$ for all such experts $e$.
We show that $(W^j_n)_{n \ge 0}$ is a nonnegative supermartingale under $\Prob_\lambda$, for its own natural filtration.
Let $n \ge 0$ and let $\Gamma$ be an event determined by $W^j_0, \dots, W^j_n$.
Let $t$ be the round that contains the observation $n + 1$, and let $e$ be an expert admitted in round $t$.
On $\{\hat e_t = e\}$, we have $W^j_{n+1} = W^j_n$, unless $j_e = j$ and the observation $n + 1$ ends an exploitation block of $e$.
In that last case, the block consists of the observations $T' + 1$ to $n + 1$, with $T' = n + 1 - \lvert S_e \rvert \ge D_t$.
On $\{\hat e_t = e\}$, the product $W^j$ is constant from time $T'$ to time $n$, and $W^j_{n+1} = W^j_{T'} F_e(X^{(1)})$, where $X^{(1)}$ is that block.
As a consequence, $\Gamma$ is determined by $W^j_0, \dots, W^j_{T'}$ on $\{\hat e_t = e\}$, and $\Gamma \cap \{\hat e_t = e\} \in \cH_{T'}$.
We apply (F) with $\phi = W^j_{T'}\,\ind_{\Gamma \cap \{\hat e_t = e\}}$, and we obtain
\[
  \E_\lambda\bigl[W^j_{n+1}\,\ind_{\Gamma \cap \{\hat e_t = e\}}\bigr]
  = \E_\lambda\bigl[W^j_{T'}\,\ind_{\Gamma \cap \{\hat e_t = e\}}\bigr] \int F_e \,\dd\lambda^{(S_e)}
  \le \E_\lambda\bigl[W^j_n\,\ind_{\Gamma \cap \{\hat e_t = e\}}\bigr].
\]
We sum over the admitted experts $e$, and we use that $W^j_{n+1} = W^j_n$ if no expert is admitted in round $t$.
We obtain $\E_\lambda[W^j_{n+1} \ind_\Gamma] \le \E_\lambda[W^j_n \ind_\Gamma]$, which is the supermartingale property.
Since $W^j_0 = 1$, Ville's inequality shows that $W^j$ reaches $1/(\delta w_j)$ with $\Prob_\lambda$-probability at most $\delta w_j$.
The algorithm recommends $j$ only on that event.
Summing over $j \ne i^\star(\lambda)$, we obtain $\Prob_\lambda(\tau_\delta < \infty,\ \hat\jmath_\delta \ne i^\star(\lambda)) \le \delta \sum_j w_j \le \delta$, which is item 1.

\emph{Good rounds.}
Let $\mu \in \cM$ be as in item 2, let $i = i^\star(\mu)$, and let $D^\star$ be computed for $\mu$ and $\Alt(\mu)$.
We write $v_e = v_e(\mu)$, and we recall that $v_e \le 0$ if $j_e \ne i$.
For $\eta > 0$, we say that round $t$ is \emph{$\eta$-good} if it satisfies the two following conditions.
(a) All the admitted experts $e$ satisfy $\lvert \hat v_e(t) - v_e \rvert \le \eta$.
(b) If some expert is admitted, then for all $k \le k_t$, the sum of the values of $g_{\hat e_t}$ on the first $k$ exploitation blocks of round $t$ is at least $k\,\lvert S_{\hat e_t} \rvert\,v_{\hat e_t} - \eta\,2^t$.
A round in which no expert is admitted is $\eta$-good, and an expert is admitted only if $b_t \ge 2$.
Let $t$ be a round in which an expert $e$ is admitted.
By (F), the values of $g_e$ on the $t^2$ blocks of $e$ in round $t$ are i.i.d., with values in $[-b_t, b_t]$ and mean $\lvert S_e \rvert\,v_e$.
Since $\lvert S_e \rvert \ge 1$, Hoeffding's inequality shows that (a) fails for $e$ with probability at most $2 e^{-\eta^2 t^2/(2 b_t^2)}$.
Conditionally on $\{\hat e_t = e\}$, the exploitation blocks are i.i.d.\ by (F), and there are at most $2^t$ of them.
By the maximal form of Hoeffding's inequality, the probability that $\hat e_t = e$ and (b) fails is at most $\Prob_\mu(\hat e_t = e)\,e^{-\eta^2 2^t/(2 b_t^2)}$.
We sum over the at most $b_t$ admitted experts, and we obtain
\[
  p_t = \Prob_\mu(\text{round } t \text{ is not } \eta\text{-good}) \le 2\,b_t\,e^{-\eta^2 t^2/(2 b_t^2)} + e^{-\eta^2 2^t/(2 b_t^2)}.
\]
Since $b_t \le \log_2 t$, both exponentials are at most $8^{-t}$ for all large $t$.
Since $T_{2t+2} \le (2t + 3)^5\,4^{t+1}$, we obtain
\begin{equation*}
  \sum_{t \ge 0} p_t\,T_{2t+2} < \infty. \tag{R}
\end{equation*}

\emph{The gain of a good round.}
Let $L_n = \log W^i_n$.
In any round $u$, the product $W^i$ changes only at the ends of the at most $2^u$ exploitation blocks, by factors $F_{\hat e_u}$ with $\lvert \log F_{\hat e_u} \rvert \le b_u$.
Hence $L_n \ge L_{T_u} - b_u 2^u$ for $T_u \le n \le T_{u+1}$, and $L_{T_p} \ge -\sum_{u < p} u\,2^u \ge -p\,2^p$ for all $p \ge 0$.
Now let $e_0$ be an expert with $j_{e_0} = i$, let $\eta > 0$ and $\gamma$ be such that $0 < \gamma \le v_{e_0} - 2\eta$, and let $t$ be an $\eta$-good round in which $e_0$ is admitted.
We claim that, for $T_t \le n \le T_{t+1}$,
\[
  L_n - L_{T_t} \ge (n - D_t - b_t)\,\gamma - \eta\,2^t.
\]
Indeed, let $e = \hat e_t$, which is admitted.
By (a) and by the choice of $\hat e_t$, we have $v_e \ge \hat v_e(t) - \eta \ge \hat v_{e_0}(t) - \eta \ge v_{e_0} - 2\eta \ge \gamma > 0$, hence $j_e = i$.
Let $q$ be the number of exploitation blocks of $e$ completed by time $n$.
In round $t$, the product $W^i$ changes only at the ends of these blocks, hence (b) gives $L_n - L_{T_t} \ge q\,\lvert S_e \rvert\,v_e - \eta\,2^t$.
Since the exploitation ends at $T_{t+1} = D_t + 2^t$ and $(k_t + 1)\lvert S_e \rvert > 2^t$, we have $n < D_t + (q + 1)\lvert S_e \rvert$.
Since $\lvert S_e \rvert \le b_t$, we obtain $q\,\lvert S_e \rvert \ge n - D_t - b_t$, and the claim follows from $v_e \ge \gamma > 0$.

\emph{Growth.}
Let $p \le t$ be such that the rounds $p, \dots, t$ are $\eta$-good and admit $e_0$, and let $T_t \le n \le T_{t+1}$.
We apply the claim to the rounds $u = p, \dots, t$, at the time $T_{u+1}$ for $u < t$ and at the time $n$ for $u = t$.
Since $D_u = T_u + \ell_u$, the sum of the gains telescopes, and with $L_{T_p} \ge -p\,2^p$, we obtain
\begin{equation*}
  L_n \ge \Bigl(n - T_p - \sum_{u \le t} (\ell_u + b_u)\Bigr)\gamma - \eta\,2^{t+1} - p\,2^p. \tag{W}
\end{equation*}
Now let $\beta \ge 0$ be such that $v_{e_0} > \beta + 7\eta$, and let $\gamma = v_{e_0} - 2\eta$, so that $\gamma > \beta + 5\eta$.
Let $r_0 = e_0 + \lvert S_{e_0} \rvert + c_{e_0}$, so that $e_0$ is admitted in all the rounds $u \ge 2^{r_0}$.
Let $n$ be in round $t \ge 2^{r_0 + 1}$, and let $p = \lfloor t/2 \rfloor$, so that $e_0$ is admitted in the rounds $p, \dots, t$.
We have $T_p \le (t + 1)^5\,2^{t/2}$, $\sum_{u \le t} (\ell_u + b_u) \le 2(t + 1)^5$ and $p\,2^p \le (t + 1)^5\,2^{t/2}$.
If the rounds $p, \dots, t$ are $\eta$-good, (W) thus gives $L_n \ge \gamma n - (3\gamma + 1)(t + 1)^5\,2^{t/2} - 2\eta\,2^t$.
For $t$ large, we have $(3\gamma + 1)(t + 1)^5\,2^{t/2} \le \eta\,2^t$, and $2^t \le T_t + 1 \le n + 1$.
As a consequence, there exists $n_1 \ge 2$ such that the following holds for all $n \ge n_1$, with $t$ the round of $n$.
If the rounds $\lfloor t/2 \rfloor, \dots, t$ are $\eta$-good, then $L_n \ge \gamma n - 3\eta(n + 1) \ge (\beta + 2\eta) n - 3\eta \ge \beta n$.
A round $t' \ge \lfloor t/2 \rfloor$ satisfies $t \le 2t' + 1$, hence $n < T_{2t'+2}$.
Each round $t'$ is thus involved in this condition for at most $T_{2t'+2}$ values of $n$, and (R) gives
\begin{equation*}
  \sum_{n \ge 0} \Prob_\mu(L_n < \beta n) \le n_1 + \sum_{t' \ge 0} p_{t'}\,T_{2t'+2} < \infty. \tag{S}
\end{equation*}
Since the sequence determines $D^\star$ at $\mu$, for all real $\beta$ with $0 \le \beta < D^\star$, there is an expert $e_0$ with $j_{e_0} = i$ and $v_{e_0} > \beta$.
We apply (S) to such an expert, with $\eta = (v_{e_0} - \beta)/8$, and we obtain $\sum_n \Prob_\mu(L_n < \beta n) < \infty$ for all $\beta \in [0, D^\star)$.

\emph{Almost sure statements.}
By the Borel--Cantelli lemma, almost surely, for all rational $\beta \in [0, D^\star)$, we have $L_n \ge \beta n$ for all large $n$.
Let $\beta \in (0, D^\star)$ be rational, which exists since $D^\star > 0$, and let $n_0$ be such that $L_n \ge \beta n$ for all $n \ge n_0$.
For $n \ge n_0$ such that $\beta n \ge \log(1/(\delta w_i))$, we have $W^i_n \ge 1/(\delta w_i)$, hence $\tau_\delta \le n$.
As a consequence, $\tau_\delta \le \max(n_0, \log(1/(\delta w_i))/\beta + 1) < \infty$, and $\limsup_{\delta \to 0} \tau_\delta/\log(1/\delta) \le 1/\beta$.
We let $\beta \to D^\star$ along the rationals.

\emph{Expectation.}
Let $\beta \in (0, D^\star)$ and $N_\delta = \lceil \log(1/(\delta w_i))/\beta \rceil$.
For $n \ge N_\delta$, the event $\{\tau_\delta > n\}$ is contained in $\{L_n < \beta n\}$, hence
\[
  \E_\mu[\tau_\delta] = \sum_{n \ge 0} \Prob_\mu(\tau_\delta > n)
  \le N_\delta + \sum_{n \ge 0} \Prob_\mu(L_n < \beta n)
  \le \frac{\log(1/\delta)}{\beta} + C_\beta,
\]
where $C_\beta = \log(1/w_i)/\beta + 1 + \sum_n \Prob_\mu(L_n < \beta n)$ is finite and does not depend on $\delta$.
We obtain $\limsup_{\delta \to 0} \E_\mu[\tau_\delta]/\log(1/\delta) \le 1/\beta$, and we let $\beta \to D^\star$.
For $D^\star < \infty$ and $\eta > 0$ with $8\eta < D^\star$, we can choose $e_0$ with $j_{e_0} = i$ and $v_{e_0} > D^\star - \eta$, and then $\beta = D^\star - 8\eta$ satisfies $v_{e_0} > \beta + 7\eta$.
With (S) for these $e_0$, $\beta$ and $\eta$, we obtain $\E_\mu[\tau_\delta] \le \log(1/\delta)/(D^\star - 8\eta) + C(\eta)$ with $C(\eta) = C_{D^\star - 8\eta}$.
This is the bound stated after the theorem.
Finally, since $\Alt(\mu)$ is nonempty and $\tau_\delta < \infty$ $\mu$-almost surely, \cref{design-identification} gives $\E_\mu[\tau_\delta] \ge \kl(\delta, 1 - \delta)/D^\star$ for $\delta \le 1/2$.
Since $\kl(\delta, 1 - \delta)/\log(1/\delta) \to 1$ as $\delta \to 0$, this proves the limit.
\end{proof}

In the second direction of the next proof, the experts are the e-variables on tables of fixed size that we built in the proof of \cref{design-wald}, from the algorithms of item 2 stopped at bounded times.

\begin{proof}[Proof of \cref{design-experts-iff}]
\emph{Item 1 implies item 2.}
The algorithm of \cref{design-learning}, run with a sequence of experts that determines $D^\star$ at each $\mu \in \cM'$, is $\delta$-correct on $\cM$ for all $\delta \in (0, 1)$.
At each $\mu \in \cM'$ with $D^\star > 0$, item 2 of \cref{design-learning} gives $\E_\mu[\tau_\delta]/\log(1/\delta) \to 1/D^\star$.

\emph{Item 2 implies item 1: the payoffs.}
For $r \ge 0$, let $\delta_r = 1/(r + 3) \in (0, \frac12)$ and $B_r = (1 - \delta_r)/\delta_r$.
Let $\tau_r$ and $\hat\imath_r$ be the stopping time and the recommendation of the algorithm of item 2 at the level $\delta_r$.
For an answer $j$ and $T \ge 1$, let $V_{r,j,T} = B_r$ on the event $\{\tau_r \le T,\ \hat\imath_r = j\}$, and $V_{r,j,T} = 1/B_r$ elsewhere.
That variable is $\cH_{\tau_r \wedge T}$-measurable, with values in $[1/B_r, B_r]$.
For $\lambda \in \Alt_j$, we have $j \ne i^\star(\lambda)$, hence $p = \Prob_\lambda(\tau_r \le T,\ \hat\imath_r = j)$ is at most $\delta_r$ by $\delta_r$-correctness.
We obtain
\[
  \E_\lambda[V_{r,j,T}] = p\,\frac{1 - \delta_r}{\delta_r} + (1 - p)\,\frac{\delta_r}{1 - \delta_r} \le 1.
\]
Indeed, the middle term is nondecreasing in $p$ since $\delta_r \le 1/2$, and it is equal to $1$ at $p = \delta_r$.

\emph{Item 2 implies item 1: the experts.}
For $m \ge 1$ and $n \in \N^K \setminus \{0\}$, let $\tilde Z_{r,j,T,m,n}$ be the function $\tilde Z$ of Step 4 of the proof of \cref{design-wald}, built from the algorithm of level $\delta_r$ and from $m$ and $n$.
We take there $\sigma = \tau_r \wedge T$, $V = V_{r,j,T}$, $b = 1/B_r$, $B = B_r$ and $\Lambda = \Alt_j$, which satisfy the properties used in Steps 2 to 5 of that proof.
Hence $\tilde Z_{r,j,T,m,n}$ is a function of the table of size $n$, which does not depend on any instance.
Its values lie in $[\frac12, \frac12(1 + B_r^m)]$, and $\E_\lambda[\tilde Z_{r,j,T,m,n}] \le 1$ for $\lambda \in \Alt_j$.
That proof does not use that the algorithm stops under $\lambda$.
As a consequence, $(j, n, \tilde Z_{r,j,T,m,n})$ is an expert.
We add the experts $(j, (1, \dots, 1), 1)$, and we enumerate all these experts, for $r \ge 0$, $j \in \cI$, $T \ge 1$, $m \ge 1$ and $n \in \N^K \setminus \{0\}$, in a sequence.

\emph{Item 2 implies item 1: the values.}
Let $\mu \in \cM'$ and $j = i^\star(\mu)$.
The values of the experts with answer $j$ are at most $D^\star$ (as noted before \cref{design-learning}).
It is thus enough to show that, for all real $t < D^\star$, some expert with answer $j$ has a value larger than $t$.
If $t < 0$, the expert $(j, (1, \dots, 1), 1)$ has value $0 > t$.
Suppose that $0 \le t < D^\star$, and let $t_1$ be a real such that $t < t_1 < D^\star$.
By item 2, we have $\E_\mu[\tau_r] \le \log(1/\delta_r)/t_1$ for all large $r$.
Since $\kl(\delta, 1 - \delta)/\log(1/\delta) \to 1 > t/t_1$ as $\delta \to 0$, we can fix $r$ such that $\E_\mu[\tau_r] < \infty$ and $t\,\E_\mu[\tau_r] < \kl(\delta_r, 1 - \delta_r)$.
We write $\delta$, $\tau$, $\hat\imath$ and $B$ for $\delta_r$, $\tau_r$, $\hat\imath_r$ and $B_r$.
We let $E = \E_\mu[\tau]$, $\kappa = \kl(\delta, 1 - \delta)$, $\Delta = \kappa - tE > 0$ and $C = \log B > 0$.
Since $\tau < \infty$ $\mu$-almost surely, $\delta$-correctness at $\mu$ gives $\Prob_\mu(\tau \le T,\ \hat\imath = j) \ge 1 - \delta - \Prob_\mu(\tau > T)$ for all $T \ge 1$.
Since $(1 - 2\delta)\,C = \kappa$, we obtain
\[
  \E_\mu[\log V_{r,j,T}] = \bigl(2\,\Prob_\mu(\tau \le T,\ \hat\imath = j) - 1\bigr)\,C \ge \kappa - 2\,C\,\Prob_\mu(\tau > T).
\]
We choose $T$ such that $2\,C\,\Prob_\mu(\tau > T) < \Delta/3$, we let $\varepsilon = \Delta/(3(tK + 1))$, and we choose $m \ge 1$ such that $m\Delta/3 > \log 2 + C K T^2/\varepsilon^2 + tK$.
Let $x^T = \E_\mu[N(\tau \wedge T)]$, which satisfies $\sum_a x^T_a \le E$, and let $n_a = \lceil m(x^T_a + \varepsilon) \rceil$ for all arms $a$.
Then $n \ne 0$ and $\lvert n \rvert \le mE + m\varepsilon K + K$.
The bounds ($\dagger$) and ($\ddagger$) of the proof of \cref{design-wald} give
\[
  \E_\mu\bigl[\log \tilde Z_{r,j,T,m,n}\bigr] \ge m\bigl(\kappa - 2\,C\,\Prob_\mu(\tau > T)\bigr) - \log 2 - \frac{C K T^2}{\varepsilon^2}
  > m\kappa - \frac{m\Delta}{3} - \log 2 - \frac{C K T^2}{\varepsilon^2}.
\]
Moreover, $t \varepsilon K \le \Delta/3$, hence $t\,\lvert n \rvert \le m t E + m\Delta/3 + tK$.
As a consequence, $\E_\mu[\log \tilde Z_{r,j,T,m,n}] - t\,\lvert n \rvert > m\Delta/3 - \log 2 - C K T^2/\varepsilon^2 - tK > 0$.
The value of the expert $(j, n, \tilde Z_{r,j,T,m,n})$ at $\mu$ is thus larger than $t$, and the sequence determines $D^\star$ at $\mu$.
\end{proof}

\section{The statements in Lean}\label{app:lean}

For each numbered statement of the main text, we list the Lean declarations that prove it.
Each declaration is a link to the website of the library that contains it, or to the source code of this paper.
The link \textsf{Lean} at the end of each statement leads to its row in this table, and the statement number in each row leads back to the statement.

{\small
\begin{longtable}{@{}>{\raggedright\arraybackslash}p{3.4cm}>{\raggedright\arraybackslash}p{11.0cm}@{}}
\toprule Statement & Lean \\ \midrule \endhead
\leavevmode\hypertarget{leanrow.defs-evariable}{}\cref{defs-evariable} & \leanlist{ProbabilityTheory.IsEVar} \\
\leavevmode\hypertarget{leanrow.defs-effective}{}\cref{defs-effective} & \leanlist{ProbabilityTheory.effectiveSet} \\
\leavevmode\hypertarget{leanrow.defs-divergence}{}\cref{defs-divergence} & \leanlist{ProbabilityTheory.klIntegral, ProbabilityTheory.klInf} \\
\leavevmode\hypertarget{leanrow.defs-numeraire}{}\cref{defs-numeraire} & \leanlist{ProbabilityTheory.IsNumeraire, ProbabilityTheory.numeraire, ProbabilityTheory.ripr} \\
\leavevmode\hypertarget{leanrow.defs-eprocess}{}\cref{defs-eprocess} & \leanlist{ProbabilityTheory.IsEProcess, ProbabilityTheory.IsTestSupermartingale} \\
\leavevmode\hypertarget{leanrow.defs-iid}{}\cref{defs-iid} & \leanlist{ProbabilityTheory.sampleNull, ProbabilityTheory.iidNull} \\
\leavevmode\hypertarget{leanrow.power-one-test}{}\cref{power-one-test} & \leanlist{ProbabilityTheory.IsLevelStoppingTime} \\
\leavevmode\hypertarget{leanrow.calibration-pvariable}{}\cref{calibration-pvariable} & \leanlist{ProbabilityTheory.IsPVar} \\
\leavevmode\hypertarget{leanrow.rate-an}{}\cref{rate-an} & \leanlist{ProbabilityTheory.maxLogGrowth} \\
\leavevmode\hypertarget{leanrow.rate-superadditive}{}\cref{rate-superadditive} & \leanlist{ProbabilityTheory.maxLogGrowth_add_le, ProbabilityTheory.tendsto_maxLogGrowth_div_bipolarRate} \\
\leavevmode\hypertarget{leanrow.rate-d}{}\cref{rate-d} & \leanlist{ProbabilityTheory.bipolarRate} \\
\leavevmode\hypertarget{leanrow.design-setting}{}\cref{design-setting} & \leanlist{Bandits.ArrayModel.arrayMeasure, ProbabilityTheory.arrayLaw, Bandits.ArrayModel.IsStoppedVar} \\
\leavevmode\hypertarget{leanrow.design-correct}{}\cref{design-correct} & \leanlist{LMLExplore.Identification.IdentTask.alt, LMLExplore.Identification.IdentTask.answerValue, LMLExplore.Identification.IdentTask.charTime, LMLExplore.Identification.IdentTask.IsDeltaCorrectOnStop} \\
\leavevmode\hypertarget{leanrow.rate-chain}{}\cref{rate-chain} & \leanlist{ProbabilityTheory.maxLogGrowth_one_le_bipolarRate, ProbabilityTheory.bipolarRate_le_klInf, ProbabilityTheory.bipolarRate_singleton, ProbabilityTheory.bipolarRate_anti} \\
\leavevmode\hypertarget{leanrow.rate-two-coins}{}\cref{rate-two-coins} & \leanlist{ProbabilityTheory.convexHull_subset_effectiveSet, ProbabilityTheory.maxEPower_eq_zero_of_mem_effectiveSet, ProbabilityTheory.maxLogGrowth_one, ProbabilityTheory.bipolarRate_eq_klInf_of_finite, LMLExplore.klDiv_bernoulliMeasure} \\
\leavevmode\hypertarget{leanrow.rate-wald}{}\cref{rate-wald} & \leanlist{ProbabilityTheory.IsEProcess.eintegral_log_stoppedValue_le_mul_bipolarRate} \\
\leavevmode\hypertarget{leanrow.rate-stopping}{}\cref{rate-stopping} & \leanlist{ProbabilityTheory.toENNReal_log_inv_div_bipolarRate_le_lintegral} \\
\leavevmode\hypertarget{leanrow.rate-tests}{}\cref{rate-tests} & \leanlist{ProbabilityTheory.exists_isLevelStoppingTime_limsup_lintegral_div_log_le} \\
\leavevmode\hypertarget{leanrow.rate-as-upper}{}\cref{rate-as-upper} & \leanlist{ProbabilityTheory.ae_limsup_log_div_le_bipolarRate, ProbabilityTheory.IsEProcess.ae_limsup_log_div_le_bipolarRate} \\
\leavevmode\hypertarget{leanrow.rate-as-numeraire}{}\cref{rate-as-numeraire} & \leanlist{ProbabilityTheory.ae_tendsto_log_numeraire_div_bipolarRate} \\
\leavevmode\hypertarget{leanrow.rate-stein}{}\cref{rate-stein} & \leanlist{ProbabilityTheory.tendsto_neg_log_minTestSize_div_bipolarRate} \\
\leavevmode\hypertarget{leanrow.rate-slope}{}\cref{rate-slope} & \leanlist{ProbabilityTheory.ae_limsup_log_inv_div_le_bipolarRate, ProbabilityTheory.isPVar_inv_numeraire, ProbabilityTheory.ae_tendsto_log_numeraire_div_bipolarRate} \\
\leavevmode\hypertarget{leanrow.rate-and-entropy-game}{}\cref{rate-and-entropy-game} & \leanlist{ProbabilityTheory.betPayoff, ProbabilityTheory.iSup_iInf_betPayoff_sampleNull_eq_maxLogGrowth, ProbabilityTheory.iInf_iSup_betPayoff_sampleNull_eq_mul_klInf, ProbabilityTheory.tendsto_iSup_iInf_betPayoff_sampleNull_div_bipolarRate} \\
\leavevmode\hypertarget{leanrow.rate-and-entropy-envelopes}{}\cref{rate-and-entropy-envelopes} & \leanlist{MeasureTheory.tauNbhdInf, MeasureTheory.tauEnvelope, MeasureTheory.seqTauEnvelope} \\
\leavevmode\hypertarget{leanrow.rate-and-entropy-variational}{}\cref{rate-and-entropy-variational} & \leanlist{ProbabilityTheory.maxLogGrowth_le_tauEnvelope, ProbabilityTheory.tauEnvelope_le_mul_bipolarRate, ProbabilityTheory.bipolarRate_eq_iSup_tauEnvelope_div, ProbabilityTheory.tendsto_tauEnvelope_div_bipolarRate, ProbabilityTheory.maxEPower_le_tauEnvelope_klInf, ProbabilityTheory.tauEnvelope_klInf_le_bipolarRate, ProbabilityTheory.bipolarRate_le_klInf} \\
\leavevmode\hypertarget{leanrow.rate-and-entropy-semicontinuity}{}\cref{rate-and-entropy-semicontinuity} & \leanlist{ProbabilityTheory.bipolarRate_eq_klInf_of_forall_exists_forall_le} \\
\leavevmode\hypertarget{leanrow.rate-and-entropy-finite}{}\cref{rate-and-entropy-finite} & \leanlist{ProbabilityTheory.bipolarRate_eq_klInf_of_finite_measurableSet, ProbabilityTheory.bipolarRate_eq_klInf_of_finite} \\
\leavevmode\hypertarget{leanrow.complete-classes-null}{}\cref{complete-classes-null} & \leanlist{ProbabilityTheory.constraintNull, ProbabilityTheory.mem_constraintNull_iff} \\
\leavevmode\hypertarget{leanrow.complete-classes-bets}{}\cref{complete-classes-bets} & \leanlist{ProbabilityTheory.constraintBets, ProbabilityTheory.mem_constraintBets_iff} \\
\leavevmode\hypertarget{leanrow.complete-classes-noarbitrage}{}\cref{complete-classes-noarbitrage} & \leanlist{ProbabilityTheory.NoArbitrageOn, ProbabilityTheory.noArbitrageOn_iff} \\
\leavevmode\hypertarget{leanrow.betting-bets-suffice}{}\cref{betting-bets-suffice} & \leanlist{ProbabilityTheory.maxEPower_constraintNull_eq_iSup_eintegral_log, ProbabilityTheory.maxEPower_constraintNull_le_iSup_eintegral_log_of_noArbitrageOn, ProbabilityTheory.iSup_eintegral_log_ofReal_one_add_eq_top} \\
\leavevmode\hypertarget{leanrow.betting-dual}{}\cref{betting-dual} & \leanlist{ProbabilityTheory.klInf_constraintNull_eq_iSup_eintegral_log, ProbabilityTheory.klInf_constraintNull_eq_maxEPower, ProbabilityTheory.klInf_constraintNull_le_maxEPower_of_noArbitrageOn, ProbabilityTheory.exists_mem_constraintBets_eintegral_log_eq_klInf, ProbabilityTheory.klInf_constraintNull_lt_top_iff, ProbabilityTheory.absolutelyContinuousSet_of_klInf_ne_top, ProbabilityTheory.eintegral_log_ofReal_one_add_lt_iSup_of_not_absolutelyContinuousSet} \\
\leavevmode\hypertarget{leanrow.betting-rate}{}\cref{betting-rate} & \leanlist{ProbabilityTheory.klInf_constraintNull_eq_maxEPower, ProbabilityTheory.maxLogGrowth_one, ProbabilityTheory.bipolarRate_eq_klInf_of_klInf_le_maxLogGrowth_one, ProbabilityTheory.maxLogGrowth_eq_mul_of_klInf_le_maxLogGrowth_one, ProbabilityTheory.klInf_constraintNull_lt_top_iff, ProbabilityTheory.exists_mem_constraintBets_eintegral_log_eq_klInf, ProbabilityTheory.numeraire_sampleNull_constraintNull_ae_eq_prod} \\
\leavevmode\hypertarget{leanrow.betting-limits}{}\cref{betting-limits} & \leanlist{BanditRate.klInf_constraintNull_halfMeanConstraint, BanditRate.log_two_lt_klDiv_of_mem_constraintNull_halfMeanConstraint, ProbabilityTheory.isEVar_ofReal_one_add_of_mem_constraintBets, ProbabilityTheory.isEVar_meanZeroPosVarNull_iff, ProbabilityTheory.maxLogGrowth_meanZeroPosVarNull, ProbabilityTheory.klInf_constraintNull_eq_maxEPower, BanditRate.not_integrable_id_cauchyMeasure_and_klInf_eq_zero, BanditRate.maxEPower_expDyadicLaw_eq_zero_and_klInf_eq_top, BanditRate.not_forall_absolutelyContinuous_halfDiracNull, ProbabilityTheory.klInf_finitelySupported_mixtures, ProbabilityTheory.maxLogGrowth_finitelySupported_mixtures_eq_zero, ProbabilityTheory.absolutelyContinuousSet_of_klInf_ne_top, ProbabilityTheory.integrable_posLog_of_klInf_constraintNull_ne_top, ProbabilityTheory.klInf_constraintNull_eq_maxEPower_of_klInf_ne_top} \\
\leavevmode\hypertarget{leanrow.rate-and-entropy-saturation}{}\cref{rate-and-entropy-saturation} & \leanlist{ProbabilityTheory.iidSaturation} \\
\leavevmode\hypertarget{leanrow.rate-and-entropy-countable}{}\cref{rate-and-entropy-countable} & \leanlist{ProbabilityTheory.pointwiseClosure, ProbabilityTheory.bipolarRate_eq_klInf_pointwiseClosure, ProbabilityTheory.exists_mem_pointwiseClosure_bipolarRate_eq_klIntegral, ProbabilityTheory.bipolarRate_eq_klInf_iidSaturation, ProbabilityTheory.mem_effectiveSet_sampleNull_iff_exists_le_lintegral_pi} \\
\leavevmode\hypertarget{leanrow.rate-and-entropy-generalized}{}\cref{rate-and-entropy-generalized} & \leanlist{ProbabilityTheory.blockLaws, ProbabilityTheory.generalizedNullLaws, ProbabilityTheory.partitionDivergence, MeasureTheory.countablyAdditivePart} \\
\leavevmode\hypertarget{leanrow.rate-and-entropy-general}{}\cref{rate-and-entropy-general} & \leanlist{ProbabilityTheory.bipolarRate_eq_iInf_generalizedNullLaws, ProbabilityTheory.exists_mem_generalizedNullLaws_bipolarRate_eq, ProbabilityTheory.bipolarRate_eq_iSup_iInf_klDiv_map, ProbabilityTheory.partitionDivergence_add_le_of_mem_generalizedNullLaws, ProbabilityTheory.tendsto_partitionDivergence_div_of_mem_generalizedNullLaws} \\
\leavevmode\hypertarget{leanrow.rate-and-entropy-gap}{}\cref{rate-and-entropy-gap} & \leanlist{ProbabilityTheory.klInf_cond_dirac_mixtures, ProbabilityTheory.bipolarRate_cond_dirac_mixtures, ProbabilityTheory.isClosed_cond_dirac_mixtures} \\
\leavevmode\hypertarget{leanrow.rate-and-entropy-sequential}{}\cref{rate-and-entropy-sequential} & \leanlist{ProbabilityTheory.tauEnvelope_klInf_le_bipolarRate, ProbabilityTheory.bipolarRate_le_seqTauEnvelope, MeasureTheory.seqTauEnvelope_le} \\
\leavevmode\hypertarget{leanrow.rate-and-entropy-coset}{}\cref{rate-and-entropy-coset} & \leanlist{ProbabilityTheory.maxLogGrowth_one_coset_mixtures_eq_zero, ProbabilityTheory.klInf_coset_mixtures, ProbabilityTheory.bipolarRate_coset_mixtures, ProbabilityTheory.exists_coset_mixture_forall_abs_integral_sub_le, ProbabilityTheory.tauEnvelope_klInf_coset_mixtures_eq_zero, BanditRate.maxLogGrowth_two_cosetNull_zero, ProbabilityTheory.seqTauEnvelope_klInf_coset_mixtures, MeasureTheory.seqTauEnvelope_le_liminf} \\
\leavevmode\hypertarget{leanrow.rate-and-entropy-finite-support}{}\cref{rate-and-entropy-finite-support} & \leanlist{ProbabilityTheory.maxLogGrowth_finitelySupported_mixtures_eq_zero, ProbabilityTheory.bipolarRate_finitelySupported_mixtures_eq_zero, ProbabilityTheory.klInf_finitelySupported_mixtures, ProbabilityTheory.tauEnvelope_klInf_finitelySupported_mixtures_eq_zero, ProbabilityTheory.seqTauEnvelope_klInf_finitelySupported_mixtures} \\
\leavevmode\hypertarget{leanrow.rate-and-entropy-no-envelope}{}\cref{rate-and-entropy-no-envelope} & \leanlist{ProbabilityTheory.not_exists_forall_bipolarRate_eq_envelopes, ProbabilityTheory.maxLogGrowth_one_coset_mixtures_eq_zero, ProbabilityTheory.maxLogGrowth_finitelySupported_mixtures_eq_zero, ProbabilityTheory.tauEnvelope_klInf_coset_mixtures_eq_zero, ProbabilityTheory.tauEnvelope_klInf_finitelySupported_mixtures_eq_zero, ProbabilityTheory.seqTauEnvelope_klInf_coset_mixtures, ProbabilityTheory.seqTauEnvelope_klInf_finitelySupported_mixtures, ProbabilityTheory.klInf_coset_mixtures, ProbabilityTheory.klInf_finitelySupported_mixtures, ProbabilityTheory.bipolarRate_coset_mixtures, ProbabilityTheory.bipolarRate_finitelySupported_mixtures_eq_zero} \\
\leavevmode\hypertarget{leanrow.universal-attain}{}\cref{universal-attain} & \leanlist{ProbabilityTheory.AttainsBipolarRate} \\
\leavevmode\hypertarget{leanrow.universal-countable}{}\cref{universal-countable} & \leanlist{ProbabilityTheory.exists_attainsBipolarRate_tfae, ProbabilityTheory.exists_isEProcess_attainsBipolarRate_of_le_iSup, ProbabilityTheory.exists_isEProcess_tendsto_hittingAfter_div_log_of_le_iSup} \\
\leavevmode\hypertarget{leanrow.universal-family}{}\cref{universal-family} & \leanlist{ProbabilityTheory.exists_iSup_integral_div_eq_bipolarRate} \\
\leavevmode\hypertarget{leanrow.universal-dominated-separable}{}\cref{universal-dominated-separable} & \leanlist{MeasureTheory.IsTVSeparable.exists_isProbabilityMeasure_absolutelyContinuous, MeasureTheory.isTVSeparable_setOf_absolutelyContinuous} \\
\leavevmode\hypertarget{leanrow.universal-eprocess}{}\cref{universal-eprocess} & \leanlist{ProbabilityTheory.exists_isEProcess_ae_tendsto_log_div_bipolarRate} \\
\leavevmode\hypertarget{leanrow.universal-convex}{}\cref{universal-convex} & \leanlist{ProbabilityTheory.klInf_finitelySupported_mixtures, ProbabilityTheory.maxLogGrowth_finitelySupported_mixtures_eq_zero, ProbabilityTheory.bipolarRate_finitelySupported_mixtures_eq_zero, ProbabilityTheory.exists_isEProcess_ae_tendsto_log_div_bipolarRate} \\
\leavevmode\hypertarget{leanrow.universal-tests}{}\cref{universal-tests} & \leanlist{ProbabilityTheory.exists_iSup_integral_div_eq_bipolarRate, ProbabilityTheory.exists_isEProcess_attainsBipolarRate_of_le_iSup, ProbabilityTheory.exists_isEProcess_tendsto_hittingAfter_div_log, ProbabilityTheory.IsEProcess.isLevelStoppingTime_hittingAfter} \\
\leavevmode\hypertarget{leanrow.universal-prior-numeraire}{}\cref{universal-prior-numeraire} & \leanlist{ProbabilityTheory.numeraire} \\
\leavevmode\hypertarget{leanrow.universal-regret}{}\cref{universal-regret} & \leanlist{ProbabilityTheory.maxLogGrowth_le_eintegral_log_numeraire_bind_add} \\
\leavevmode\hypertarget{leanrow.universal-mixture}{}\cref{universal-mixture} & \leanlist{ProbabilityTheory.ae_tendsto_log_numeraire_bind_div_bipolarRate, ProbabilityTheory.ae_eventually_log_le_log_numeraire_bind_add} \\
\leavevmode\hypertarget{leanrow.universal-mixture-mean}{}\cref{universal-mixture-mean} & \leanlist{ProbabilityTheory.tendsto_eintegral_log_numeraire_bind_div_bipolarRate} \\
\leavevmode\hypertarget{leanrow.design-value}{}\cref{design-value} & \leanlist{ProbabilityTheory.designValue, ProbabilityTheory.designRate, ProbabilityTheory.designGrowth} \\
\leavevmode\hypertarget{leanrow.design-blocks}{}\cref{design-blocks} & \leanlist{ProbabilityTheory.designValue_zero, ProbabilityTheory.designValue_mono, ProbabilityTheory.designValue_anti, ProbabilityTheory.maxLogGrowth_designLaw, ProbabilityTheory.designRate_eq_iSup_bipolarRate, ProbabilityTheory.designRate_unique, ProbabilityTheory.designGrowth_le_designRate_mul} \\
\leavevmode\hypertarget{leanrow.design-wald}{}\cref{design-wald} & \leanlist{Bandits.ArrayModel.eintegral_log_le_designRate_mul_lintegral, Learning.IsAlgEnvSeq.eintegral_log_le_designRate_mul_lintegral, Bandits.ArrayModel.eintegral_log_le_designGrowth, Learning.IsAlgEnvSeq.eintegral_log_le_designGrowth} \\
\leavevmode\hypertarget{leanrow.design-infinite-mean}{}\cref{design-infinite-mean} & \leanlist{Bandits.ArrayModel.eintegral_log_le_designRate_mul_lintegral} \\
\leavevmode\hypertarget{leanrow.design-never-stops}{}\cref{design-never-stops} & \leanlist{BanditRate.designRate_mul_lt_eintegral_log_of_stopSet_empty} \\
\leavevmode\hypertarget{leanrow.design-entropy}{}\cref{design-entropy} & \leanlist{ProbabilityTheory.designGrowth_le_weightedKLInf, ProbabilityTheory.designRate_le_iSup_weightedKLInf, Bandits.ArrayModel.eintegral_log_le_iInf_sum_mul_klDiv, Learning.IsAlgEnvSeq.eintegral_log_le_iInf_sum_mul_klDiv} \\
\leavevmode\hypertarget{leanrow.design-transportation}{}\cref{design-transportation} & \leanlist{LMLExplore.Identification.klBer_measureReal_histOutputMeasure_le} \\
\leavevmode\hypertarget{leanrow.design-identification}{}\cref{design-identification} & \leanlist{LMLExplore.Identification.IdentTask.IsDeltaCorrectOnStop.klBer_div_designRate_le_expectedStoppingTime, LMLExplore.Identification.IdentTask.designRate_le_inv_charTime, LMLExplore.Identification.IdentTask.IsDeltaCorrectOnStop.klBer_le_designGrowth} \\
\leavevmode\hypertarget{leanrow.design-testing}{}\cref{design-testing} & \leanlist{ProbabilityTheory.tendsto_iInf_expectedStoppingTime_div_log, Learning.IdentAlg.IsLevelTest.toENNReal_log_inv_div_designRate_le_expectedStoppingTime, Bandits.ArrayModel.eintegral_log_le_designRate_mul_lintegral} \\
\leavevmode\hypertarget{leanrow.design-learning}{}\cref{design-learning} & \leanlist{LMLExplore.Identification.designLearning, LMLExplore.Identification.IdentTask.isDeltaCorrectOnStop_designLearning, LMLExplore.Identification.IdentTask.stopsAS_designLearning, LMLExplore.Identification.IdentTask.ae_eventually_stoppingTime_designLearning_le, LMLExplore.Identification.IdentTask.tendsto_expectedStoppingTime_designLearning_div_log} \\
\leavevmode\hypertarget{leanrow.design-experts-separable}{}\cref{design-experts-separable} & \leanlist{LMLExplore.Identification.IdentTask.exists_isExpert_determinesDesignRate_of_forall_exists_etvDist_lt} \\
\leavevmode\hypertarget{leanrow.design-experts}{}\cref{design-experts} & \leanlist{LMLExplore.Identification.IdentTask.exists_isExpert_determinesDesignRate_of_absolutelyContinuous} \\
\leavevmode\hypertarget{leanrow.design-learning-dominated}{}\cref{design-learning-dominated} & \leanlist{LMLExplore.Identification.IdentTask.exists_isExpert_determinesDesignRate_of_absolutelyContinuous, LMLExplore.Identification.designLearning, LMLExplore.Identification.IdentTask.isDeltaCorrectOnStop_designLearning, LMLExplore.Identification.IdentTask.stopsAS_designLearning, LMLExplore.Identification.IdentTask.ae_eventually_stoppingTime_designLearning_le, LMLExplore.Identification.IdentTask.tendsto_expectedStoppingTime_designLearning_div_log} \\
\leavevmode\hypertarget{leanrow.design-countable}{}\cref{design-countable} & \leanlist{ProbabilityTheory.designRate_eq_iSup_iInf_sum_mul_klIntegral_of_countable, BanditRate.exists_isMinOn_sum_mul_klIntegral_instancePointwiseClosure, ProbabilityTheory.designRate_eq_iSup_weightedKLInf_of_finite, LMLExplore.Identification.IdentTask.designRate_eq_inv_charTime_of_finite, ProbabilityTheory.designGrowth_eq_weightedKLInf_of_finite} \\
\leavevmode\hypertarget{leanrow.design-vacuous}{}\cref{design-vacuous} & \leanlist{ProbabilityTheory.klInf_cond_dirac_mixtures, LMLExplore.Identification.IdentTask.charTime_eq_zero_of_cond_dirac_mixtures, ProbabilityTheory.designRate_cond_dirac_mixtures, LMLExplore.Identification.IdentTask.IsDeltaCorrectOnStop.klBer_div_designRate_le_expectedStoppingTime, ProbabilityTheory.tendsto_iInf_expectedStoppingTime_div_log} \\
\leavevmode\hypertarget{leanrow.design-two-arms}{}\cref{design-two-arms} & \leanlist{ProbabilityTheory.closedNullTwoSources, ProbabilityTheory.not_absolutelyContinuous_cond_dirac_mixture, ProbabilityTheory.iSup_weightedKLInf_closedNullTwoSources_bernoulli, ProbabilityTheory.designValue_anti, ProbabilityTheory.designValue_le_mul_bipolarRate_of_forall_ne, ProbabilityTheory.designValue_le_sum_mul_klDiv, ProbabilityTheory.designRate_closedNullTwoSources_bernoulli, LMLExplore.Identification.IdentTask.IsDeltaCorrectOnStop.klBer_div_designRate_le_expectedStoppingTime, ProbabilityTheory.instancePointwiseClosure_closedNullTwoSources, ProbabilityTheory.bipolarRate_cond_dirac_mixtures_eq_klIntegral, ProbabilityTheory.designRate_eq_iSup_iInf_sum_mul_klIntegral_of_countable} \\
\leavevmode\hypertarget{leanrow.design-experts-iff}{}\cref{design-experts-iff} & \leanlist{LMLExplore.Identification.IdentTask.exists_isExpert_determinesDesignRate_iff_exists_identAlg, LMLExplore.Identification.IdentTask.exists_isExpert_determinesDesignRate_of_isDeltaCorrectOnStop} \\
\leavevmode\hypertarget{leanrow.design-testfunctions}{}\cref{design-testfunctions} & \leanlist{ProbabilityTheory.testEnvelope_le_designGrowth, ProbabilityTheory.designGrowth_le_weightedKLInf, ProbabilityTheory.iSup_testEnvelope_le_designRate, ProbabilityTheory.designRate_le_iSup_weightedKLInf, ProbabilityTheory.designGrowth_eq_weightedKLInf_of_testEnvelope_eq, ProbabilityTheory.designRate_eq_iSup_weightedKLInf_of_testEnvelope_eq, LMLExplore.Identification.IdentTask.exists_isExpert_determinesDesignRate_of_testEnvelope_eq, LMLExplore.Identification.IdentTask.designRate_eq_inv_charTime_of_testEnvelope_eq} \\
\leavevmode\hypertarget{leanrow.design-weak}{}\cref{design-weak} & \leanlist{LMLExplore.Identification.IdentTask.exists_isExpert_determinesDesignRate_of_isCompact, LMLExplore.Identification.IdentTask.designRate_eq_inv_charTime_of_isCompact, ProbabilityTheory.designGrowth_eq_weightedKLInf_of_isCompact, LMLExplore.Identification.designRate_baiTask_unitIntervalLaws_pos, LMLExplore.Identification.designRate_baiTask_unitIntervalLaws_eq_inv_charTime, LMLExplore.Identification.designRate_baiTask_unitIntervalLaws_le_log_two, LMLExplore.Identification.exists_isExpert_determinesDesignRate_baiTask_unitIntervalLaws, LMLExplore.Identification.exists_identAlg_isDeltaPAC_attainsCharTime_baiTask_unitIntervalLaws} \\
\leavevmode\hypertarget{leanrow.identification-family}{}\cref{identification-family} & \leanlist{LMLExplore.Identification.baiTask} \\
\leavevmode\hypertarget{leanrow.design-expfam}{}\cref{design-expfam} & \leanlist{LMLExplore.Identification.designGrowth_baiTask_restrict_eq_iInf_sum_mul_expFamilyDiv, LMLExplore.Identification.designRate_baiTask_restrict_eq_inv_charTime, LMLExplore.Identification.exists_isExpert_determinesDesignRate_baiTask_restrict} \\
\leavevmode\hypertarget{leanrow.universal-bits}{}\cref{universal-bits} & \leanlist{BanditRate.bitLaw_eq_withDensity, ProbabilityTheory.bipolarRate_singleton, BanditRate.tvDist_bitLaw, BanditRate.not_isTVSeparable_range_bitLaw, BanditRate.not_exists_isEProcess_attainsBipolarRate_bitLaw, BanditRate.not_exists_isLevelStoppingTime_forall_bitLaw} \\
\leavevmode\hypertarget{leanrow.universal-target}{}\cref{universal-target} & \leanlist{ProbabilityTheory.convexHull_subset_effectiveSet, ProbabilityTheory.maxEPower_eq_zero_of_mem_effectiveSet, ProbabilityTheory.maxLogGrowth_one, ProbabilityTheory.bipolarRate_eq_klInf_of_finite, LMLExplore.klDiv_bernoulliMeasure, ProbabilityTheory.ae_tendsto_log_numeraire_bind_div_bipolarRate, ProbabilityTheory.tendsto_eintegral_log_numeraire_bind_div_bipolarRate} \\
\leavevmode\hypertarget{leanrow.universal-support}{}\cref{universal-support} & \leanlist{BanditRate.tendsto_digitLaw_fairCoins, BanditRate.klDiv_fairCoins_digitLaw, BanditRate.limsup_eintegral_log_numeraire_digitPrior_div_le} \\
\bottomrule
\end{longtable}}

\section{The hypotheses of the main theorems}\label{app:hypotheses}

For each main result, we list its hypotheses beyond the setting of its section, and we mark each of them with one of four keywords.
\emph{Needed}: the conclusion can fail without the hypothesis, and we give an example.
\emph{Not needed}: the conclusion holds without it.
\emph{Needed for the statement}: without it, the conclusion is not defined.
\emph{Open}: the proof uses it, and we do not know whether the conclusion holds without it.
When a needed hypothesis can be replaced by another one, we say so.
The theorems that are not listed have no hypothesis beyond the setting of their section, except \cref{rate-and-entropy-coset}, which is about a specific null, and \cref{design-transportation}, which we quote from the literature.

\paragraph{\Cref{rate-wald}}
\begin{itemize}
\item $\E_Q[\tau] < \infty$: \emph{not needed}. The Lean statement assumes only $\tau < \infty$ $Q$-almost surely, with $0 \cdot \infty = 0$. That weaker hypothesis is needed for $W_\tau$ to be defined.
\item $\cP$ nonempty, as in the definition of a null: \emph{needed}. For the empty null, any process is an e-process and $d_\star = \infty$. At $\tau = 0$, the right side is $0 \cdot \infty = 0$, while $W_0 = 2$ is allowed.
\end{itemize}

\paragraph{\Cref{rate-tests}}
\begin{itemize}
\item $d' < d_\star(Q, \cP)$: \emph{needed}. For $d' > d_\star$, the conclusion contradicts \cref{rate-stopping}.
\item $d' > 0$: \emph{needed for the statement}. The bound is $1/d'$.
\end{itemize}

\paragraph{\Cref{rate-stein}}
\begin{itemize}
\item $\beta > 0$: \emph{needed}. For $\beta = 0$, the empty set has power at least $\beta$ and size $0$, hence the exponent is $\infty$, while $d_\star$ can be finite.
\item $\beta < 1$: \emph{needed}. For $\cX = \{0, 1\}$, $Q = \Ber(1/2)$ and $\cP = \{\Ber(1/4)\}$, a set of power one contains all the strings, hence the exponent is $0 < d_\star$.
\end{itemize}

\paragraph{\Cref{rate-and-entropy-semicontinuity}}
\begin{itemize}
\item $\KLinf(\cdot, \cP)$ lower semicontinuous at $Q$ in the neighborhood sense: \emph{needed}. In \cref{rate-and-entropy-finite-support}, $d_\star = 0 < \KLinf$ (see also \citealt[Proposition~5.4]{ram2026optimal}). The conclusion can also hold without it (\cref{rate-and-entropy-coset}).
\end{itemize}

\paragraph{\Cref{rate-and-entropy-finite}}
\begin{itemize}
\item finitely many measurable sets: \emph{needed}. In \cref{rate-and-entropy-gap}, a null on $\N$, $d_\star = \log 2 < \KLinf = \infty$.
\end{itemize}

\paragraph{\Cref{betting-dual}}
\begin{itemize}
\item $\E_Q[\log^+|g_i|] < \infty$ for every $i$: \emph{needed}. In item 2 of \cref{betting-limits}, $\KLinf(Q, \cP_g) = \infty$, while all the e-variables are at most $1$.
\item finitely many constraints: \emph{open}. The proof uses compact sets of weights and a theorem of the alternative.
\end{itemize}

\paragraph{\Cref{betting-rate}}
\begin{itemize}
\item $\E_Q[\log^+|g_i|] < \infty$ for every $i$: \emph{needed}. In item 2 of \cref{betting-limits}, $a_1 = d_\star = 0 < \KLinf = \infty$.
\end{itemize}

\paragraph{\Cref{rate-and-entropy-countable}}
\begin{itemize}
\item a countable alphabet, with the $\sigma$-algebra of all its subsets: \emph{open}. For general spaces, this is \cref{rate-and-entropy-open-single-letter}. \cref{rate-and-entropy-general} gives a formula on any space.
\end{itemize}

\paragraph{\Cref{universal-eprocess}}
\begin{itemize}
\item $(\cX, \cA)$ countably generated: \emph{needed}. \cref{universal-bits} gives a class dominated by a probability measure on $\{0, 1\}^I$, with $I$ uncountable, on which no e-process attains the rate. Both hypotheses can be replaced by the separability of the class of alternatives in total variation, which holds for the countable classes \citep[Proposition~3.25(a)]{ramdas2026complete}.
\item the alternatives dominated by one $\sigma$-finite measure $\rho$: \emph{needed}. \cref{universal-borel} gives a Borel null and a compact class of alternatives on which no e-process attains the rate. \cref{universal-countable} characterizes the classes on which an e-process attains the rate.
\end{itemize}

\paragraph{\Cref{universal-tests}}
\begin{itemize}
\item $(\cX, \cA)$ countably generated: \emph{needed}. In \cref{universal-bits}, no test of level $\alpha < 1$ has power one against all the alternatives of a dominated class. Both hypotheses can be replaced by the separability of the class of alternatives in total variation \citep[Propositions~3.24 and~3.25(a)]{ramdas2026complete}.
\item the alternatives dominated by one $\sigma$-finite measure $\rho$: \emph{needed}. The conclusion contains that of \cref{universal-eprocess}, which fails in \cref{universal-borel}.
\item $0 < d_\star(Q, \cP) < \infty$, in item 3: \emph{needed for the statement}. The limits are $1/d_\star(Q, \cP)$. If $d_\star(Q, \cP) = 0$, any test of level $\alpha < 1$ has infinite expected time (\cref{rate-stopping}).
\end{itemize}

\paragraph{\Cref{universal-regret}}
\begin{itemize}
\item $a_n(Q) < \infty$: \emph{needed for the statement}. Otherwise, the left side is $\infty - \infty$. The Lean form, which does not take the difference, does not need it.
\item $Q' \mapsto \KL(Q, Q')$ measurable: \emph{not needed}. The Lean statement uses a lower integral.
\end{itemize}

\paragraph{\Cref{universal-mixture}}
\begin{itemize}
\item $\nu\{Q' : \KL(Q, Q') \le \varepsilon\} > 0$ for every $\varepsilon > 0$: \emph{needed}. It cannot be weakened to the condition that $\nu$ charges every weak neighborhood of $Q$. In \cref{universal-support}, $\nu$ charges every weak neighborhood of $Q$ but no Kullback--Leibler neighborhood, and the numeraires grow at most at the rate $\KL(Q, P) - \log 2 < d_\star$.
\end{itemize}

\paragraph{\Cref{design-wald}}
\begin{itemize}
\item $\E_\mu[\tau] < \infty$, for the first bound: \emph{needed for the statement}. $\bar D$ is defined on $[0, \infty)^K$.
\item $\E_\mu[\tau] < \infty$, for the second bound: \emph{not needed}. The bound holds when $\tau < \infty$ $\mu$-almost surely (\cref{design-infinite-mean}), and that weaker hypothesis is needed (\cref{design-never-stops}).
\item $\Lambda$ nonempty: \emph{needed}. For $\Lambda = \emptyset$, all the variables are e-variables and $D^\star = \infty$. At $\tau = 0$, both bounds are $0$, while $Y = 2$ is allowed.
\end{itemize}

\paragraph{\Cref{design-identification}}
\begin{itemize}
\item $\delta \le 1/2$: \emph{needed}. For $\delta > 1/2$, in a model with two answers, stopping at $\tau = 0$ with a recommendation drawn from a fair coin is $\delta$-correct (text after \cref{design-identification}).
\item $\Prob_\mu(\tau < \infty) = 1$: \emph{not needed}. Without it, $\E_\mu[\tau] = \infty$, the first bound is trivial and the second one does not apply.
\item $\Alt(\mu)$ nonempty: \emph{needed}. If $\Alt(\mu)$ is empty, all the instances of the model have the answer $i^\star(\mu)$, and stopping at $\tau = 0$ with that answer is $0$-correct. The second bound then fails for $\delta < 1/2$, since $\bar D(0) = 0$.
\end{itemize}

\paragraph{\Cref{design-testing}}
\begin{itemize}
\item $0 < D^\star < \infty$: \emph{not needed}. The Lean statement assumes nothing on $D^\star$, with $1/0 = \infty$ and $1/\infty = 0$. If $D^\star = 0$, any test of level $\delta < 1$ has $\E_\mu[\tau] = \infty$.
\end{itemize}

\paragraph{\Cref{design-learning}}
\begin{itemize}
\item the sequence of experts determines $D^\star$ at $\mu$: \emph{needed}. By \cref{design-experts-iff}, a single algorithm attains $D^\star$ at all the instances of a class only if some sequence of experts determines $D^\star$ on that class.
\item countably many answers: \emph{open}. We do not know the result for uncountably many answers.
\item $D^\star > 0$: \emph{not needed}. The limit of $\E_\mu[\tau_\delta]/\log(1/\delta)$ also holds when $D^\star = 0$ (text after \cref{design-learning-dominated}).
\end{itemize}

\paragraph{\Cref{design-experts}}
\begin{itemize}
\item $\cX$ countably generated, and $\mu_a \ll \nu_a$ for every arm, with $\nu_a$ $\sigma$-finite: \emph{needed}. Without domination, no sequence of experts determines $D^\star$ at all the instances of \cref{design-no-uniform}. Without countable generation, \cref{universal-bits} with one arm gives dominated instances at which no sequence of experts determines $D^\star$. The hypotheses can be replaced by the separability of the instances in total variation (\cref{design-experts-separable}), or by the conditions of \cref{design-testfunctions} and \cref{design-weak}.
\end{itemize}

\paragraph{\Cref{design-countable}}
\begin{itemize}
\item $\cX$ countable, with the $\sigma$-algebra of all its subsets: \emph{open}. With one arm, the formula is that of \cref{rate-and-entropy-countable}, whose extension to general spaces is \cref{rate-and-entropy-open-single-letter}.
\item $\cX$ finite, for the last sentence: \emph{needed}. In \cref{design-vacuous}, on a countable alphabet, $D^\star = \log 2$, while $v(\mu, \Lambda) = 1/T^\star(\mu) = \infty$.
\end{itemize}

\paragraph{\Cref{design-experts-iff}}
\begin{itemize}
\item countably many answers: \emph{open}. We do not know the result for uncountably many answers.
\end{itemize}

\paragraph{\Cref{design-testfunctions}}
\begin{itemize}
\item the sets $\cG_a$ countable, in item 2: \emph{needed}. In \cref{universal-bits}, with one arm, the indicators of the events $\{x_i = 1\}$, for $i \in I$, give $\Psi^{\cG} = \Psi$ at each $Q_i$, while a sequence of experts determines $D^\star$ at only countably many $Q_i$.
\item the test functions integrable under the instances concerned: \emph{open}. The proof uses it so that the average of the marginals of a block lies in the box.
\end{itemize}

\bibliography{references}

\end{document}